\documentclass[12pt,a4paper]{amsart}

\usepackage{amsmath,amsfonts,amssymb,mathrsfs}

\usepackage[hmargin=2cm,vmargin=2cm]{geometry}

\usepackage[hyperfootnotes=false,colorlinks=true,linkcolor=blue,%
citecolor=purple,filecolor=magenta,urlcolor=cyan]{hyperref}%[hidelinks]{hyperref}
\usepackage{nameref,zref-xr}

\usepackage{amsthm,amscd}
\usepackage{epsfig}
\usepackage{color}
\usepackage[all]{xy}
\usepackage{graphics, setspace}
\usepackage{breqn}
\usepackage{amstext}
\usepackage{array}

\usepackage{tikz}
\usetikzlibrary{arrows.meta,positioning,calc,fit,decorations.pathreplacing}
\newcommand{\CC}{{\mathbb{C}}}

\newcommand{\PP}{{\mathbb{P}}}

\newcommand{\F}[2]{{F_{#1}^{#2}}}

\def\F{{\mathcal F}}

\def\H{{\mathcal H}}
\def\I{{\mathcal I}}

\def\L{{\mathcal L}}

\def\O{{\mathcal O}}

\def\T{{\mathcal T}}

\DeclareMathOperator*{\res}{res}

\newcommand{\p}{{\partial}}

\def\d{{\partial}}

\newcommand{\eps}{\varepsilon}

\renewcommand{\top}{\mathrm{top}}

\newcommand{\Id}{\mathrm{Id}}

\newtheorem{theorem}{Theorem}[section]
\newtheorem*{theorem*}{Theorem}
\newtheorem{proposition}[theorem]{Proposition}
\newtheorem*{proposition*}{Proposition}
\newtheorem{lemma}[theorem]{Lemma}
\newtheorem{corollary}[theorem]{Corollary}
\newtheorem*{corollary*}{Corollary}

\newtheorem{example}[theorem]{Example}
\newtheorem{remark}[theorem]{Remark}
\newtheorem*{remark*}{Remark}
\newtheorem{notation}[theorem]{Notation}

\usepackage{color}

\def\&{\vspace{-5pt}&}

\makeatletter
\newsavebox{\@brx}
\newcommand{\llangle}[1][]{\savebox{\@brx}{\(\m@th{#1\langle}\)}%
  \mathopen{\copy\@brx\kern-0.5\wd\@brx\usebox{\@brx}}}
\newcommand{\rrangle}[1][]{\savebox{\@brx}{\(\m@th{#1\rangle}\)}%
  \mathclose{\copy\@brx\kern-0.5\wd\@brx\usebox{\@brx}}}
\makeatother

\allowdisplaybreaks
\numberwithin{equation}{section}

\usepackage{mathtools}
\usepackage{graphicx,booktabs,longtable,array,enumitem}
\usepackage{xcolor}
\definecolor{Teal}{HTML}{176B6B}
\definecolor{Gray}{HTML}{656565}

\usepackage{placeins}
\usepackage{xurl}
\newcommand{\dd}{\mathrm d}

\newcommand{\lamK}{{\lambda^{K}}}
\newcommand{\lamQ}{{\lambda^{Q}}}
\newcommand{\lamL}{{\lambda^{L}}}
\newcommand{\kzero}{k_0}
\newcommand{\knew}{k_{N+1}}
\newcommand{\tnew}[1]{t_{N+1,#1}}
\newcommand{\vnew}[1]{v_{N+1,#1}}
\newcommand{\Fopr}{F^{o}}

\begin{document}

\title[{Open higher genera of rational Hurwitz--Frobenius manifold I: construction}]{Open higher genera of rational Hurwitz--Frobenius \\ manifold I: construction}
\date{\today}
\author{Alexey Basalaev}
\address{A. Basalaev:\newline Faculty of Mathematics, HSE University, Usacheva str., 6, 119048 Moscow, Russian Federation}
\email{abasalaev@hse.ru}
\author{Danila Litvinov}
\address{D. Litvinov:\newline Faculty of Mathematics, HSE University, Usacheva str., 6, 119048 Moscow, Russian Federation}
\email{dadmlitvinov@edu.hse.ru}

\begin{abstract}
\setlength{\emergencystretch}{2em}
B.~Dubrovin introduced a structure of Dubrovin--Frobenius manifold on the Hurwitz spaces. His construction associates to every Hurwitz space a solution to WDVV equation. For the rational Hurwitz spaces \cite{BR2026} constructed the \textit{open extensions} giving solutions to \textit{open WDVV equation}. The authors of loc.cit., considered ``bigger'' Hurwitz space with the longer ramification profile and obtained the open WDVV solution via the certain pole removal procedure.

In this note we construct higher genus open descendant potentials for rational
Hurwitz--Frobenius manifolds.
We begin with the all genera descendant potentials of this bigger Hurwitz--Frobenius manifold and introduce for them pole-removal limit that extends the primary open potential. The open potentials that we construct are shown to satisfy open string and dilaton equations in all genera and open topological recursion relations in genus zero and one.
\end{abstract}
\maketitle

% {\small\tableofcontents\par}

\section{Introduction}\label{section:intro-section}

The study of open Gromov--Witten invariants was sparked by the series of works \cite{PST2024,ST2024, Tessler2023, BCT2024, BuryakTessler2017, HS2012}. Full geometric definition of the intersection theory on the open moduli space of curves appeared to be complicated and even not fully settled. It was proposed by \cite{HS2012} and also \cite{BB2019, ABB2023} that one can study the potentials of the open Gromov--Witten theories via differential equations such as open WDVV equation, open string and dilaton, more generally, open Virasoro equations.

In the base genus zero case several solutions for the open WDVV equation were found in \cite{BB2019, BB2021} and also \cite{Almeida2025,BR2026,Ma2026}. No explicit higher genera potentials were obtained since \cite{PST2024} was published as a preprint in 2014.

We study rational Hurwitz spaces, whose points are rational
functions with prescribed pole orders. We extend their classical Dubrovin--Frobenius structure and also descendant potentials to the open descendant potentials in all genera. In particular, we construct explicitly all genera open descendant potentials for all such Hurwitz--Frobenius manifolds.

\subsection{Hurwitz spaces and their descendant potentials}\label{subsection:intro-data}
Fix $N\ge0$, $k_0\ge2$ and $k_i\ge1$ for $1\le i\le N$,
and put $K=\{k_0,k_1,\ldots,k_N\}$. Let
\begin{equation}
 \lamK(z;v)\coloneqq \frac{z^{\kzero}}{\kzero}
  +\sum_{j=1}^{\kzero-1}v_{0,j}z^{j-1}
  +\sum_{i=1}^{N}\sum_{j=1}^{k_i}
       \frac{v_{i,j}}{(z-v_{i,0})^j}.
\end{equation}
For fixed parameters $v_\bullet$, this is a meromorphic function
on $\mathbb P^1$. The profile $K$ lists its pole orders. We write $\H_{0;K}$ for the space of these functions with pairwise
distinct finite poles, $v_{i,k_i}\ne0$ for $1\le i\le N$,
and simple zeros of $\partial_z\lambda^K$.

B.~Dubrovin equips $\H_{0;K}$ with a
Dubrovin--Frobenius structure (cf. \cite[Lecture~5]{D2}). It is defined in the new special coordinates $t_{i,j} = t_{i,j}(v_\bullet)$ called flat.
For $1\le i\le N$ we have
$t_{i,0}=v_{i,0}$ and $t_{i,1}=v_{i,1}$, while the formulae for the remaining flat coordinates are much more complicated. In the flat coordinates the structure of Hurwitz--Frobenius manifold $\H_{0;K}$ is described by a potential $F^K(t)$ satisfying the WDVV
equation, which expresses associativity of the multiplication defined by its third derivatives. The vector $\p/\p t_{0,1}$ is unit of this multiplication.
We write $\lambda^K(z;t)$ for
the same meromorphic function in the flat coordinates.

The flat coordinates are indexed by the length $n_K=|I^K|$ set
\[
 I^K\coloneqq\{(0,j):1\le j\le k_0-1\}
       \cup\{(i,j):1\le i\le N,\ 0\le j\le k_i\}.
\]

\subsection{Descendant potentials of a Hurwitz--Frobenius manifold}
The Hurwitz--Frobenius manifold can be associated with a \textit{calibration} - special additional choice that is not part of the Dubrovin--Frobenius manifold structure. The choice of calibration associates to the Hurwitz--Frobenius manifold a genus-zero \textit{descendant potential} $\F_0^K$.

Givental--Teleman reconstruction associates to a calibrated semisimple Dubrovin--Frobenius manifold
the genus-$g$ descendant potentials
$\mathcal F_g^K$ for all $g\ge1$
\cite{GiventalQuant2001,Teleman2012}. The descendant potentials $\F_g^K$ are formal power series in $t_d^\alpha$. Hurwitz--Frobenius manifolds $\H_{0;K}$ are semisimple and Givental--Teleman theory applies giving the descendant potentials
$\mathcal F_g^K$. However these are formal power series in $t_d^\alpha$ with $\alpha \in I^K$ and $d \ge 1$, whose coefficients are holomorphic functions in $t_0^\alpha \in \H_{0;K}$.

Restriction to the \emph{small phase space}, denoted by
$\left.\cdot\right|_{\mathrm{prim}}$, sets $t_0^\alpha = t^\alpha$ and
$t_d^\alpha=0$ for every $\alpha\in I^K$, $d\ge1$.
The \emph{primary} genus $g$ potentials are
\begin{equation}
 F_g^K\coloneqq
    \left.\mathcal F_g^K\right|_{\mathrm{prim}}.
\end{equation}
Moreover $F_0^K$ coincides with the Frobenius structure potential.
The partition function $Z^c_K$ collects
all genera using a formal parameter $\epsilon$:
\[
 Z_K^c\coloneqq\exp\left(\sum_{g\ge0}
                       \epsilon^{2g-2}\mathcal F_g^K\right).
\]
This function is subject to \textit{Virasoro constraints}. It's annihilated by the infinite set of differential operators $\lbrace \L_i \rbrace_{i \ge -1}$, giving a representation of the Virasoro algebra. This vanishing property can be taken as the definition of the $g \ge 1$ descendant potentials as well (see \cite{DZ99} for this approach).

\subsection{Open extensions}
The open WDVV equations (see Eq.~\eqref{equation:gen-open-wdvv}) arose from relations among genus-zero
open Gromov--Witten invariants in the work of Horev and Solomon
\cite{HS2012} (see also \cite{ST2024}).
The open Virasoro constraints were proposed by Pandharipande,
Solomon and Tessler for open intersection numbers
\cite{PST2024} and proved in that theory by Buryak and Tessler
\cite{BuryakTessler2017}. A genus-zero open descendant potential and corresponding genus-zero
Virasoro constraints for homogeneous open WDVV solutions were proposed in
\cite{BB2019}.

A function $F^o(t,s)$ is an \emph{open extension} of $F^K$
if the pair $(F^K,F^o)$ satisfies the open WDVV equations. It depends on one additional primary
variable $s$. Open extensions of the $A$ and $D$ Dubrovin--Frobenius manifolds
were constructed in \cite{BB2021}.
Almeida studied open extensions of Hurwitz--Frobenius manifolds \cite{Almeida2025}, and Ma
constructed related principal hierarchies \cite{Ma2026}.
For rational Hurwitz spaces $\H_{0;K}$, the first named author and A.~Rarovskii obtained
in \cite{BR2026} explicit open WDVV solutions by \textit{adding a pole} --- considering the structure of $\H_{0;L}$ with $L = K \cup \{\knew\}$.

Higher genera potentials of the open theories are only defined for the \cite{PST2024} example explicitly and via the extension of Givental's reconstruction in \cite{ABB2023}. In \cite{BB2019} the authors proposed to define these higher genus potentials $\F_p^o$ via new Virasoro constraints. These are the functions of $\tau_d^\alpha$ with
$\tau_d^\alpha=t_d^\alpha$ for $\alpha\in I^K$, $d\ge0$,
and $\tau_d^s=s_d=t_d^{(N+1,0)}$, with $s_0=s$.

In this paper we propose the certain candidates for the open higher genera potentials and show that they satisfy open string and dilaton equations. These give the first steps towards the proof of all open Virasoro constraints that will be proved in the forthcoming paper \cite{BLII}.

\subsection{Adding a pole}
Let $k_{N+1}\ge2$ and $L := K\cup\{k_{N+1}\}$. Compared to $\lambda^K(z;v)$, the function $\lambda^L(z;v)$ has an additional pole.
Denote its position by
$s=v_{N+1,0}=t_{N+1,0}$ and its residue by
$a=v_{N+1,1}=t_{N+1,1}$. We have
\[
 \lambda^L(z;v)=\lambda^K(z;v)
       +\sum_{j=1}^{k_{N+1}}\frac{v_{N+1,j}}{(z-s)^j}.
\]
Let $\H_{0;K}^{\mathrm{ext}}\subset\H_{0;K}\times\mathbb C$
be the space of pairs $(\lambda^K,s)$ satisfying
\begin{equation}\label{equation:intro-generic}
 s\ne t_{i,0}\quad(1\le i\le N),
 \qquad
 \partial_z\lambda^K(s;t)\ne0.
\end{equation}

Write $\partial_\alpha=\partial/\partial t^\alpha$ for
$\alpha\in I^L$.
Theorem~1.4 of \cite{BR2026} shows that $\H_{0;K}^{\mathrm{ext}}$ is an open extension of $\H_{0;K}$ and the open potential satisfies:
\begin{equation}
 F^o(t,s)=\lim_{\rho\to0}
 \left.\partial_aF_0^L\right|_{\substack{
     a=0,\ t_{N+1,j}=0\ \forall 2\le j<k_{N+1}\\
     t_{N+1,k_{N+1}}=\rho}}.
\end{equation}
The derivative is taken
before setting $a=0$.

\subsection{The residue shift}
Use the partition functions $Z_K^c$ and $Z_L^c$ with the
certain calibration fixed in Section~\ref{subsection:cal-closed-normalization}.
Let $\rho\ne0$ be an independent parameter.
Define the series
\begin{equation}\label{equation:intro-pure-top-specialization}
\begin{aligned}
 \mathcal F_{g,\rho}^L&\coloneqq
 \left.\mathcal F_g^L\right|_{
\substack{
t_0^{(N+1,j)}=0\ \forall 2\le j<k_{N+1}
\\
t_d^{(N+1,j)}=0\ \forall d\ge1,\ 1\le j\le k_{N+1},
\ t_0^{(N+1,k_{N+1})}=\rho
}
},
             \\
 G_L&\coloneqq\sum_{g\ge0}
                   \epsilon^{2g-2}\mathcal F_{g,\rho}^L.
\end{aligned}
\end{equation}
Namely, $\mathcal F_{g,\rho}^L$ is a function of $a,\rho$ and $t_d^\alpha$ with $d \ge 0$, $\alpha \in I^K \cup \{ (N+1,0) \}$.

Apply to $G_L$ the formal variable shift $a\mapsto a+\epsilon$, applied before
setting $a=0$, namely, the operator $\left.(e^{\epsilon\partial_a}-1)G_L(a,\rho)\right|_{a=0}$.
We define the all genera open descendant potential and its partition
function by
\begin{equation}\label{equation:intro-extraction}
\begin{aligned}
 \mathcal F^o&\coloneqq\lim_{\rho\to0}\left[
   \left.(e^{\epsilon\partial_a}-1)G_L(a,\rho)\right|_{a=0}
                    -\frac12\log\rho\right],\\
 Z^{oc}&\coloneqq Z_K^c\exp(\mathcal F^o).
\end{aligned}
\end{equation}
Put
$\boldsymbol\tau_+=(t_d^\alpha,s_d)_{\alpha\in I^K,\ d\ge1}$.
The limit above is
coefficientwise in $\boldsymbol\tau_+$ and $\epsilon$, with
$\log\rho$ on a fixed local sector.
Let $\mathcal F^o=\sum_{p\ge0}\epsilon^{p-1}\mathcal F_p^o$.
We call $\mathcal F_p^o$
the \emph{genus-$p$ open descendant potential}.
We have:
\begin{equation}
 \mathcal F_0^o
   =\lim_{\rho\to0}
        \left.\partial_a\mathcal F_{0,\rho}^L\right|_{a=0},
\quad
 \mathcal F_1^o
   =\frac12\lim_{\rho\to0}\left[
        \left.\partial_a^2\mathcal F_{0,\rho}^L\right|_{a=0}
                                      -\log\rho\right].
\end{equation}

\subsection{Main results}\label{subsection:intro-results}
Our first theorem is an essential continuation of \cite{BR2026} to the open descendants.
\begin{samepage}
\begin{theorem}
\label{theorem:cal-disk}
In the open calibration of $\Fopr$
induced from the calibration of $\H_{0;K}$, the function
$\mathcal F_0^o$
is the genus-zero open descendant potential. It satisfies the open
genus-zero topological recursion relation. The genus-one open potential $\mathcal F_1^o$
satisfies the open genus-one topological recursion relation and vanishes on the small phase space.

\par\nopagebreak[4]\noindent
{\normalfont\emph{Proof.} See Section~\ref{subsection:cal-disk-subsection} for genus zero,
Sections~\ref{subsection:cal-annulus-subsection} and~\ref{subsection:cal-trr1-subsection}
for genus one claims.\par}
\end{theorem}
\end{samepage}

In order to make statements about the higher genera we make first the following step on the higher genera of $\H_{0;L}$. Put $\mathbf t_\perp \coloneqq (t_{N+1,2},\ldots,t_{N+1,k_{N+1}})$.

\begin{theorem}
\label{theorem:ext-finitejet}
Set $t_d^\gamma=0$ for $d\ge1$ and
$\gamma\in I^L\setminus(I^K\cup\{s\})$.
Let $\alpha_i \in I^K\cup\{s\}$ and $d_i \ge0$ for $1\le i \le n$,
where $g\ge0$, $n\ge1$ and $2g-2+n>0$. The derivative
\[
 \frac{\partial^n\mathcal F_g^L}
 {\partial \tau_{d_1}^{\alpha_1}\cdots\partial \tau_{d_n}^{\alpha_n}}
\]
is a formal series in $\boldsymbol\tau_+$ whose coefficients
extend holomorphically to $a=\mathbf t_\perp=0$ over
$\H_{0;K}^{\mathrm{ext}}$. Every derivative of fixed order in
$a=t_{N+1,1}$ and $( \lbrace t_\alpha \rbrace_{\alpha \in I^K} ,s)$ extends
coefficientwise to the corresponding derivative of this
continuation.

\par\nopagebreak[4]\noindent
{\normalfont\emph{Proof.} See Section~\ref{subsection:ext-regularity-proof}.\par}
\end{theorem}

The following theorem shows that $\mathcal F^o$, defined by Eq.~\eqref{equation:intro-extraction} above, exists coefficientwise, and $Z^{oc}$ is a
formal partition function with primary exponential factor
$\left.Z_K^c\right|_{\mathrm{prim}}\exp(\Fopr/\epsilon)$.

\begin{theorem}
\label{theorem:ext-existence}
For every $p\ge0$ and monomial $M$ in $\boldsymbol\tau_+$, the limit defining
$[M]\mathcal F_p^o$ in Eq.~\eqref{equation:intro-extraction} exists as a
holomorphic germ on $\H_{0;K}^{\mathrm{ext}}$. The coefficients are
independent of $\knew\ge2$. Restricted to the small phase space,
$\mathcal F_0^o$ equals the primary potential $F^o$ and $\mathcal F_p^o=0$ for $p\ge1$.

\par\nopagebreak[4]\noindent
{\normalfont\emph{Proof.} See Section~\ref{subsection:ext-existence-proof}.\par}
\end{theorem}

Finally we show that full open descendant potential satisfies open versions of string and dilaton equations.

\begin{theorem}
\label{theorem:ext-stringdilaton}
The open potential $\mathcal F^o$ satisfies
\begin{align}
 & \partial_{t_0^{(0,1)}}\mathcal F^o
 =\sum_{\alpha\in I^K}\sum_{d\ge0}t_{d+1}^\alpha\partial_{t_d^\alpha}\mathcal F^o
   +\sum_{d\ge0}s_{d+1}\partial_{s_d}\mathcal F^o+\frac{s}{\epsilon},
                                                        \label{equation:ext-string}
\\
 &\bigl(\partial_{t_1^{(0,1)}}
 % -N^o
 -\sum_{\alpha\in I^K}\sum_{d\ge0}t_d^\alpha\partial_{t_d^\alpha}
                   -\sum_{d\ge0}s_d\partial_{s_d}
 -\epsilon\partial_\epsilon\bigr)
         \mathcal F^o =\frac12.
\end{align}
\par\nopagebreak[4]\noindent
{\normalfont\emph{Proof.} See
Section~\ref{subsection:ext-string-dilaton-proof}.\par}
\end{theorem}

For $K=\{2\}$ our construction produces the higher genera open potentials $\F^o$ coinciding with that of \cite{PST2024}. We will show this in our forthcoming paper \cite{BLII}.

\subsection{Organization of the paper}\label{subsection:intro-route}

Section~\ref{section:general-potentials} fixes notation and defines calibrations and
descendant potentials. Section~\ref{section:cal-section} first fixes the certain Hurwitz--Frobenius calibration and then studies the corresponding descendant potentials. We also derive in this section genus-zero and genus-one open descendant potentials and prove Theorem~\ref{theorem:cal-disk}.
Section~\ref{section:bridge-section} studies higher genus descendant potentials. First of the Hurwitz--Frobenius manifolds $\H_{0;L}$ --- we do with the help of topological recursion --- and then of the open theories. We prove in this section Theorem~\ref{theorem:ext-finitejet} that is an important step towards the higher genera open potentials.
In Section~\ref{section:open-higher-genera} we prove Theorems~\ref{theorem:ext-existence} and \ref{theorem:ext-stringdilaton}.

\subsection{Acknowledgements}
The research leading to these results has received funding from the Basic Research Program at the National Research University Higher School of Economics.

\section{Hurwitz--Frobenius manifolds and calibrations}\label{section:general-potentials}

In this paper we will only deal with the Dubrovin--Frobenius manifolds constructed in a specific way - on the space of meromorphic functions on $\PP^1$. These are called {\it Hurwitz--Frobenius manifolds} after B. Dubrovin (see Lecture~5 of \cite{D2}).

Let $Q=\{k_0,\ldots,k_M\}$, with $M\ge0$, $k_0 \ge 2$ and $k_i\ge1$ for $1\le i\le M$.

Consider the space of meromorphic functions $\lambda(z)$ on $\CC$ of the form
\begin{equation*}
 \lambda^Q(z) := \frac{z^{k_0}}{k_0} + \sum_{a=1}^{k_0-1} v_{0,a} z^{a-1} + \sum_{i =1}^M\sum_{a=1}^{k_i} \frac{v_{i,a}}{\left(z-v_{i,0}\right)^a}
\end{equation*}
where $v_\bullet$ are complex parameters.
Let $n_Q := k_0-1 + M + \sum_{i =1}^M k_i $ be the number of parameters $v_\bullet$ above.
Denote by $\H_{0;Q}$ the subspace of $v_\bullet \in \CC^{n_Q}$ such that $v_{i,0} \neq v_{j,0}$ for $i \neq j$ and $\p_z\lambda^Q$ has exactly $n_Q$ simple zeroes.

Following B.~Dubrovin  associate to $\H_{0;Q}$ the three-point function.
Denote by
\[
 \mathcal{R} := \lbrace \infty, v_{1,0},\dots, v_{M,0} \rbrace
\]
the set of prescribed poles of $\lambda^Q$.
For $X \in \T_{\H_{0;Q}}$ let $X \cdot \lambda$ stand for the respective directional derivative. Define the \textit{three--point function}
\begin{equation}
   \langle X,Y,Z \rangle := - \sum_{p \in \mathcal{R}} \res_{z=p} \Big( (X \cdot \lambda)(Y \cdot \lambda)(Z \cdot \lambda) \ \frac{dz }{\frac{\p \lambda}{\p z}} \ \Big), \quad \forall X,Y,Z \in \T_{\H_{0;Q}},
\end{equation}

Define also the bilinear form $\eta: \T_{\H_{0;Q}} \otimes_{\H_{0;Q}} \T_{\H_{0;Q}} \to \O_{\H_{0;Q}}$ by
\[
    \eta(X,Y) := - \sum_{p \in \mathcal{R}} \res_{z=p}  \Big( (X \cdot \lambda)(Y \cdot \lambda) \ \frac{dz }{\frac{\p \lambda}{\p z}} \ \Big), \quad \forall X,Y \in \T_{\H_{0;Q}}.
\]
This bilinear form is symmetric by the definition but also non--degenerate, defining the pairing on $\T_{\H_{0;Q}}$.

\begin{remark}
    At this point we make the choice of the so--called ``primary differential'' of B.~Dubrovin. In our case this is just $dz$.
\end{remark}

The three-point function and the pairing define the product
$\circ\colon\T_{\H_{0;Q}}\otimes_{\H_{0;Q}}\T_{\H_{0;Q}}\to\T_{\H_{0;Q}}$ by
\[
    \eta(X \circ Y, Z) = \langle X,Y, Z \rangle, \quad \forall Z \in \T_{\H_{0;Q}}.
\]
This product introduces on $\H_{0;Q}$ a Dubrovin--Frobenius manifold structure (see Theorem~\ref{theorem:hfm} below). It follows immediately that $e := \p /\p v_{0,1}$ is the unit of $\circ$ and $\eta(X,Y) = \langle e , X, Y \rangle$.

\subsection{Flat structure}\label{subsection:cal-coordinates}

Let $z_0,z_i $ be such that $k_0 \lambda^Q = z_0^{k_0}$, $\lambda^Q = z_i^{k_i}$ near $z=\infty$ and $z=v_{i,0}$, respectively. We have
\[
  z_0 = z + v_{0,k_0-1}z^{-1} + \dots, \quad z_i  = v_{i,k_i}^{1/k_i} (z - v_{i,0})^{-1} + \dots.
\]

Then define the coordinates $t_\bullet$ by
\begin{align}
    &t_{0,\alpha} = -\frac{1}{k_0-\alpha} \res_{z = \infty} z_0^{k_0-\alpha} dz,\
    \quad \alpha = 1,\dots,k_0-1,
    \label{equation:flat-coordinates-0}
    \\
    &t_{i,0} = v_{i,0}, \  t_{i,1} = v_{i,1}, \quad
    t_{i,\alpha} = \frac{k_i}{k_i-\alpha+ 1} \res_{z = v_{i,0}} z_i^{k_i-\alpha+ 1} dz,\
    \quad \alpha = 2,\dots,k_i, \  1\le i \le M.
    \label{equation:flat-coordinates-i}
\end{align}

\begin{remark}\label{remark:flat-coordinates-are-sector-wise}
    Each new coordinate depends only on the coordinates
    of the same pole sector. In particular,
    \[
      t_{i,\alpha}=t_{i,\alpha}(v_{i,0},\ldots,v_{i,k_i})
      \qquad(i \ge1).
    \]

    Moreover we have $v_{i,k_i} = (t_{i,k_i}/k_i)^{k_i}$ for $1\le i\le M$.
\end{remark}

\begin{notation}
In what follows we will also use $q_i  := v_{i,0}$ for the position of a pole coordinate and $r_i  := v_{i,1}$ for the residue coordinate because they play a special role.

Nevertheless, it appears to be useful to keep these special coordinates in the $t_{i,\bullet}$ list as well.
The indices of the variables vary in the length $n_Q$ set
\[
 I^Q\coloneqq\{(0,j):1\le j\le k_0-1\}
       \cup\{(i,j):1\le i\le M,\ 0\le j\le k_i\}.
\]
The flat coordinates list is
\[
 (t^\alpha)_{\alpha \in I^Q}
 =\bigl(t_{0,1},\ldots,t_{0,k_0-1},
           (q_i,r_i,t_{i,2},\ldots,t_{i,k_i})_{i =1}^M\bigr).
\]
In particular, $t_{i,0}=q_i$ and $t_{i,1}=r_i$.
\end{notation}

\begin{theorem}[Theorem 5.1 of \cite{D2}]\label{theorem:hfm}
    In the coordinates $t_\bullet$ above the three--point function and the pairing $\eta$ define the structure of a Dubrovin--Frobenius manifold on $\H_{0;Q}$.

    The only non-zero pairings in the flat frame are\footnote{we correct here the misprinted index for the pairing values from \cite[Theorem~2.7]{BR2026}.}
    \begin{equation}\begin{aligned}
        & \eta(\frac{\p}{\p t_{0,\alpha}},\frac{\p}{\p t_{0,k_0-\alpha}}) = 1, && 1 \le \alpha \le k_0-1,
        \\
        &\eta(\frac{\p}{\p t_{i,0}},\frac{\p}{\p t_{i,1}}) = 1, \
        \eta(\frac{\p}{\p t_{i,\alpha}},\frac{\p}{\p t_{i,k_i+2-\alpha}}) = \frac{1}{k_i}, && 2 \le \alpha \le k_i, \ 1 \le i  \le M.
    \end{aligned}\end{equation}

    The three--point functions are integrated by the primary potential $F^Q$
    \[
        \frac{\p^3 F^Q}{\p t_{i,\alpha} \p t_{j,\beta} \p t_{r,\gamma}} = \left\langle \frac{\p}{\p t_{i,\alpha}},\frac{\p}{\p t_{j,\beta}},\frac{\p}{\p t_{r,\gamma}} \right \rangle.
    \]

     The potential $F^Q$ is subject to the quasihomogeneity condition $E_Q \cdot F^Q = 2(1 + \frac{1}{k_0}) F^Q$ modulo the quadratic terms with the Euler vector field
     \[
         E_Q := \sum_{\alpha=1}^{k_0-1}
         \left( \frac{k_0 + 1}{k_0} - \frac{\alpha}{k_0} \right)
         t_{0,\alpha} \frac{\p}{\p t_{0,\alpha}} +  \sum_{i =1}^M \left( \frac{1}{k_0}t_{i,0} \frac{\d}{\d t_{i,0}}+\sum_{\alpha=1}^{k_i}
         \left(  \frac{k_0 + 1}{k_0} - \frac{\alpha-1}{k_i} \right) t_{i,\alpha} \frac{\p }{\p t_{i,\alpha}}  \right)
     \]
\end{theorem}
Hurwitz--Frobenius manifolds were studied extensively by several authors including \cite{Shramchenko2005,PS2026, BuryakShadrin2010, BasalaevOrbifold2014, BasalaevWhitham2025}.

The three--point function determines $F_0^Q=F^Q$ only up to a polynomial
of degree at most two in the flat coordinates. We fix additionally
\begin{equation}
 E_QF_0^Q=\left(2+\frac2{k_0}\right)F_0^Q
   +\frac12\sum_{i,j =1}^M
       \left(\frac1{k_0}+\frac{\delta_{i j}}{k_i}\right)r_i r_j.
\end{equation}
This is an exact choice of representative, stronger than
quasihomogeneity modulo quadratic terms. Its only remaining
quadratic freedom is $\tfrac12\sum_{i,j} C_{ij}r_i r_j $ for a constant matrix $C=C^T$.

The second order derivatives with respect to the residues fix the remaining diagonal terms:
\begin{equation}\label{equation:simple-0-insertions}
 \partial_{r_i}^2F_0^Q=\log t_{i,k_i}.
\end{equation}
For $1\le i<j\le M$, the remaining off-diagonal terms may be fixed by
\[
 \partial_{r_i}\partial_{r_j}F_0^Q
       =\log(q_i-q_j)+C_{ij},\qquad C_{ij}=C_{ji}\in\mathbb C,
\]
with the fixed local logarithm branches.

\subsection{Open extension of a rational Hurwitz--Frobenius manifold}\label{subsection:primary-open-hfm}

Fix $K = \{ k_0,\dots,k_N\}$ and $L = K \cup \{ \knew \}$.
In \cite[Theorems~1.1 and~1.4]{BR2026} the authors
construct the primary open potential:
\begin{equation}
 F^o(t,s)=\mathcal I_L(s)+P_{k_0}(t_{0,\bullet}).
\end{equation}
Here $t_{0,\bullet}=(t_{0,1},\ldots,t_{0,k_0-1})$. For fixed local
logarithm branches we have
\begin{align}
 \mathcal I_L(s)
 &\coloneqq \frac{s^{\kzero+1}}{\kzero(\kzero+1)}
       +\sum_{j =1}^{\kzero-1}\frac{v_{0,j}(t)s^j}{j}\\
 &\quad+\sum_{i =1}^{N}\left[
       t_{i,1}\log(s-t_{i,0})
       -\sum_{j =2}^{k_i}
          \frac{v_{i,j}(t)}{(j-1)(s-t_{i,0})^{j-1}}\right],
% \qquad t_{i,1}=v_{i,1}.
 %
\\
 P_{k_0}(t_{0,\bullet}) & \coloneqq
 \sum_{\substack{\alpha_1,\ldots,\alpha_{\kzero-1}\ge0\\
                \sum_i (\kzero+1-i)\alpha_i =\kzero+1}}
          (|\alpha|-2)!\prod_{i =1}^{\kzero-1}
               \frac{t_{0,i}^{\alpha_i}}{\alpha_i !},
 \qquad |\alpha|\coloneqq\sum_i \alpha_i  .
\end{align}
We have $P_2=0$, and
$P_3=t_{0,2}^2/2$. For example, for $K=\{2\}$,
\[
 \lambda^K(z)=z^2/2+t_{0,1},\qquad
 F^o=t_{0,1}s+s^3/6.
\]
This also holds that $\partial_s\mathcal I_L(s)=\lambda^K(s;t)$. This is important to note that \cite{Almeida2025} derives only the formulae for $\p_s F^o$ that kills the additional summands $P_{k_0}$. These summands were derived explicitly only in \cite{BR2026}.

The pair $(F_0^K,F^o)$ satisfies the open WDVV equations
\eqref{equation:gen-open-wdvv}, with
$\partial_{t_{0,1}}F^o=s$ and $\partial_sF^o=\lambda^K(s;t)$.
This is the open extension
whose calibration and descendant potentials will be constructed
in Section~\ref{section:cal-section}.

The geometric input of \cite[Theorems~1.1 and~1.4]{BR2026} gives the following important result.
For any $k_{N+1}\ge2$ we have
\begin{equation}\label{equation:cal-br-primary-restriction}
 \lim_{\rho\to0}
       \left.\partial_aF_0^L\right|_{\substack{
         a=0,\ t_{N+1,j}=0\ (2\le j<k_{N+1})\\
         t_{N+1,k_{N+1}}=\rho}}=F^o(t,s).
\end{equation}
The order of
operations above is important:
$\partial_aF_0^L$ may contain
$a\log t_{N+1,k_{N+1}}$, so we first set $a=0$ and then take
the indicated limit.

\subsection{Descendant potentials of a Dubrovin--Frobenius manifold}

Let $(M,\circ,\eta,e)$ be a Dubrovin--Frobenius manifold with
flat coordinates $t^\alpha$, $1\le\alpha\le n$,
$e=\partial_{t^1}$ and potential $F$. In these
coordinates the metric is constant and
\[
  \partial_\gamma\circ\partial_\beta
       =c^\alpha_{\gamma\beta}\partial_\alpha,\qquad
  c^\alpha_{\gamma\beta}
       \coloneqq \eta^{\alpha\mu}\partial_\gamma\partial_\beta\partial_\mu F.
\]
A \textit{closed calibration} is a sequence of holomorphic functions $\Omega^{\alpha,0}_{\beta,d}$, $d\ge-1$ satisfying
\begin{align}
 \Omega^{\alpha,0}_{1,0}&=t^\alpha,
 \quad
 \Omega^{\alpha,0}_{\beta,-1}=\delta^\alpha_\beta,
 \quad
 \partial_\gamma\Omega^{\alpha,0}_{\beta,d}
   =c^\alpha_{\gamma\mu}\Omega^{\mu,0}_{\beta,d-1}\quad \forall d\ge0.
\end{align}
For a formal variable $\zeta$ denote
\begin{equation}\label{equation:bb-loop}
 Y^\alpha{}_\beta(\zeta)\coloneqq \delta^\alpha_\beta+
              \sum_{\ell\ge1}\Omega^{\alpha,0}_{\beta,\ell-1}\zeta^\ell.
\end{equation}
We assume also the symplectic condition
\begin{align}\label{equation:closed-cal-symplectic-condition}
 Y(-\zeta)^T\eta Y(\zeta)=\eta.
\end{align}
Locally
$\eta_{\alpha\mu}\Omega^{\mu,0}_{\beta,d}=\partial_\alpha H_{\beta,d}$
for calibration functions $H_{\beta,d}$, with
$H_{\beta,-1}\coloneqq \eta_{\beta\alpha}t^\alpha$.

Let the potential $F$ satisfy $EF=d_FF$ modulo quadratic
terms for $E=\sum_\alpha d_\alpha t^\alpha\partial_\alpha$ and $d_F \in \CC$.
Put $\mu=\operatorname{diag}(\mu^\alpha)$ with
$\mu^\alpha \coloneqq (d_F-1)/2-d_\alpha$. A \emph{homogeneous calibration}
also satisfies
\begin{equation}\label{equation:gen-closed-euler}
 E\Omega^{\alpha,0}_{\beta,d}
  =(d+1+\mu^\beta-\mu^\alpha)\Omega^{\alpha,0}_{\beta,d}
   +\sum_{\ell=1}^{d+1}\sum_\gamma
       \Omega^{\alpha,0}_{\gamma,d-\ell}(R_\ell)^\gamma{}_\beta
\end{equation}
for some constant matrices $R_\ell$ called the \emph{resonance matrices}\footnote{this notation is common, however these matrices  must be distinguished from the R--matrices
used in higher-genus reconstruction.
}.
They obey
\begin{equation}
 [\mu,R_\ell]=\ell R_\ell,\qquad
 R_\ell^T\eta=(-1)^{\ell-1}\eta R_\ell.
\end{equation}
Thus $(R_\ell)^\gamma{}_\beta$ can be nonzero only when
$\mu^\gamma-\mu^\beta=\ell$, or equivalently
$d_\beta-d_\gamma=\ell$. They record the mixing between such
columns in the quasihomogeneity condition, rather than additional choices made
after the calibration has been fixed
\cite[\S2.2, Eq.~(2.2)]{BB2019}. For the matrix series $Y$, this quasihomogeneity condition reads
\begin{equation}
 EY=\zeta\partial_\zeta Y-\mu Y+Y\mu
                      +Y\sum_{\ell\ge1}R_\ell\zeta^\ell.
\end{equation}

Each vector $\Omega_{\beta,d}$ gives a principal-hierarchy flow
$\partial_{t_d^\beta}v^\alpha=\partial_{x}
\Omega^{\alpha,0}_{\beta,d}(v)$ with $x = t_0^1$.
Classically, one denotes by $(v^\top)^\alpha$ the special solution of the principal hierarchy, called \textit{topological}, specified by the initial condition
$$
\left.(v^\top)^\alpha\right|_{t^\beta_d=\delta^{\beta,1}\delta_{d,0}x}=\delta^{\alpha,1}x.
$$
For the Hurwitz--Frobenius manifolds this condition is inappropriate because $t_{i,k_i} \neq 0$ on $\H_{0;Q}$.
We consider
\begin{align}
 (v^{\top})^\alpha
   &=t^\alpha_0+\sum_{\beta=1}^{n}\sum_{d\ge1}t_d^\beta
                   \Omega^{\alpha,0}_{\beta,d-1}(v^{\top}),
                                           \label{equation:cal-hurwitz}
\end{align}
giving $(v^{\top})^\alpha_{t_{d \ge 1} = 0} = t_0^\alpha$. Such an equation has a unique formal solution in $t_{d \ge 1}$ with the coefficients holomorphic in $t_0$.

For $p,q\ge0$ define
\begin{equation}
\begin{aligned}
 \Omega_{\alpha,p;\beta,q}
 &\coloneqq\sum_{i =0}^q(-1)^{q-i}
      \Omega^{\mu,0}_{\alpha,p+q-i}\eta_{\mu\nu}
                         \Omega^{\nu,0}_{\beta,i-1},\\
 \Omega^{\rm top}_{\alpha,p;\beta,q}
 &\coloneqq\left.\Omega_{\alpha,p;\beta,q}
                  \right|_{t^\gamma=(v^{\rm top})^\gamma}.
\end{aligned}
\end{equation}

The genus zero descendant potential corresponding to the Dubrovin--Frobenius manifold together with the chosen calibration is defined by
\[
 \mathcal F_0^c\coloneqq\frac12\sum_{p,q\ge0}
       \widetilde t_p^\alpha\widetilde t_q^\beta
                   \Omega^{\rm top}_{\alpha,p;\beta,q},\qquad
 \widetilde t_p^\alpha=t_p^\alpha-\delta^{\alpha,1}\delta_{p,1}.
\]
For $1\le\alpha,\beta\le n$, it satisfies
\cite[Eq.~(3.41)]{DZ99}
\begin{equation}\label{equation:gen-closed-primary-twopoint}
\begin{aligned}
 \partial_{t_p^\alpha}\partial_{t_q^\beta}\mathcal F_0^c
    &=\Omega^{\rm top}_{\alpha,p;\beta,q},&&p,q\ge0,\\
 \partial_{t_p^\alpha}\partial_{t_0^\beta}\mathcal F_0^c
    &=\Omega^{\rm top}_{\alpha,p;\beta,0}
      =(\partial_\beta H_{\alpha,p})(v^{\rm top}),&&p\ge0.
\end{aligned}
\end{equation}

\subsubsection{Higher genera}
The full closed potential $\F^c$
and the closed partition function $Z^c$ are formal power series in the descendant variables.
\[
 F_g^c(t)\coloneqq \left.\mathcal F_g^c\right|_{t^\ast_{d\ge1}=0},
 \qquad
 \mathcal F^c\coloneqq \sum_{g\ge0}\epsilon^{2g-2}\mathcal F_g^c,\qquad
 Z^c\coloneqq \exp(\mathcal F^c).
\]

Higher genus potentials $\F_g^c$ are more complicated to introduce. If the Dubrovin--Frobenius manifold comes from a CohFT, these are given by the higher genera correlators. When no such CohFT stays behind, one should use the certain reconstruction procedure.

For semisimple Dubrovin--Frobenius manifolds the certain way to construct all genera potentials $\F_g^c$ was proposed by A.~Givental \cite{GiventalQuant2001}.

It works perfectly for the Hurwitz-Frobenius manifolds \cite{Shramchenko2005} and we do not provide the details. In fact in what follows we are going to use Givental reconstruction already packed into the form of topological recursion of Eynard--Orantin.

However we should take care of the fact that $t^1 = \dots = t^n = 0$ does not belong to a rational Hurwitz--Frobenius manifold. This requires a special convention for the topological solution to the principal hierarchy. Concerning the higher genera descendant potentials this will force us to consider them as formal power series in $t_{d \ge 1}$ only. The coefficient of any $t_{d \ge 1}$--monomial will be a holomorphic function in $t_0$ varying in the Hurwitz--Frobenius manifold.

\subsection{Open WDVV, open calibration and genus zero potential}\label{section: open extension and calibration}
For $F = F(t^1,\dots,t^n)$ with descendant potentials $\F_g^c = \F_g^c(t_d^\alpha)$ as in the previous section consider new set of variables $\tau_d^\alpha$.
Add a variable $s_0 = s$ and also $s_d$ for $d\ge1$.
Use $\tau_d^\alpha\coloneqq t_d^\alpha$ for $\alpha \le n$ and $\tau_d^{n+1}\coloneqq s_d$.

In what follows identify the index $n+1$ with $s$ so that $\tau_d^s = \tau_d^{n+1}$ and $\partial_s=\partial/\partial s$.
A normalized open WDVV solution is a function $F^o(t,s)$, holomorphic on $M^{ext} = M \times U$, satisfying
\begin{align}
 c^\mu_{\alpha\beta}(\partial_\mu\partial_\gamma F^o)
   +(\partial_\alpha\partial_\beta F^o)
                         (\partial_s\partial_\gamma F^o)
   & =c^\mu_{\gamma\beta}(\partial_\mu\partial_\alpha F^o)
     +(\partial_\gamma\partial_\beta F^o)
                         (\partial_s\partial_\alpha F^o),\notag\\
 c^\mu_{\alpha\beta}(\partial_\mu\partial_s F^o)
   +(\partial_\alpha\partial_\beta F^o)(\partial_s^2F^o)
   &=(\partial_\alpha\partial_s F^o)
                         (\partial_\beta\partial_s F^o),\notag\\
 \partial_1\partial_\alpha F^o&=0,\qquad
 \partial_1\partial_sF^o=1.                    \label{equation:gen-open-wdvv}
\end{align}
Here $1 \le \alpha,\beta,\gamma,\mu \le n$.

Open WDVV is equivalent to the associativity of the product $\circ_o$.
\[
 \begin{aligned}
 \partial_\alpha\circ_o\partial_\beta
   &=c_{\alpha\beta}^{\ \gamma}\partial_\gamma
                         +(\partial_\alpha\partial_\beta F^o)\partial_s,\\
 \partial_\alpha\circ_o\partial_s&=(\partial_\alpha\partial_s F^o)\partial_s,
 &\partial_s\circ_o\partial_s&=(\partial_s^2 F^o)\partial_s.
 \end{aligned}
\]
Let $E$ be the Euler vector field of the previous section. We also assume that $F^o$ is quasihomogeneous with respect to $E^o\coloneqq E+ (d_F/2-1) s\partial_s$. The condition reads: $E^o F^o = (d_F/2)F^o$ modulo linear terms.

In open theory the calibration $\Omega$ of the previous section should be extended. Assume $\Omega^{\mu,0}_{n+1,d} := 0$ for all $\mu$ and $d$.
The \textit{calibration of} $F^o$ is
the row $\Phi_{\beta,d}$ with $1 \le \beta \le n+1$ and $d \ge -1$, defined by
\begin{align*}
 \Phi_{\beta,-1}&=\delta_{\beta,s},\qquad \Phi_{1,0}=s,\notag\\
 \partial_\gamma\Phi_{\beta,d}
   &=\sum_{\mu=1}^n (\partial_\gamma\partial_\mu F^o)
                      \Omega^{\mu,0}_{\beta,d-1}
      +(\partial_\gamma\partial_s F^o)\Phi_{\beta,d-1},
      \qquad d\ge0,\quad 1 \le \gamma \le n+1.
\end{align*}
Fix the linear and constant terms of $F^o$ so that $\partial_1F^o=s$ and set
$\Phi_{\beta,0}=\partial_\beta F^o$. In the conformal case the homogeneous calibration
satisfies
\begin{equation}
 E^o\Phi_{\beta,d}
  =\left(d+\frac12+\widetilde\mu^\beta\right)\Phi_{\beta,d}
    +\sum_{\ell=1}^{d+1}\sum_{\gamma=1}^{n+1}
                \Phi_{\gamma,d-\ell}(\widetilde R_\ell)^\gamma{}_\beta.
\end{equation}
Here
$\widetilde\mu=\operatorname{diag}(\mu^1,\ldots,\mu^n,1/2)$,
and $\widetilde R_\ell$ extends $R_\ell$ by an open row and a
zero open-input column, with
$[\widetilde\mu,\widetilde R_\ell]=\ell\widetilde R_\ell$
\cite[Definition~3.1]{BB2019}.
The resulting principal hierarchy is
\begin{equation}
 \partial_{\tau_d^\beta}v^\alpha
    =\partial_{t_0^1}\Omega^{\alpha,0}_{\beta,d}(v),\qquad
 \partial_{\tau_d^\beta}u
    =\partial_{t_0^1} \Phi_{\beta,d}(v,u),\qquad  d\ge0 .
\end{equation}
Its topological solution is the vector $(v^{\top})^1,\dots, (v^{\top})^n, u^{\top}$ determined by the following implicit equations \cite[\S3]{BB2019}.
\begin{align}
 (v^{\top})^\alpha
   &=t^\alpha+\sum_{\beta=1}^{n}\sum_{d\ge1}t_d^\beta
                   \Omega^{\alpha,0}_{\beta,d-1}(v^{\top}),
                                           \label{equation:cal-hodograph-old}\\
 u^{\top} &=s+\sum_{\beta=1}^{n}\sum_{d\ge1}t_d^\beta\Phi_{\beta,d-1}(v^{\top},u^{\top})
              +\sum_{d\ge1}s_d\Phi_{s,d-1}(v^{\top},u^{\top}).
                                           \label{equation:cal-hodograph-open}
\end{align}
These equations allow one to recover the topological solutions coefficientwise as a formal power series.

The \emph{open genus-zero descendant potential} is the unique formal
series $\mathcal F_0^o\in\mathcal O(M^{ext})[[\boldsymbol\tau_+]]$
with calibrated derivatives and prescribed primary value:
\begin{equation}
 \partial_{\tau_d^\beta}\mathcal F_0^o
       =\Phi_{\beta,d}(v^{\rm top},u^{\rm top})\quad(d\ge0),
 \qquad
 \left.\mathcal F_0^o\right|_{\boldsymbol\tau_+=0}=F^o(t,s).
\end{equation}

The small phase space restriction determines every positive-time coefficient algebraically. If
$\boldsymbol\tau_+^{\mathbf m}$ has total degree $|\mathbf m|>0$
and $m_{\beta,d}>0$, then
\[
 [\boldsymbol\tau_+^{\mathbf m}]\mathcal F_0^o
  =\frac{1}{m_{\beta,d}}
    [\boldsymbol\tau_+^{\mathbf m} / \tau_d^\beta]
                     \Phi_{\beta,d}(v^{\rm top},u^{\rm top}).
\]
Compatibility makes this value independent of the chosen nonzero
entry of $\mathbf m$.

The function $\mathcal F_0^o$ is subject to the open genus-zero recursion
\begin{equation}\label{equation:cal-open-trr0}
\partial_{\tau_{d+1}^\alpha}\partial_{\tau_q^\beta}\mathcal F_0^o
    =\sum_{\mu=1}^n\Omega^{\mu,0}_{\alpha,d}(v^\top)
           \partial_{t_0^\mu}\partial_{\tau_q^\beta}\mathcal F_0^o
   +\Phi_{\alpha,d}(v^\top,u^\top)
           \partial_s\partial_{\tau_q^\beta}\mathcal F_0^o,
\end{equation}
for all $\alpha,\beta$ and $d,q\ge0$.

\subsubsection{Higher genera}
Like it is in the classical setting of CohFTs, open WDVV solutions should be given by the genus-zero correlators of an \textit{open CohFT}. The corresponding intersection theory is not yet fully developed. However, one still can try to define open higher genera potentials with the help of instruments similar to Givental's reconstruction and Virasoro constraints. These approaches were developed in \cite{ABB2023} and \cite{BB2019} respectively. We do not discuss the details in the current note.

The full open descendant potential $\F^o$ is the genus expansion
\[
 \F^o=\sum_{p\ge0}\epsilon^{p-1} \F_p^o,
 \qquad
 F_p^o\coloneqq \left.\F_p^o\right|_{\boldsymbol\tau_+=0}.
\]
Define also the open-closed partition function
\[
 Z^{oc}\coloneqq Z^c\exp(\mathcal F^o).
\]
The genus-one open descendant potential
$\mathcal F_1^o$ is subject to the \emph{open topological recursion relations in genus one}
\cite{BrauerBuryak2021}:
\begin{equation}\label{equation:gen-open-trr1}
 \begin{aligned}
 \partial_{\tau_{d+1}^\alpha}\mathcal F_1^o
  & =\sum_{\mu=1}^n\Omega^{\mu,0}_{\alpha,d}(v)
                        \partial_{t_0^\mu}\mathcal F_1^o
    +(\partial_{\tau_d^\alpha}\mathcal F_0^o)
                                      \partial_s\mathcal F_1^o
    +\frac12\partial_s\partial_{\tau_d^\alpha}\mathcal F_0^o,
       \qquad d\ge0.
 \end{aligned}
\end{equation}
Here $\alpha \le n+1$ and $\Omega^{\mu,0}_{n+1,d}=0$.
These equations do not follow
from open WDVV alone.
\section{The Hurwitz--Frobenius calibration and pole removal}
\label{section:cal-section}

In this section we prove Theorem~\ref{theorem:cal-disk}. Essentially we work in this section only with the genus zero potentials of the Hurwitz spaces even though the theorem makes the claim for the open genus-one potential $\F_1^o$.
In order to prove the theorem we first fix the calibration of the Hurwitz--Frobenius manifold and derive an open calibration.

\subsection{Scalar residue formulae}
\label{subsection:cal-ma-functions}
For $Q=\{k_0,\ldots,k_M\}$ and any $d\ge-1$ introduce the functions (compare to \cite[Remark~3.5]{Ma2026})
\begin{align}
 h_{(0,\alpha),d}
 &\coloneqq-\frac{k_0^{\alpha/k_0}\Gamma(\alpha/k_0)}
 {k_0\Gamma(d+2+\alpha/k_0)}
       \res_{z=\infty}(\lamQ)^{d+1+\alpha/k_0}\,\dd z,
 &&1\le\alpha<k_0,\\
 h_{(i,0),d}
 &\coloneqq\res_{z=q_i}\frac{(\lamQ)^{d+2}}{(d+2)!}\,\dd z,
 &&1\le i \le M,\\
 h_{(i,\alpha),d}
 &\coloneqq\frac{\Gamma((\alpha-1)/k_i)}
 {k_i \Gamma(d+2+(\alpha-1)/k_i)}
       \res_{z=q_i}(\lamQ)^{d+1+(\alpha-1)/k_i}\,\dd z,
 &&2\le\alpha\le k_i .
\end{align}
Here $\Gamma$ is the gamma function. In particular, we have $h_{\alpha,-1}=\eta_{\alpha \beta}t^\beta $:
\[
 h_{(i,0),-1}=r_i,\qquad
 h_{(i,\alpha),-1}=\frac{t_{i,k_i+2-\alpha}}{k_i},\qquad
 h_{(0,\alpha),-1}=t_{0,k_0-\alpha}.
\]
The formulae above miss $h_{(i,1),d}$. Some additional effort is needed to introduce them.

\begin{figure}[!tbp]
\centering
\begin{tikzpicture}[
 x=1.12cm,y=1.12cm,font=\footnotesize,
 joined/.style={draw=red!56!black,line width=1.05pt},
 direction/.style={-{Stealth[length=2.1mm,width=1.4mm]}},
 logcut/.style={draw=violet!70!black,dashed,line width=.8pt},
 leader/.style={draw=black!55,line width=.45pt},
]
\def\largeR{2.08}
\def\smallR{.66}
\def\centerX{-.67}
\def\centerY{-.21}
\def\upperAngle{32}
\def\lowerAngle{8}
\def\middleAngle{20}
\foreach \bank/\ang in {hi/\upperAngle,lo/\lowerAngle}{
 \pgfmathsetmacro{\projection}{\centerX*cos(\ang)+\centerY*sin(\ang)}
 \pgfmathsetmacro{\distance}{-(\projection)+
   sqrt((\projection)^2+(\largeR)^2-(\centerX)^2-(\centerY)^2)}
 \pgfmathsetmacro{\outerX}{\centerX+\distance*cos(\ang)}
 \pgfmathsetmacro{\outerY}{\centerY+\distance*sin(\ang)}
 \pgfmathsetmacro{\outerAngle}{atan2(\outerY,\outerX)}
 \expandafter\xdef\csname contourangle\bank\endcsname{\outerAngle}
}
\coordinate (q) at (\centerX,\centerY);
\coordinate (ilo) at ($(q)+(\lowerAngle:\smallR)$);
\coordinate (ihi) at ($(q)+(\upperAngle:\smallR)$);
\coordinate (olo) at (\contouranglelo:\largeR);
\coordinate (ohi) at (\contouranglehi:\largeR);
\pgfmathsetmacro{\upperArc}{\contouranglehi-360}
\pgfmathsetmacro{\lowerArc}{\lowerAngle+360}
\fill[Teal!10,even odd rule]
 (-2.60,-2.43) rectangle (2.60,2.43)
 (0,0) circle[radius=\largeR];
\fill[Teal!10] (q) circle[radius=\smallR];
\fill[Teal!10] (ilo) -- (olo)
 arc[start angle=\contouranglelo,end angle=\contouranglehi,radius=\largeR]
 -- (ihi) arc[start angle=\upperAngle,end angle=\lowerAngle,radius=\smallR]
 -- cycle;
\node[anchor=north west,inner sep=1pt] at (-2.48,2.32) {$D_0\ni\infty$};
\node[anchor=south west,inner sep=1pt,text=Teal] at (-2.48,-2.31) {$U_{0i}$};
\fill (q) circle[radius=1.25pt];
\node[below left,inner sep=2pt] at (q) {$q_i^*$};
\node[above,inner sep=2pt] at ($(q)+(0,.16)$) {$\delta_i$};
\draw[logcut,-{Stealth[length=1.7mm]}] (q) -- ($(q)+(\middleAngle:3.36)$);
\draw[joined] (olo)
 arc[start angle=\contouranglelo,end angle=\upperArc,radius=\largeR]
 -- (ihi)
 arc[start angle=\upperAngle,end angle=\lowerArc,radius=\smallR]
 -- cycle;
\draw[joined,direction] (111:\largeR)
 arc[start angle=111,end angle=78,radius=\largeR];
\draw[joined,direction] ($(q)+(226:\smallR)$)
 arc[start angle=226,end angle=286,radius=\smallR];
\draw[joined,direction] ($(ohi)!.34!(ihi)$) -- ($(ohi)!.60!(ihi)$);
\draw[joined,direction] ($(ilo)!.32!(olo)$) -- ($(ilo)!.57!(olo)$);
\node[anchor=west,fill=white,inner sep=1pt] (cutlabel) at (.75,1.34) {cut of $\ell_i$};
\draw[leader] (cutlabel.south)--(1.63,.63);
\node[anchor=west,inner sep=1pt,text=red!56!black] at (1.91,-1.19) {$\gamma_{0i}$};
\end{tikzpicture}
\caption{The region $U_{0i}$ (shaded), its boundary $\gamma_{0i}$ and a
cut of $\ell_i$ at the reference point, where $q_i=q_i^*$.
The cut joins $q_i$ to $\infty$ inside $U_{0i}$; the arrows orient
$\gamma_{0i}$ with $U_{0i}$ on the left.}
\label{figure:log-contours}
\end{figure}
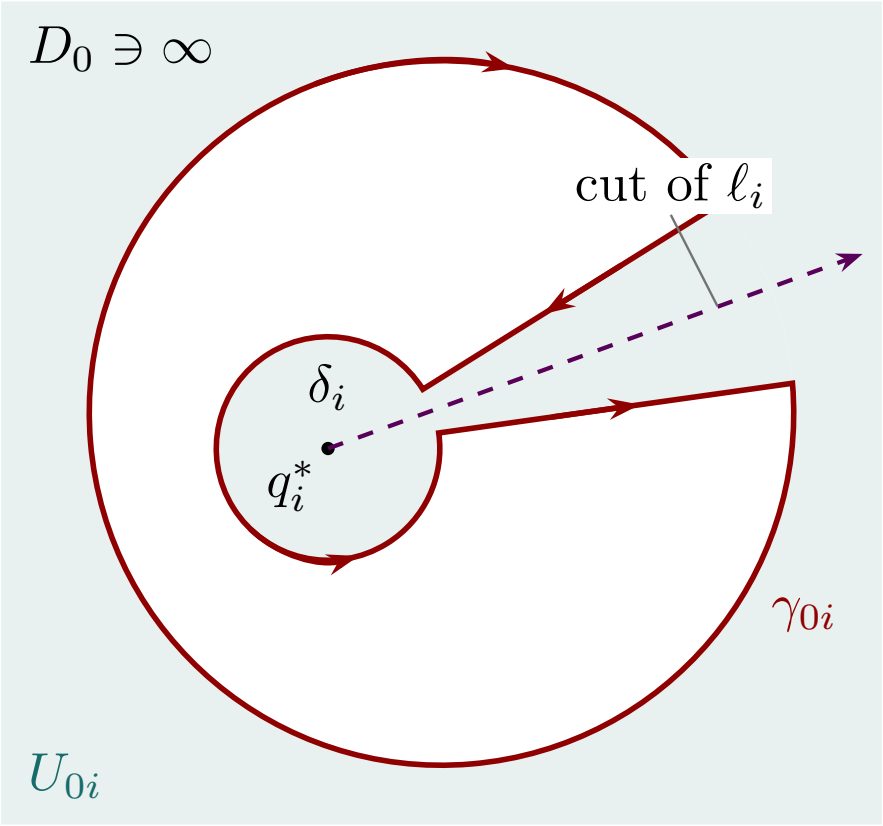

Choose a reference point $b_*^Q\in\H_{0;Q}$ such that the
meromorphic function $\lambda_*^Q(z)=\lambda^Q(z;b_*^Q)$ has
pairwise distinct critical values.
Set $q_i^* := q_i(b_*^Q)$ --- the pole positions of $\lambda_*^Q$. Work on a sufficiently small simply
connected neighbourhood $\mathcal U^Q$ of $b_*^Q$ with the same
properties. The points $q_i^*$ will serve as the fixed centers for the
integration contours. The pole positions $q_i=q_i(b)$ vary
with $b\in\mathcal U^Q$. Choose disjoint disks
\[
 D_0=\{\infty\}\cup\{|z|>R\},\qquad
 \delta_i =\{|z-q_i^*|<\varrho_i \},
\]
For every meromorphic function in
$\mathcal U^Q$, each disk contains its
prescribed pole and no other pole, zero of $\lambda^Q$, or
critical point of $\lambda^Q$. For $1\le i\le M$, choose a fixed
simply connected region $U_{0i}\subset\mathbb P^1$ containing
$D_0\cup\delta_i$, with piecewise smooth boundary. Shrink
$\mathcal U^Q$ so that $\overline{U_{0i}}$ contains no other pole,
zero or critical point of $\lambda^Q(z;b)$ for $b\in\mathcal U^Q$.
Set
\begin{equation}\label{equation:cal-log-contours}
\begin{gathered}
 \gamma_{0i}\coloneqq\partial U_{0i},
 \quad
 \gamma_0(\nu)\coloneqq R e^{-2\pi\mathrm i\nu},\qquad
 \gamma_i(\nu)\coloneqq q_i^*+\varrho_i e^{2\pi\mathrm i\nu}
                         \quad(0\le\nu\le1), \quad(1\le i\le M).
\end{gathered}
\end{equation}
All boundaries are positively oriented on the sphere. Thus
$\gamma_0$ is clockwise and $\gamma_i$ counterclockwise in the
$z$-plane. Put $\ell_i(z)\coloneqq\log(z-q_i)$, with a cut from
$q_i$ to $\infty$ inside $U_{0i}$, as in
Figure~\ref{figure:log-contours}. On $\gamma_0$ and $\gamma_i$, the circles around infinity and the
finite pole $q_i$, respectively, use the
single-valued logarithms
\[
 \frac{\log\lamQ}{k_0}-\ell_i (z)
   =\log\frac{(\lamQ)^{1/k_0}}{z-q_i},\qquad
 \frac{\log\lamQ}{k_i}+\ell_i (z)
   =\log\bigl((z-q_i)(\lamQ)^{1/k_i}\bigr),
\]
and fix the branch of $\ell_i $ on $\gamma_{0i}$.
For $\ell\ge0$ define
$\mathfrak h_\ell\coloneqq\sum_{m=1}^{\ell}1/m$, with
$\mathfrak h_0=0$, $\mathfrak h_1=1$ and
$\mathfrak h_2=1+1/2$. Finally for $d\ge-1$ define
\begin{align}
 h_{(i,1),d}\coloneqq{}&
 -\res_{z=\infty}\frac{(\lamQ)^{d+1}}{(d+1)!}
       \left(\frac{\log\lamQ-\mathfrak h_{d+1}}{k_0}
                     -\ell_i (z)\right)\dd z\notag
  \\
 +& \res_{z=q_i}\frac{(\lamQ)^{d+1}}{(d+1)!}
        \left(\frac{\log\lamQ-\mathfrak h_{d+1}}{k_i}
                     +\ell_i (z)\right)\dd z
%                      \notag\\
 -\frac1{2\pi\mathrm i}\oint_{\gamma_{0i}}
          \frac{(\lamQ)^{d+1}}{(d+1)!}\ell_i (z)\,\dd z.\label{equation:cal-ma-log-functions}
\end{align}
These logarithms extend holomorphically to the corresponding pole
neighbourhoods and make the residues
well-defined. We have $h_{(i,1),-1}=q_i $.

\subsection{Hurwitz--Frobenius calibration}\label{subsection:cal-closed-normalization}
For $1\le i,j \le M$ define
\begin{equation}
 b_{i j}^Q\coloneqq
 \partial_{r_i}\bigl(\partial_{r_j}F_0^Q-h_{(j,1),0}\bigr).
\end{equation}
Replacing $F_0^Q$ by
$F_0^Q+\tfrac12\sum_{i,j}C_{i j}r_i r_j $
replaces $b_{i j}^Q$ by $b_{i j}^Q+C_{i j}$.
The matrix $b^Q$ itself need not be symmetric, it also corrects
the branch-dependent antisymmetric part of the functions $h_{(j,1),d}$.

Set $h_{(i,0),-2}\coloneqq0$. For $d\ge-1$ define
\begin{equation}\label{equation:cal-chosen-calibration}
 H_{\alpha,d}\coloneqq
 \begin{cases}
 h_{(j,1),d}+\displaystyle\sum_{i =1}^M
                       b_{i j}^Qh_{(i,0),d-1},& \alpha =(j,1),\\
 h_{\alpha,d},&\alpha \text{ otherwise},
 \end{cases}
\end{equation}

For the Hurwitz--Frobenius manifold we have $d_Q=2+2/k_0$ and
$\mu^\alpha =\tfrac12+1/k_0-d_\alpha $. The pole position and residue weights are
$d_{(i,0)}=1/k_0$ and $d_{(i,1)}=1+1/k_0$, respectively.
Thus $-\tfrac12\le\mu^\alpha \le\tfrac12$. Take the resonance matrices $R_\ell=0$ for all $\ell\ge2$ and
\begin{equation}
 (R_1)^{(j,0)}{}_{(i,1)}=\frac1{k_0}+\frac{\delta_{i j}}{k_i},
\end{equation}
with all other entries zero.
We have the quasihomogeneity condition
\begin{equation}\label{equation:cal-scalar-euler}
 E_Qh_{\alpha,d}=(d+d_Q-d_\alpha)h_{\alpha,d}
                  +\sum_\beta h_{\beta,d-1}(R_1)^\beta{}_\alpha,
 \qquad d\ge0.
\end{equation}
Indeed, use $E_Q\lambda^Q=\lambda^Q-(z/k_0)\p_z\lambda^Q$
in the contour formulae and integrate the total $z$-derivative.

The following proposition shows that the functions above give us the calibration of $\H_{0;Q}$. This is essentially the same calibration as in \cite[Lemma~3.4 and Remark~3.5]{Ma2026}.

\begin{proposition}
\label{proposition:cal-completion}
For any $\alpha,\beta,\gamma,\delta \in I^Q$ we have
\begin{align}
 H_{\alpha,-1}&=\eta_{\alpha \beta}t^\beta,& H_{\alpha,0}&=\partial_\alpha F_0^Q,\notag\\
 \partial_\beta \partial_\gamma H_{\alpha,d}
   &= \sum_\delta  c_{\beta \gamma}^{\ \delta}\partial_\delta H_{\alpha,d-1},&
 \partial_{(0,1)}H_{\alpha,d}&=H_{\alpha,d-1}\quad(d\ge0).
 \label{equation:cal-closed-recursion}
\end{align}
The metric gradients $\Omega^{\beta,0}_{\alpha,d} := \sum_\gamma  \eta^{\beta \gamma}\partial_\gamma H_{\alpha,d}$ form a homogeneous,
symplectic calibration on $\H_{0;Q}$.
\end{proposition}

\begin{proof}
The condition on $H_{\alpha,-1}$ follows immediately by the construction.
Ma's contour calculation gives the closed recursion and the unit
identity for the elementary functions $h_{\alpha,d}$
\cite[Lemma~3.4 and Remark~3.5]{Ma2026}. In the present conventions
its connection identity is
\begin{equation}
 \partial_\alpha \phi_\beta
  =\partial_z\left(
    \frac{\phi_\alpha \phi_\beta-c_{\alpha \beta}^{\ \gamma}\phi_\gamma}{\p_z\lambda^Q}\right),
 \qquad \phi_\alpha =\left.\partial_\alpha \lambda^Q\right|_z.
\end{equation}
At $d=0$ this gives
$\partial_\beta \partial_\gamma h_{\alpha,0}=\partial_\alpha \partial_\beta \partial_\gamma F_0^Q$.
Consequently the holomorphic function
$f_\alpha\coloneqq\partial_\alpha F_0^Q-h_{\alpha,0}$ satisfies
$\partial_\beta\partial_\gamma f_\alpha=0$ for all flat indices
$\beta,\gamma$. Thus its first derivatives are constant, and on the
connected coordinate neighbourhood it's linear in the variables $t^\gamma$.
We have
\[
 E_Qf_\alpha =(d_Q-d_\alpha)f_\alpha .
\]
Since $d_Q-d_\alpha>0$, $\p_\beta f_{\alpha}$ can be nonzero only if
$d_\beta=d_Q-d_\alpha$.
At the same time $d_\beta \le 1+1/k_0$.

Equality $d_Q-d_\alpha=1+1/k_0$ holds if and only if $\alpha=(j,1)$. Then
\[
 f_{(j,1)}=\sum_i  b_{i j}^Qr_i .
\]
For all other $\alpha$ we have $f_\alpha=0$.
This proves that $H_{\alpha,0}=\partial_\alpha F_0^Q$.

The corrections in Eq.~\eqref{equation:cal-chosen-calibration} are constant
linear combinations of $h_{(i,0),d-1}$ with degree lowered
by one.
For $1\le j\le M$, $\beta,\gamma\in I^Q$ and $d\ge1$ we have
\[
\begin{aligned}
 \partial_\beta\partial_\gamma H_{(j,1),d}
 &=\sum_{\delta\in I^Q}c_{\beta\gamma}^{\ \delta}
   \left(\partial_\delta h_{(j,1),d-1}
       +\sum_{i=1}^M b^Q_{ij}\partial_\delta h_{(i,0),d-2}\right)
       % \\
 % &
 =\sum_{\delta\in I^Q}c_{\beta\gamma}^{\ \delta}
                         \partial_\delta H_{(j,1),d-1}.
\end{aligned}
\]
For $\alpha\in I^Q\setminus\{(j,1):1\le j\le M\}$ the same
identity holds because $H_{\alpha,d}=h_{\alpha,d}$.
At $d=0$, for every $\alpha,\beta,\gamma\in I^Q$,
\[
 \partial_\beta\partial_\gamma H_{\alpha,0}
 =\partial_\alpha\partial_\beta\partial_\gamma F_0^Q
 =\sum_{\delta\in I^Q}c_{\beta\gamma}^{\ \delta}\eta_{\alpha\delta}
 =\sum_{\delta\in I^Q}c_{\beta\gamma}^{\ \delta}
                                  \partial_\delta H_{\alpha,-1}.
\]
For the unit identity, if $1\le j\le M$ and $d\ge1$,
\[
 \partial_{(0,1)}H_{(j,1),d}
 =h_{(j,1),d-1}+\sum_{i=1}^M b^Q_{ij}h_{(i,0),d-2}
 =H_{(j,1),d-1}.
\]
For the other indices it is the unit identity for $h$.
At $d=0$, the unit normalization of $F_0^Q$ gives
\[
 \partial_{(0,1)}H_{\alpha,0}
 =\partial_\alpha\partial_{(0,1)}F_0^Q
 =\sum_{\beta\in I^Q}\eta_{\alpha\beta}t^\beta
 =H_{\alpha,-1},\qquad \alpha\in I^Q.
\]
This proves Eq.~\eqref{equation:cal-closed-recursion}.

The quasihomogeneity \eqref{equation:gen-closed-euler} follows from Eq.~\eqref{equation:cal-scalar-euler}.

It remains to prove symplecticity~\eqref{equation:closed-cal-symplectic-condition}. The columns of the calibration matrix series $Y$ are
\begin{equation}
 Y_\alpha (\zeta)=\eta^{-1}\dd\sum_{\ell\ge0}H_{\alpha,\ell-1}\zeta^\ell.
\end{equation}
Put $G(\zeta)=Y(-\zeta)^T\eta Y(\zeta)=\sum_{\ell\ge0}G_\ell\zeta^\ell$. Let $C_\alpha$ be the matrices of the Frobenius structure multiplication operators.
Since $C_\alpha^T\eta=\eta C_\alpha $, the flatness equation gives
\[
 \partial_\alpha G=(-\zeta Y(-\zeta)^TC_\alpha^T)\eta Y(\zeta)
                  +Y(-\zeta)^T\eta(\zeta C_\alpha Y(\zeta))=0.
\]
Thus every $G_\ell$ is constant in the flat variables.
We have $G_0=\eta$ by construction. Moreover
$\eta Y_1=(\partial_\alpha \partial_\beta F_0^Q)_{\alpha,\beta}$ what gives $G_1=\eta Y_1-Y_1^T\eta=0$.

Using $\mu^T\eta+\eta\mu=0$ and $E_QG=0$ gives
\[
 0=\zeta\partial_\zeta G+\mu^TG+G\mu
                         -\zeta R_1^TG+\zeta GR_1.
\]
Its degree-$\ell$ component is
\[
 (\ell+\mu^\alpha+\mu^\beta)(G_\ell)_{\alpha \beta}
       =(R_1^TG_{\ell-1}-G_{\ell-1}R_1)_{\alpha \beta}.
\]
For $\ell\ge2$ the multiple on the left is positive. Starting from $G_1=0$, induction gives
$G_\ell=0$ for all $\ell\ge2$. Hence $G(\zeta)=\eta$,
which is the required symplectic condition.
\end{proof}

\subsubsection{Computing the residue constants.}
Choose the logarithm branches so that
$\log\lambda^Q=k_0\log z-\log k_0+O(z^{-2})$ at infinity and
$\log\lambda^Q=-k_i \log(z-q_i)+\log v_{i,k_i}+O(z-q_i)$
at the finite pole $q_i$. Put $c_0\coloneqq(\log k_0)/k_0$.
Since $\partial_{r_i}\lambda^Q=(z-q_i)^{-1}$, differentiating
Eq.~\eqref{equation:cal-ma-log-functions} with $d=0$ gives
\begin{equation}\label{equation:cal-diagonal-constant}
 \partial_{r_i}h_{(i,1),0}
    =\frac1{k_i}\log v_{i,k_i}-c_0,
 \qquad
 b_{i i}^Q=\partial_{r_i}^2F_0^Q
           -\frac1{k_i}\log v_{i,k_i}+c_0.
\end{equation}
Indeed, the contributions from infinity and $q_i $ are $-c_0$ and
$\log v_{i,k_i}/k_i $. The contour integral summand vanishes because
$\ell_i (z)\,\dd z/(z-q_i)=\dd(\ell_i (z)^2/2)$ on the contour.
For $i \ne j $, the same calculation gives
\begin{equation}\label{equation:cal-offdiagonal-constant}
 \partial_{r_i}h_{(j,1),0}=\log(q_i-q_j)-c_0,
 \qquad
 b_{i j}^Q=\partial_{r_i}\partial_{r_j}F_0^Q
                  -\log(q_i-q_j)+c_0.
\end{equation}
Here the logarithm is the branch of $\ell_j $ at $q_i $.
The residue at $q_j $ contributes zero. The negatively oriented
boundary of the complement of $U_{0j}$ contributes
$\log(q_i-q_j)$.

\begin{example}\label{example:cal-example-simple}
Let $Q=\{2,1\}$ and write $t=t_{0,1}$, $q=q_1$, $r=r_1$.
We have
\[
 \lambda^Q(z)=\frac{z^2}{2}+t+\frac{r}{z-q},\qquad
 F_0^Q=\frac{t^3}{6}+tqr+\frac{rq^3}{6}
                       +\frac{r^2}{2}\left(\log r-\frac32\right).
\]
The nonzero metric entries are $\eta_{tt}=\eta_{qr}=1$.
With the branches just specified, the $d=0$ scalar functions
are
\[
 \begin{aligned}
 h_{(0,1),0}&=\frac{t^2}{2}+qr,
 \quad
 h_{(1,0),0} = r\left(t+\frac{q^2}{2}\right),
 \\
 h_{(1,1),0}&=tq+\frac{q^3}{6}
                  +r\left(\log r-1-\frac{\log2}{2}\right).
 \end{aligned}
\]
Consequently
\begin{align*}
     b_{11}^Q &= \frac{\log2}{2},\qquad
 H_{(1,1),0}=h_{(1,1),0}+b_{11}^Qr=\partial_rF_0^Q,
    \\
  h_{(1,0),1}
  &= \res_{z=q}\frac{(\lambda^Q)^3}{6}\,\dd z
  =\frac r2\left(t+\frac{q^2}{2}\right)^2+\frac{qr^2}{2}.
\end{align*}
\end{example}

\begin{example}
\label{example:cal-example-double}
Let $Q=\{2,2\}$ and put $t=t_{0,1}$, $q=q_1$, $r=r_1$,
$\tau=t_{1,2}$. Eq.~\eqref{equation:flat-coordinates-i} gives
$\tau=2\sqrt{v_{1,2}}$, so
\[
 \lambda^Q(z)=\frac{z^2}{2}+t+\frac{r}{z-q}
                         +\frac{\tau^2}{4(z-q)^2}.
\]
Here $\eta_{tt}=\eta_{qr}=1$ and $\eta_{\tau\tau}=1/2$. The Genus zero primary potential reads
\[
 F_0^Q=\frac{t^3}{6}+tqr+\frac{rq^3}{6}
       +\frac{\tau^2}{4}\left(t+\frac{q^2}{2}\right)
       +\frac{r^2}{2}\log\tau.
\]
The scalar functions are
\[
 \begin{aligned}
 h_{(0,1),0}&=\frac{t^2}{2}+qr+\frac{\tau^2}{4},
 \quad
 h_{(1,0),0} =r\left(t+\frac{q^2}{2}\right)+\frac{q\tau^2}{4},
 \quad
 h_{(1,2),0}=\frac{\tau}{2}\left(t+\frac{q^2}{2}\right)
                                      +\frac{r^2}{2\tau},
                                    \\
 h_{(1,1),0}&=tq+\frac{q^3}{6}
                  +r\left(\log\tau-\frac32\log2\right).
 \end{aligned}
\]
Thus
\[
 b_{11}^Q=\frac32\log2,\qquad
 H_{(1,1),0}=h_{(1,1),0}+\frac32(\log2)r=\partial_rF_0^Q.
\]
Note that we have
$\partial_rh_{(1,1),0}=\log\tau-\tfrac32\log2$ and the correction summand
is needed to obtain precisely $\log\tau$.
More generally, for $k_i \ge2$ and the normalization
$\partial_{r_i}^2F_0^Q=\log t_{i,k_i}$, the identity
$v_{i,k_i}=(t_{i,k_i}/k_i)^{k_i}$ gives
\[
 b_{i i}^Q=\log k_i+\frac{\log k_0}{k_0}.
\]
\end{example}

\begin{example}
\label{example:cal-example-two-poles}
Take $Q=\{2,1,1\}$ and
\[
 \lambda^Q(z)=\frac{z^2}{2}+t
                  +\frac{r_1}{z-q_1}+\frac{r_2}{z-q_2}.
\]
The genus zero primary potential reads
\[
 F_0^Q=\frac{t^3}{6}
   +\sum_{i =1}^2r_i \left(tq_i+\frac{q_i^3}{6}\right)
   +\frac12\sum_{i =1}^2r_i^2\left(\log r_i-\frac32\right)
   +r_1r_2\log(q_1-q_2).
\]
Represent $b_{i j}^Q$ by the matrix with row index $i $ and column index $j $.
Eq.~\eqref{equation:cal-diagonal-constant} and \eqref{equation:cal-offdiagonal-constant} give,
\[
 (b_{i j}^Q)_{i,j =1}^2
   =\begin{pmatrix}
      \frac{\log2}{2}&\frac{\log2}{2}\\[2pt]
      \frac{\log2}{2}-\pi\mathrm i&\frac{\log2}{2}
     \end{pmatrix}.
\]
For instance,
$\partial_{r_2}h_{(1,1),0}
=\log(q_2-q_1)-\tfrac12\log2$, whereas
$\partial_{r_2}\partial_{r_1}F_0^Q=\log(q_1-q_2)$.
The entry $b_{21}^Q$ removes exactly their constant difference.
The corrected functions satisfy
$\partial_{r_2}H_{(1,1),0}=\partial_{r_1}H_{(2,1),0}$.
Changing the logarithm branches changes the displayed constants.
The chosen branches and primary representative specify them completely.
\end{example}

\subsection{Restrictions of the calibration}
\label{subsection:cal-regular-frame}
Let $K = \{ k_0,\dots,k_N \}$ and $L = K\sqcup\{\knew\}$ with $\knew\ge2$. Consider the Dubrovin--Frobenius manifolds $\H_{0;K}$ and $\H_{0;L}$.
Write
$s=t_{N+1,0}$, $a=t_{N+1,1}$ and
$\mathbf t_\perp=(t_{N+1,2},\ldots,t_{N+1,\knew})$. We have
\[
 I^L=I^K\sqcup\{s,a\}
           \sqcup\{(N+1,2), \dots , (N+1,k_{N+1}) \}.
\]
Here $s$ and $a$ abbreviate the indices $(N+1,0)$ and $(N+1,1)$,
respectively.

Choosing compatible logarithm branches we have $b^L_{i j}=b^K_{i j}$ for $i,j \le N$.
These are choices of the same quadratic terms, not a new
normalization after restriction. Put $b^L_{i,(j,1)}=b^L_{ij}$ for $1\le i,j\le N+1$ and $b^L_{i\alpha}=0$ for all other $\alpha\in I^L$.
For $\alpha \in I^K$ we have
\begin{equation}\label{equation:cal-closed-old-family}
 H^L_{\alpha,d}=h^L_{\alpha,d}
   +\sum_{i =1}^{N}b^K_{i \alpha}H^L_{(i,0),d-1}
   +b^L_{N+1,\alpha}H^L_{s,d-1},\qquad d\ge0.
\end{equation}

\begin{lemma}
\label{lemma:cal-inversion}
Set
\[
 c_i \coloneqq \frac{\tnew{\knew - i+1}} \knew \quad (1\le i \le \knew-1),\qquad
 c_{\knew}\coloneqq \frac a\knew.
\]
Then for $\H_{0;L}$ holds
\begin{equation}\label{equation:cal-qformula}
 \vnew{j} = \frac\knew j  [\xi^{-\knew}]
         \left(\sum_{i =1}^{\knew} c_i  \xi^{-i}\right)^j,
 \qquad 1\le j \le \knew.
\end{equation}
The notation $[\xi^{-\knew}]$ extracts the indicated Laurent
coefficient. In particular, $\vnew{1}=a$. For $j \ge2$, the coefficient
$\vnew{j}$ is
independent of $a$ . Moreover,
\begin{equation}\label{equation:cal-q2}
 \begin{aligned}
 \vnew{2}&=\frac1{2\knew}\sum_{\substack{i+j =\knew+2\\i,j \ge2}}\tnew{i}\tnew{j}
     =\frac12\eta_{\tnew{i}\tnew{j}}\tnew{i}\tnew{j}.
 \end{aligned}
\end{equation}
The flat coordinates indexed by $I^K$ remain those of $\lamK$ and do not depend on the variables indexed by $I^L \setminus I^K$.
\end{lemma}
\begin{proof}
The inverse-series computation is the one used in
\cite[proof of Proposition~3.1, Eq.~(3.1)]{BasalaevWhitham2025}.
We spell it out in the present flat-coordinate convention.
On a punctured chart near the new pole, take
$\xi\coloneqq (\lamL)^{1/\knew}$ and write the inverse series
\[
 z-s=\sum_{k\ge1}c_k\xi^{-k}.
\]
Changing variables gives $\res_{z=s} \xi^k\,\dd z=kc_k$ for all $k \ge 1$.
This yields the stated coefficients $c_1,\ldots,c_{\knew}$.
Make the same substitution in
\[
 \vnew{j}=\res_{z=s}
          \lamL(z)(z-s)^{j-1}\,\mathrm dz
\]
and integrate by parts. The coefficient of $\xi^{-\knew}$ in
$(z-s)^j $ gives Eq.~\eqref{equation:cal-qformula}. Only $c_i$ with $1\le i\le\knew-j+1$ can occur in it.
For $j \ge2$, this
excludes $c_{\knew}=a/\knew$ and proves independence of $a$.
Collecting coefficients gives Eq.~\eqref{equation:cal-q2}.
\end{proof}

In what follows denote by $H^K_{\alpha,d}$ and $H^L_{\alpha,d}$ the calibration functions of Proposition~\ref{proposition:cal-completion} for the Hurwitz--Frobenius manifolds $\H_{0;K}$ and $\H_{0;L}$ respectively.

\begin{lemma}
\label{lemma:cal-regular}
Fix $\alpha\in I^K$ and $d\ge-1$. The restrictions below set
$a=0$ and every component of $\mathbf t_\perp$ to zero.
The variables $s$ and $t=(t^\alpha)_{\alpha\in I^K}$ remain free.
\begin{enumerate}
\item[(i)] The functions $H^L_{\alpha,d}$ and $H^L_{s,d}$ extend
holomorphically in $(a,\mathbf t_\perp)$ to zero, with coefficients
holomorphic in $(t,s)$ on $\H_{0;K}^{\mathrm{ext}}$.
\item[(ii)] Their restrictions are
\[
 \begin{aligned}
 \left.H^L_{\alpha,d}\right|_{a=\mathbf t_\perp=0}&=H^K_{\alpha,d},
 \quad
 \left.H^L_{s,d}\right|_{a=\mathbf t_\perp=0}&=0.
 \end{aligned}
\]
\item[(iii)] For every $2\le j \le k_{N+1}$,
\[
 \begin{aligned}
 \left.\partial_{t_{N+1,j}}H^L_{\alpha,d}\right|_{a=\mathbf t_\perp=0}&=0,
 \quad
 \left.\partial_{t_{N+1,j}}H^L_{s,d}\right|_{a=\mathbf t_\perp=0}=0.
 \end{aligned}
\]
The quadratic terms at $a=0$ are
\begin{align}
 \left.H^L_{\alpha,d}\right|_{a=0}
 &=H^K_{\alpha,d}+v_{N+1,2}
       \left.\partial_s\partial_aH^L_{\alpha,d}\right|_{a=\mathbf t_\perp=0}
       +O(|\mathbf t_\perp|^3),\label{equation:cal-second-old}\\
 \left.H^L_{s,d}\right|_{a=0}
 &=v_{N+1,2}\left.\partial_s\partial_aH^L_{s,d}\right|_{a=\mathbf t_\perp=0}
       +O(|\mathbf t_\perp|^3).\label{equation:cal-second-new}
\end{align}
\end{enumerate}
\end{lemma}

\begin{proof}
\emph{Part (i).}
Fix $(t_\ast,s_\ast)\in\H_{0;K}^{\mathrm{ext}}$ and work in its small
neighbourhood.
Use the flat coordinates $(a,\mathbf t_\perp)$ and the polynomial
expressions for $v_{N+1,j}$, $1\le j\le k_{N+1}$, of
Lemma~\ref{lemma:cal-inversion}. Write
\[
 \Delta(z)=\sum_{j=1}^{k_{N+1}}\frac{v_{N+1,j}}{(z-s)^j},
 \qquad\lambda^L=\lambda^K+\Delta.
\]

\emph{The indices $(0,j)$ and the finite-pole indices $(i,j)$ with $j\ne1$.}
Let $z_0^L,z_i^L$ be the distinguished local coordinates of $\H_{0;L}$ in the neighbourhood of $\infty$ and $q_i$ as in  Section~\ref{subsection:cal-coordinates}.
Then
\[
\begin{aligned}
 & z=z_0^L+O\bigl((z_0^L)^{-1}\bigr),
 \quad
 z-q_i = v_{i,k_i}^{1/k_i}(z_i^L)^{-1}
                  +O\bigl((z_i^L)^{-2}\bigr),
\end{aligned}
\]
The leading coefficients remain nonzero at $a=\mathbf t_\perp=0$.
The inverse Laurent coefficients are holomorphic in
$(t,s,a,\mathbf t_\perp)$ by the inverse function theorem. For the exponents $\nu$ in the residue
definitions, the relevant $k_i\nu$ is a nonnegative integer.
Changing variables in the residue and integrating by parts gives
\[
\begin{aligned}
 \res_{z=q_i}(\lambda^L)^\nu\,\dd z
   &=k_i\nu\,[(z_i^L)^{-k_i\nu}](z-q_i),\\
 \res_{z=\infty}(\lambda^L)^\nu\,\dd z
   &=k_0^{-\nu}(k_0\nu)\,
                              [(z_0^L)^{-k_0\nu}]z.
\end{aligned}
\]
Here the brackets extract coefficients of the inverse Laurent series. The flat coordinates are obtained from these
same inverse Laurent series in
Eq.~\eqref{equation:flat-coordinates-0}--\eqref{equation:flat-coordinates-i}.
Thus the residue definitions, with their fixed scalar prefactors,
are holomorphic in the parameters for each $h^L_{\alpha,d}$ with one of these indices.

\emph{The indices $(i,1)\in I^K$.}
In Eq.~\eqref{equation:cal-ma-log-functions}, use
$z_i^L=(\lambda^L)^{1/k_i}$ in the residue at $q_i$,
$1\le i\le N$, and $z_0^L=(k_0\lambda^L)^{1/k_0}$ in the
residue at infinity. With the compatible
branches fixed in Section~\ref{subsection:cal-ma-functions},
\[
\begin{aligned}
 \frac{\log\lambda^L}{k_i}+\log(z-q_i)
   &=\log\bigl((z-q_i)z_i^L\bigr),\\
 \frac{\log\lambda^L}{k_0}-\log(z-q_i)
   &=\log\frac{z_0^L}{z-q_i}-\frac{\log k_0}{k_0}.
\end{aligned}
\]
The product $(z-q_i)z_i^L$ extends holomorphically and has nonzero
value $v_{i,k_i}^{1/k_i}$ at $q_i$. The quotient
$z_0^L/(z-q_i)$ extends holomorphically and has value $1$ at infinity.
Consequently the displayed logarithms are holomorphic germs in
the corresponding local parameters and in $(t,s,a,\mathbf t_\perp)$.

For the remaining summand, choose the joining region $U_{0i}$ of
Eq.~\eqref{equation:cal-log-contours} for the profile $K$ so that its closure
avoids a small neighbourhood of $s_*$. After shrinking the parameter
neighbourhood, keep $\gamma_{0i}=\partial U_{0i}$ fixed with its
stated orientation and the chosen branch of $\ell_i(z)$.
The last term of Eq.~\eqref{equation:cal-ma-log-functions} is precisely
\[
 -\frac1{2\pi\mathrm i}\oint_{\gamma_{0i}}
       \frac{(\lambda^K(z)+\Delta(z))^{d+1}}{(d+1)!}
                           \ell_i(z)\,\dd z.
\]
Since $d+1\ge0$ is an integer, its integrand is polynomial in
$(a,\mathbf t_\perp)$ and holomorphic in the remaining parameters along
this fixed curve. This proves holomorphicity of $h^L_{(i,1),d}$.

\emph{The index $s$.}
Put $P_d(X)=X^{d+2}/(d+2)!$. We have
\[
 H^L_{s,d}=\res_{z=s}P_d(\lambda^K(z)+\Delta(z))\,\dd z.
\]
Because $P_d$ is a polynomial and $\lambda^K$ is holomorphic at
$s$, this residue is polynomial in $(a,\mathbf t_\perp)$. Its coefficients
use only finitely many series coefficients of $\lambda^K$ at $s$
and are holomorphic in $(t,s)$.
The additional summands in Eq.~\eqref{equation:cal-closed-old-family} are constant
linear combinations of functions already treated.
Thus $H^L_{\alpha,d}$ is holomorphic as well. This proves Part~(i) in the flat coordinates $(a,\mathbf t_\perp)$.

\emph{Part~(ii).}
The local germs at $a=\mathbf t_\perp=0$ in every residue
formula of $\lambda^L$ become exactly those for $\lambda^K$. For $h_{(i,1),d}$ the last contour term also becomes its value for $Q=K$,
with the same curve and branch. Hence
$h^L_{\alpha,d}|_{a=\mathbf t_\perp=0}=h^K_{\alpha,d}$.
The residue defining $H^L_{s,d}$ vanishes because
$P_d(\lambda^K)$ is holomorphic at $s$.
In Eq.~\eqref{equation:cal-closed-old-family}, $b^L_{i\alpha}=b^K_{i\alpha}$ for
$1\le i\le N$, and its last summand restricts to zero.
This proves Part~(ii) for $d\ge0$. For $d=-1$, the same restrictions
follow directly from the initial values:
$H^L_{\alpha,-1}=H^K_{\alpha,-1}$ for $\alpha\in I^K$ and
$H^L_{s,-1}=a$, which vanishes at $a=0$.

\emph{Part (iii).}
By Eq.~\eqref{equation:cal-qformula}, $v_{N+1,j}$ has ordinary degree $j$ in
$\mathbf t_\perp$ for $j\ge2$, independently of $a$, while
$v_{N+1,1}=a$. Substitution into the holomorphic functions in Part~(i) above
shows that their first derivatives with respect to $\mathbf t_\perp$ vanish at
$a=\mathbf t_\perp=0$. At $a=0$, the only term of ordinary
degree two in $\mathbf t_\perp$ is that linear in $v_{N+1,2}$.

Consider a function $f(\lambda^L(z),z)$. With $(t,s,z)$ fixed, Eq.~\eqref{equation:cal-qformula} gives
\[
\begin{aligned}
 \left.f(\lambda^L,z)\right|_{a=0}
 ={}&f(\lambda^K,z)
  +\frac{1}{2k_{N+1}} \displaystyle\sum_{\substack{i+j=k_{N+1}+2\\2\le i,j\le k_{N+1}}}
                     t_{N+1,i}t_{N+1,j}
       \frac{\partial_\Lambda f(\lambda^K,z)}{(z-s)^2}
  +O(|\mathbf t_\perp|^3).
\end{aligned}
\]
Since $\partial_a\lambda^L=(z-s)^{-1}$ and
$\left.\partial_s\lambda^L\right|_{a=\mathbf t_\perp=0}=0$,
\[
 \left.\partial_s\partial_a f(\lambda^L,z)
                       \right|_{a=\mathbf t_\perp=0}
       =\frac{\partial_\Lambda f(\lambda^K,z)}{(z-s)^2}.
\]
The derivatives commute with the residues at $q_i$, $1\le i\le N$,
and infinity, and with the fixed integrals along $\gamma_{0i}$.
We get
\[
 \res_{z=s}\frac{P_d'(\lambda^K(z))}{(z-s)^2}\,\dd z
   =\partial_s[P_d'(\lambda^K(s))]
   =\left.\partial_s\partial_aH^L_{s,d}
                          \right|_{a=\mathbf t_\perp=0}.
\]
For $d\ge0$, the same calculation applies to the correction terms
in Eq.~\eqref{equation:cal-closed-old-family}. At $d=-1$, use the linear
initial values. Eq.~\eqref{equation:cal-q2} now gives
Eq.~\eqref{equation:cal-second-old} and~\eqref{equation:cal-second-new}, the other
terms have degree at least three in $\mathbf t_\perp$.
This proves Part~(iii).
\end{proof}

\subsection{The induced open row}
\label{subsection:cal-open-row}

We now obtain an open calibration by differentiating in $a$ the single
closed calibration of $\H_{0;L}$. Each restriction
below sets $a=0$ and
$\mathbf t_\perp=(t_{N+1,2},\ldots,t_{N+1,k_{N+1}})=0$,
as in Lemma~\ref{lemma:cal-regular}. The variables
$s$ and $t=(t^\alpha)_{\alpha\in I^K}$ remain free.

Define
\begin{equation}
 \begin{aligned}
 \Phi_{\alpha,d}&\coloneqq
       \left.\partial_aH^L_{\alpha,d}\right|_{a=\mathbf t_\perp=0},
       \quad
       \Phi_{s,d}&\coloneqq
       \left.\partial_aH^L_{s,d}\right|_{a=\mathbf t_\perp=0},
                       &&\forall \alpha\in I^K,\ d\ge-1.
 \end{aligned}
\end{equation}
We have immediately from the definition
\begin{equation}\label{equation:cal-h-position}
 \Phi_{\alpha,-1}=0,\qquad \Phi_{s,-1}=1,\qquad
 \Phi_{s,d}=\frac{\lambda^K(s;t)^{d+1}}{(d+1)!} \quad \forall d \ge 0.
\end{equation}

In the following proposition we use the calibration matrices $\Omega$ fixed above. However we need those for the different Hurwitz--Frobenius manifolds: both $\H_{0;K}$ and $\H_{0;L}$. In order to make the distinction consider additional superscript:
\[
    \Omega^{K;\delta,0}_{\alpha,d}, \quad \text{and} \quad \Omega^{L;\delta,0}_{\alpha,d}.
\]
We also assume $\Omega^{K;\mu,0}_{s,d}\coloneqq0$ for $\mu\in I^K$ and $d\ge-1$.

\begin{proposition}\label{proposition:open-calibration-derivation}
For $\alpha\in I^K\cup\{s\}$ and $d\ge-1$, the functions
$\Phi_{\alpha,d}$ are holomorphic locally in $(t,s)$ on
$\H_{0;K}^{\mathrm{ext}}$.
They give a homogeneous open calibration
of the prescribed open extension $F^o$ in the sense of
Section~\ref{section: open extension and calibration}.

In particular, they satisfy the following properties.
\begin{enumerate}
\item[(i)] For $\alpha\in I^K\cup\{s\}$, $\delta\in I^L$ and $d\ge-1$ we have
\begin{equation}\label{equation:cal-restricted-calibration-components}
 \left.\Omega^{L;\delta,0}_{\alpha,d}\right|_{a=\mathbf t_\perp=0}
 =\begin{cases}
    \Omega^{K;\mu,0}_{\alpha,d}(t),&\delta =\mu\in I^K,
    \\
    \Phi_{\alpha,d}(t,s),&\delta = (N+1,0) = s,
    \\
    0,&\delta = (N+1,1) =a\text{ or }\delta =(N+1,j),\ 2\le j \le k_{N+1}.
   \end{cases}
\end{equation}
\item[(ii)] For $d=0$ we have
\begin{equation}\label{equation:cal-bb-open-primary}
 \Phi_{\alpha,0}=\partial_\alpha F^o\quad \forall \alpha \in I^K\cup\{s\},
 \qquad \Phi_{(0,1),0}=s.
\end{equation}
For any $\alpha  \in I^K$ and all $d\ge0$ we have:
\begin{equation}\label{equation:cal-open-b-formula}
 \begin{aligned}
 \Phi_{\alpha,d}
  ={}&\left.\left(\partial_a h^L_{\alpha,d}
       +\sum_{i =1}^N b^K_{i \alpha}\partial_aH^L_{(i,0),d-1}\right)\right|_{a=\mathbf t_\perp=0}
%        \\
%     &
    +b^L_{N+1,\alpha}\frac{\lambda^K(s;t)^d}{d!}.
 \end{aligned}
\end{equation}
The functions $\Phi_{\alpha,d}$ and the constants
$b^L_{N+1,\alpha}$ are independent of
$k_{N+1}\ge2$.
\item[(iii)] For all $\alpha,\beta \in I^K\cup\{s\}$ and $d\ge0$ we have
\begin{align}
 \partial_\beta \Phi_{\alpha,d}
   &=\sum_{\mu\in I^K}(\partial_\beta \partial_\mu F^o)\Omega^{K;\mu,0}_{\alpha,d-1}
          +(\partial_\beta \partial_s F^o)\Phi_{\alpha,d-1}.
 \label{equation:cal-bb-open-recursion}
\end{align}
For
$\mu^\alpha\coloneqq\tfrac{1}{2}+\tfrac{1}{k_0}-d_\alpha$
holds:
\begin{equation}\label{equation:cal-bb-open-homogeneity}
 E^o\Phi_{\alpha,d}
  =\left(d+\frac12+\mu^\alpha \right)\Phi_{\alpha,d}
      +\sum_{\beta \in I^K\cup\{s\}}
                   \Phi_{\beta,d-1}(\widetilde R_1)^\beta {}_\alpha,
 \qquad d\ge0.
\end{equation}
Here $\widetilde R_1$ is indexed by $I^K\cup\{s\}$, its
$I^K\times I^K$ block is $R_1^K$, its column with index $s$ is zero,
and its remaining nonzero entries are
\[
 (\widetilde R_1)^s{}_{(i,1)}=\frac1{k_0}\quad(1\le i \le N).
\]
All $\widetilde R_\ell$ with $\ell\ge2$ vanish.
\end{enumerate}

\end{proposition}

\begin{proof}
\emph{Part~(i).} Note that $\eta^L$ is the direct sum of the $I^K\times I^K$ block coinciding with $\eta^K$ and the additional block coming from the $(N+1)$st finite pole. We have
$(\eta^L)^{as}=(\eta^L)^{sa}=1$. Consequently
\[
 \Omega^{L;s,0}_{\alpha,d}=\partial_aH^L_{\alpha,d},\qquad
 \Omega^{L;a,0}_{\alpha,d}=\partial_sH^L_{\alpha,d},\qquad
 \Omega^{L;(N+1,i),0}_{\alpha,d}
   =\sum_{j=2}^{k_{N+1}}(\eta^L)^{(N+1,i),(N+1,j)}
                            \partial_{t_{N+1,j}}H^L_{\alpha,d}.
\]
Part~(ii) of Lemma~\ref{lemma:cal-regular} gives the $I^K$ components and makes
the $a$--component zero. Its Part~(iii) makes every $\mathbf t_\perp$
component zero.
Eq.~\eqref{equation:cal-restricted-calibration-components} follows now by construction.

\emph{Part~(ii).}
We first prove Eq.~\eqref{equation:cal-bb-open-primary}.
Proposition~\ref{proposition:cal-completion} gives
$\partial_aH^L_{\alpha,0}=\partial_a\partial_\alpha F_0^L$.
By Part~(i) of Lemma~\ref{lemma:cal-regular}, this function extends holomorphically
to $a=\mathbf t_\perp=0$. Differentiating Eq.~\eqref{equation:cal-br-primary-restriction} we get
\[
 \Phi_{\alpha,0}
  =\left.\partial_aH^L_{\alpha,0}\right|_{a=\mathbf t_\perp=0}
  =\partial_\alpha F^o.
\]
In particular $\Phi_{(0,1),0}=s$ and
$\Phi_{s,0}=\lambda^K(s;t)$.

Next we prove Eq.~\eqref{equation:cal-open-b-formula} for every $d\ge0$.
Differentiate Eq.~\eqref{equation:cal-closed-old-family} by $a$ and restrict.
Its last summand gives by Eq.~\eqref{equation:cal-h-position}:
\[
 \left.\partial_a
  \bigl(b^L_{N+1,\alpha}H^L_{s,d-1}\bigr)
                         \right|_{a=\mathbf t_\perp=0}
   =b^L_{N+1,\alpha}\frac{\lambda^K(s;t)^d}{d!}.
\]
The other summands give exactly the first
term of Eq.~\eqref{equation:cal-open-b-formula}. This also proves the formula
at $d=0$, where $H^L_{s,-1}=a$.

It remains to prove independence of $k_{N+1}$.
Denote the first term of Eq.~\eqref{equation:cal-open-b-formula} by
\[
 A_{\alpha,d}(t,s)=
 \left.\left(\partial_a h^L_{\alpha,d}
   +\sum_{i=1}^{N}b^K_{i\alpha}\partial_aH^L_{(i,0),d-1}\right)
                                      \right|_{a=\mathbf t_\perp=0}.
\]
We have
\[
\begin{aligned}
 \left.\partial_a h^L_{(0,j),d}\right|_{a=\mathbf t_\perp=0}
 &=-\frac{k_0^{j/k_0}\Gamma(j/k_0)}{k_0\Gamma(d+1+j/k_0)}
      \res_{z=\infty}\frac{(\lambda^K)^{d+j/k_0}}{z-s}\,\dd z,
                          &&1\le j<k_0,\\
 \left.\partial_a h^L_{(i,0),d}\right|_{a=\mathbf t_\perp=0}
 &=\res_{z=q_i}\frac{(\lambda^K)^{d+1}}{(d+1)!(z-s)}\,\dd z,
                          &&1\le i\le N,\\
 \left.\partial_a h^L_{(i,j),d}\right|_{a=\mathbf t_\perp=0}
 &=\frac{\Gamma((j-1)/k_i)}{k_i\Gamma(d+1+(j-1)/k_i)}
      \res_{z=q_i}\frac{(\lambda^K)^{d+(j-1)/k_i}}{z-s}\,\dd z,
                          &&\substack{1\le i\le N,\\2\le j\le k_i}.
\end{aligned}
\]
For the indices $(i,1)$, $1\le i\le N$, the identity
\[
 \frac{\partial}{\partial\Lambda}
 \left[\frac{\Lambda^{d+1}}{(d+1)!}
                  (\log\Lambda-\mathfrak h_{d+1})\right]
 =\frac{\Lambda^d}{d!}(\log\Lambda-\mathfrak h_d)
\]
gives
\[
\begin{aligned}
 \left.\partial_a h^L_{(i,1),d}\right|_{a=\mathbf t_\perp=0}
 ={}&-\res_{z=\infty}\frac{(\lambda^K)^d}{d!(z-s)}
       \left(\frac{\log\lambda^K-\mathfrak h_d}{k_0}
                                                  -\ell_i(z)\right)\dd z\\
 &+\res_{z=q_i}\frac{(\lambda^K)^d}{d!(z-s)}
       \left(\frac{\log\lambda^K-\mathfrak h_d}{k_i}
                                                  +\ell_i(z)\right)\dd z
 -\frac1{2\pi\mathrm i}\oint_{\gamma_{0i}}
            \frac{(\lambda^K)^d\ell_i(z)}{d!(z-s)}\,\dd z.
\end{aligned}
\]
The correction terms in $A_{\alpha,d}$ use
\[
 \left.\partial_aH^L_{(i,0),d-1}\right|_{a=\mathbf t_\perp=0}
   =\res_{z=q_i}\frac{(\lambda^K)^d}{d!(z-s)}\,\dd z,
               \qquad 1\le i\le N,\quad d\ge0.
\]
For $d=0$ both sides are zero, since $H^L_{(i,0),-1}=r_i$.
All these formulae use only $\lambda^K$, $s$, the fixed branches
and contours, and $b^K_{i\alpha}$ in $A_{\alpha,d}$.
They are therefore independent of $k_{N+1}$.
At $d=0$, Eq.~\eqref{equation:cal-bb-open-primary} gives
\[
 b^L_{N+1,\alpha}=\partial_\alpha F^o-A_{\alpha,0}.
\]
Its right-hand side is independent of $k_{N+1}$.
Eq.~\eqref{equation:cal-open-b-formula} now proves the same
independence for $\Phi_{\alpha,d}$ in every degree.

\emph{Part (iii).}
For $\alpha,\beta\in I^K\cup\{s\}$ we have
\[
 \partial_\beta\partial_aH^L_{\alpha,d}
 =\sum_{\varepsilon,\delta\in I^L}
  (\partial_a\partial_\beta\partial_\varepsilon F_0^L)
  (\eta^L)^{\varepsilon\delta}\partial_\delta H^L_{\alpha,d-1}.
\]
There are four contributions in this sum, determined by the metric:
the block on $I^K\times I^K$, the pairs $(s,a)$ and $(a,s)$,
and the $\mathbf t_\perp$ block. The first restricts to
\[
 \sum_{\mu\in I^K}
       (\partial_\beta\partial_\mu F^o)
                           \Omega^{\mu,0}_{\alpha,d-1}
\]
by Parts~(i) and (ii) above. The pair
$(\varepsilon,\delta)=(s,a)$ summand restricts to
$(\partial_\beta\partial_sF^o)\Phi_{\alpha,d-1}$.
The pair $(a,s)$ vanishes already before restriction, since
\[
 \partial_\beta\partial_a^2F_0^L
   =\partial_\beta\log t_{N+1,k_{N+1}}=0
                   \qquad \forall \beta\in I^K\cup\{s\}.
\]

To complete the recursion proof, we must show that the $\mathbf t_\perp$
block also restricts to zero. It is the finite sum
\[
 \sum_{i,j=2}^{k_{N+1}}
  \partial_{t_{N+1,i}}(\partial_aH^L_{\beta,0})\,
  (\eta^L)^{(N+1,i),(N+1,j)}
  \partial_{t_{N+1,j}}H^L_{\alpha,d-1}.
\]
Its first factors are holomorphic by Part~(i) of Lemma~\ref{lemma:cal-regular},
the metric entries are constant, and the last factors restrict
to zero by Part~(iii) of Lemma~\ref{lemma:cal-regular}. Therefore each product
has value zero after the restriction. Adding the two nonzero
contributions gives Eq.~\eqref{equation:cal-bb-open-recursion}. Its initial
values follow from Eq.~\eqref{equation:cal-h-position} and Part~(i) above.

\emph{Quasihomogeneity.}
It remains to prove Eq.~\eqref{equation:cal-bb-open-homogeneity}.
The $\H_{0;L}$ quasihomogeneity reads
\[
 E_LH^L_{\alpha,d}
  =(d+2+2/k_0-d_\alpha)H^L_{\alpha,d}
   +\sum_{i=1}^{N+1}H^L_{(i,0),d-1}(R_1^L)^{(i,0)}{}_{\alpha}.
\]
Apply $\partial_a$ to it and set $a=\mathbf t_\perp=0$.
The operator $E_L$ becomes $E^o$ on the restricted functions,
and the scalar coefficient becomes
\[
 d+2+2/k_0-d_\alpha-d_a
       =d+1+1/k_0-d_\alpha=d+\tfrac12+\mu^\alpha.
\]
The indices $(i,0)\in I^K$ give the block $R_1^K$,
and the index $s$ gives
$(\widetilde R_1)^s{}_{(i,1)}=1/k_0$ for $(i,1)\in I^K$.
There are no other entries. This completes the proof of Part~(iii).
\end{proof}

\subsection{Open genus-zero potential and open genus-zero recursion}
\label{subsection:cal-disk-subsection}
We now pass to descendants. In what follows we will call the coordinates $t_d^\alpha$ with $d \ge 1$ \textit{positive descendant variables}. It's instructive to distinguish them from  \textit{primary variables} $t_0^\alpha$ because of the different behaviour of the descendant potentials on these two sets of variables.

Consider the Hurwitz--Frobenius $\H_{0;K}$ with the fixed calibration as above, open extension $\H^{ext}_{0;K}$ and open calibration of Proposition~\ref{proposition:open-calibration-derivation}.
Throughout the rest of Section~\ref{section:cal-section}, $(v,u)$ denotes
the topological solution of the corresponding open principal hierarchy, namely Eq.~
\eqref{equation:cal-hodograph-old}--\eqref{equation:cal-hodograph-open} for the
induced calibration. It has components
$(v^\alpha)_{\alpha\in I^K}$ and $u$, its primary variables are $(t,s)$.

For the Hurwitz--Frobenius manifold $\H_{0;L}$ denote
\[
 \mathbf t_0^L := (t_0^\delta)_{\delta\in I^L}
      =\bigl((t^\alpha)_{\alpha\in I^K},s,a,\mathbf t_\perp\bigr).
\]
Let $\mathbf w_L=(w_L^\delta)_{\delta\in I^L}$ be the
topological solution of the principal hierarchy of $\H_{0;L}$
with the calibration fixed above. It is determined by
\[
 w_L^\delta=t_0^\delta+
     \sum_{\gamma\in I^L}\sum_{d\ge1}t_d^\gamma
          \Omega^{L;\delta,0}_{\gamma,d-1}(\mathbf w_L),
                     \qquad \forall\delta\in I^L.
\]

First set to zero the positive descendant variables whose indices
lie in $I^L\setminus(I^K\cup\{s\})$, namely the indices $(N+1,j)$, $1\le j\le k_{N+1}$.
Define the resulting series by
\begin{equation}\label{equation:cal-restricted-topological-solution}
 w^\delta(\mathbf t_0^L;\boldsymbol\tau_+)
  \coloneqq\left.w_L^\delta\right|_{
     t_m^\gamma=0\ (m\ge1,\ \gamma\in I^L\setminus(I^K\cup\{s\}))},
                    \qquad \forall\delta\in I^L.
\end{equation}
With $\mathbf w=(w^\delta)_{\delta\in I^L}$, these series satisfy
\begin{equation}\label{equation:cal-specialized-implicit-system}
 w^\delta=t_0^\delta+
   \sum_{\alpha\in I^K\cup\{s\}}\sum_{d\ge1}
      \tau_d^\alpha\Omega^{L;\delta,0}_{\alpha,d-1}(\mathbf w),
 \qquad
 \left.w^\delta\right|_{\boldsymbol\tau_+=0}=t_0^\delta.
\end{equation}
All primary variables $\mathbf t_0^L$ still vary at this stage.
The second substitution sets the primary coordinates
$a=\mathbf t_\perp=0$, after holomorphic extension. It leaves
$(t,s)$ and all the variables in $\boldsymbol\tau_+$ free.

\begin{proposition}
\label{proposition:cal-open-coefficients}
Consider the functions $\F_0^o$ and $\F_1^o$ defined by
Eq.~\eqref{equation:intro-extraction}. They satisfy
\begin{enumerate}
\item[(i)] $\mathcal F_0^o$ is the genus zero open descendant
potential of $\H_{0;K}$ in the induced open calibration. Restricted to the small phase space it coincides with $F^o$.

It satisfies
\begin{equation}\label{equation:cal-disk-derivatives}
 \partial_{t_d^\alpha}\mathcal F_0^o=\Phi_{\alpha,d}(v,u),\qquad
 \partial_{s_d}\mathcal F_0^o=\Phi_{s,d}(v,u)
                 =\frac{\lambda^K(u;v)^{d+1}}{(d+1)!},\qquad d\ge0,
\end{equation}
and the open genus-zero topological recursion relation \eqref{equation:cal-open-trr0}.
\item[(ii)] The genus one open descendant potential reads
\begin{equation}
 \mathcal F_1^o=\frac12\log\partial_su.
\end{equation}
Its small phase space restriction vanishes
\[
 \left.\mathcal F_1^o\right|_{
       t_d^\alpha=0,\ s_d=0\ (\alpha\in I^K,\ d\ge1)}=0.
\]
\item[(iii)] The genus one open descendant potential
satisfies the genus-one open topological recursion relation
\eqref{equation:gen-open-trr1}.
\end{enumerate}
\end{proposition}

We prove the three assertions separately: Part~(i) in this subsection,
Part~(ii) in Section~\ref{subsection:cal-annulus-subsection}, and Part~(iii) in
Section~\ref{subsection:cal-trr1-subsection}.

\begin{proof}[Proof of Proposition~\ref{proposition:cal-open-coefficients}(i)]
We first extend the series $w^\delta$
to $a=\mathbf t_\perp=0$ and identify their values there.
For all indices $\alpha\in I^K\cup\{s\}$ and
$\delta\in I^L$, Lemma~\ref{lemma:cal-regular} makes
\[
 \Omega^{L;\delta,0}_{\alpha,d-1}
       =\sum_{\varepsilon\in I^L}
         (\eta^L)^{\delta\varepsilon}\partial_\varepsilon
                                      H^L_{\alpha,d-1}
\]
holomorphic at this locus. The defining equation~\eqref{equation:cal-specialized-implicit-system} therefore has a unique
formal solution
$\mathbf w=\mathbf t_0^L+O(\boldsymbol\tau_+)$ with holomorphic
primary coefficients.
This argument applies to every finite collection of
variables, and uniqueness makes the resulting series compatible.
Substitution of Eq.~\eqref{equation:cal-restricted-calibration-components}
into that system gives
\begin{equation}\label{equation:cal-restricted-topological-value}
 \left.w^\delta\right|_{a=\mathbf t_\perp=0}
  =\begin{cases}
       v^\delta,&\delta\in I^K,\\
       u,&\delta=s,\\
       0,&\delta\in I^L\setminus(I^K\cup\{s\}).
    \end{cases}
\end{equation}
Indeed, the equations with the indices $\delta \in I^K\cup\{s\}$
become exactly the defining equations for $(v,u)$,
whereas all other components are zero.

We next identify the genus-zero open descendant potential
$\mathcal F_0^o$ from the formal residue shift in
Eq.~\eqref{equation:intro-extraction}. Apply the two-point identity \eqref{equation:gen-closed-primary-twopoint} for $\H_{0;L}$ with $\beta=a$.
After the substitution of Eq.~\eqref{equation:cal-restricted-topological-solution}, it reads
\begin{equation}\label{equation:cal-disk-residue-twopoint}
 \left.\partial_a\partial_{\tau_d^\alpha}\mathcal F_0^L
 \right|_{t_m^\gamma=0\ (m\ge1,\ \gamma\in I^L\setminus(I^K\cup\{s\}))}
       =(\partial_aH^L_{\alpha,d})(\mathbf w),
 \quad \alpha\in I^K\cup\{s\},\quad d\ge0.
\end{equation}
The derivatives are taken before restriction. By
Lemma~\ref{lemma:cal-regular} the function on the right extends
holomorphically to $a=\mathbf t_\perp=0$. Its value there is
$\Phi_{\alpha,d}(v,u)$ by
Eq.~\eqref{equation:cal-restricted-topological-value} and the definition of
$\Phi_{\alpha,d}$.

The genus-zero open potential $\mathcal F_0^o$ in
Eq.~\eqref{equation:intro-extraction} is the limit of
$\partial_a\mathcal F_{0,\rho}^L|_{a=0}$.
For every nonconstant monomial in $\boldsymbol\tau_+$, choose
one positive variable derivative in Eq.~\eqref{equation:cal-disk-residue-twopoint}.
Its right hand side proves that the coefficient has a
holomorphic pole removal limit. The coefficient with no positive descendant
variables tends to $F^o$ by Eq.~\eqref{equation:cal-br-primary-restriction}.
Thus the limit exists, has the derivatives
as in Eq.~\eqref{equation:cal-disk-derivatives} and the small phase space value $F^o$.
These are exactly the defining properties of the open genus-zero descendant potential.

The row $\Phi_{\alpha,d}$ and the implicit equations for $(v,u)$
are independent of $k_{N+1}$. Hence all coefficients of
$\mathcal F_0^o$ have this independence.

Finally differentiate
$\partial_{\tau_q^\beta}\mathcal F_0^o=\Phi_{\beta,q}(v,u)$.
We have
\[
 \partial_{\tau_{d+1}^\alpha}(v,u)
   =\sum_{\mu\in I^K}\Omega^{\mu,0}_{\alpha,d}(v)
                                      \partial_{t_0^\mu}(v,u)
       +\Phi_{\alpha,d}(v,u)\partial_s(v,u).
\]
The chain rule now gives genus-zero open TRR \eqref{equation:cal-open-trr0}. This completes the proof of Part~(i).
\end{proof}

\subsection{Genus-one open descendant potential}
\label{subsection:cal-annulus-subsection}

We now compute the genus-one open descendant potential
$\mathcal F_1^o$ of Eq.~\eqref{equation:intro-extraction}.

Let $A$ be a formal series in the positive descendant variables
$(t_d^\gamma)_{\gamma\in I^L,\ d\ge1}$, with coefficients
holomorphic in the primary coordinates
$\mathbf t_0^L=((t^\alpha)_{\alpha\in I^K},s,a,\mathbf t_\perp)$. We apply the following substitution
to $\mathcal F_0^L$ and its derivatives:
\begin{equation}\label{equation:cal-rho-substitution}
 \mathcal S_\rho[A]\coloneqq
 \left.A\right|_{\substack{
   t_d^\gamma=0\ (d\ge1,\ \gamma\in I^L\setminus(I^K\cup\{s\}))
   \\
   a=0,\quad t_{N+1,j}=0\ (2\le j<k_{N+1}),\quad
                     t_{N+1,k_{N+1}}=\rho}}.
\end{equation}
The primary coordinates $(t,s)$ and the positive variables
$\boldsymbol\tau_+$ remain free. Every derivative inside
$\mathcal S_\rho[\,\cdot\,]$ is taken before the substitution.
In particular,
$\mathcal S_\rho[\partial_a^\ell\mathcal F_g^L]
=\partial_a^\ell\mathcal F_{g,\rho}^L|_{a=0}$ in the notation
of Eq.~\eqref{equation:intro-pure-top-specialization}.

For fixed $(t,s)$, setting
$a=0$ and $\mathbf t_\perp=(0,\ldots,0,\rho)$ defines a
one-parameter family of meromorphic functions. By
Eq.~\eqref{equation:cal-qformula}, this family is explicitly
\begin{equation}\label{equation:cal-rho-covering}
 \lambda_\rho^L(z;t,s)\coloneqq
 \left.\lambda^L(z)\right|_{a=0,\ \mathbf t_\perp=(0,\ldots,0,\rho)}
 =\lambda^K(z;t)
       +\frac{(\rho/k_{N+1})^{k_{N+1}}}{(z-s)^{k_{N+1}}}.
\end{equation}
Thus the added pole has only its coefficient of order
$k_{N+1}$ nonzero, and disappears as $\rho\to0$.
This is the pole-removal path used throughout this subsection.
The other variables remain free during this limit.

The coefficient formula from Eq.~\eqref{equation:intro-extraction} is
\begin{equation}\label{equation:cal-first-correction-extraction}
 \mathcal F_1^o=\frac12\lim_{\rho\to0}
       \left(\mathcal S_\rho[\partial_a^2\mathcal F_0^L]
                                              -\log\rho\right).
\end{equation}

\begin{proof}[Proof of Proposition~\ref{proposition:cal-open-coefficients}(ii)]
\emph{Step 1.} We examine first the terms of $\Omega^{L;\delta,0}_{\alpha,d}$ linear in $\mathbf t_\perp$.
For each $\alpha\in I^K\cup\{s\}$, $d\ge0$, and
$2\le j\le k_{N+1}$, Part~(iii) of Lemma~\ref{lemma:cal-regular} and
Eq.~\eqref{equation:cal-q2} give
\[
 \left.\Omega^{L;(N+1,j),0}_{\alpha,d}\right|_{a=0}
       =t_{N+1,j}\,\partial_s\Phi_{\alpha,d}
                              +O(|\mathbf t_\perp|^2).
\]
Here $\partial_s\Phi_{\alpha,d}$ is evaluated at the primary
variables $(t,s)$. The quadratic term in
$H^L_{\alpha,d}|_{a=0}$ is
$v_{N+1,2}\partial_s\Phi_{\alpha,d}$, and
Eq.~\eqref{equation:cal-q2} gives that its $(N+1,j)$ component is
$t_{N+1,j}\partial_s\Phi_{\alpha,d}$.

For $\mu\in I^K$, the other components satisfy
\[
\begin{aligned}
 \left.\Omega^{L;\mu,0}_{\alpha,d}\right|_{a=0}
    &=\Omega^{K;\mu,0}_{\alpha,d}(t)+O(|\mathbf t_\perp|^2),
    \quad
 \left.\Omega^{L;s,0}_{\alpha,d}\right|_{a=0}
    =\Phi_{\alpha,d}(t,s)+O(|\mathbf t_\perp|^2),
    \\
 \left.\Omega^{L;a,0}_{\alpha,d}\right|_{a=0}
    &=\left.\partial_sH^L_{\alpha,d}\right|_{a=0}
      =O(|\mathbf t_\perp|^2).
\end{aligned}
\]

\emph{Step 2.} Next compute the first $\rho$ derivative of the topological solution.

For $\delta\in I^L$, set
\[
 w_\rho^\delta\coloneqq\mathcal S_\rho[w_L^\delta]
    =\left.w^\delta\right|_{a=0,\ \mathbf t_\perp=(0,\ldots,0,\rho)},
 \qquad \mathbf w_\rho=(w_\rho^\delta)_{\delta\in I^L}.
\]
Its value at $\rho=0$ is given by
Eq.~\eqref{equation:cal-restricted-topological-value}. Differentiate
Eq.~\eqref{equation:cal-specialized-implicit-system} with respect to $\rho$
and evaluate at zero.
For $\alpha\in I^K\cup\{s\}$, $d\ge1$,
$\delta\in I^K\cup\{s,a\}$ and $2\le j\le k_{N+1}$, Step 1 gives
\[
 \left.\partial_{t_{N+1,j}}
       \Omega^{L;\delta,0}_{\alpha,d-1}
                         \right|_{a=\mathbf t_\perp=0}=0.
\]
Thus the differentiated implicit system gives
\[
\begin{aligned}
 \left.\partial_\rho w_\rho^\delta\right|_{\rho=0}
  ={}&\sum_{\alpha\in I^K\cup\{s\}}\sum_{d\ge1}\tau_d^\alpha
       \sum_{\beta\in I^K\cup\{s,a\}}
       (\partial_\beta\Omega^{L;\delta,0}_{\alpha,d-1})
                         (v,u,0,0)
       \left.\partial_\rho w_\rho^\beta\right|_{\rho=0},
\end{aligned}
\]
where we set
$(t,s,a,\mathbf t_\perp)=(v,u,0,0)$, with $(t,s)$ and
$\boldsymbol\tau_+$ fixed when
differentiating in $\rho$.
The coefficient matrix of this homogeneous system has identity as a constant
term, so
$\left.\partial_\rho w_\rho^\delta\right|_{\rho=0}=0$
for $\delta\in I^K\cup\{s,a\}$. Consequently
\[
 w_\rho^a=O(\rho^2),\qquad w_\rho^s=u+O(\rho^2),\qquad
 w_\rho^\alpha=v^\alpha+O(\rho^2)\quad(\alpha\in I^K).
\]

Put
\[
 \mathcal B(v,u)\coloneqq
 \sum_{\alpha\in I^K\cup\{s\}}\sum_{d\ge1}
             \tau_d^\alpha\Phi_{\alpha,d-1}(v,u),
 \qquad u=s+\mathcal B(v,u).
\]
For the remaining components, Step 1 gives
\[
 \left.\partial_\rho w_\rho^{(N+1,j)}\right|_{\rho=0}
 =
 \delta_{j,k_{N+1}}+(\partial_u\mathcal B)
 \left.\partial_\rho w_\rho^{(N+1,j)}\right|_{\rho=0}.
\]
The solution $v$ is independent of $s$, by
Eq.~\eqref{equation:cal-hodograph-old}. Differentiating
$u=s+\mathcal B(v,u)$ with respect to $s$ therefore gives
$\partial_su=(1-\partial_u\mathcal B)^{-1}$ understood as a formal inverse. Hence
\begin{equation}
 \lim_{\rho\to0}\frac{w_\rho^{(N+1,k_{N+1})}}\rho=\partial_su.
\end{equation}

\emph{Step 3.} Finally evaluate the second order $a$-- derivative and its limit

Apply Eq.~\eqref{equation:gen-closed-primary-twopoint} with both inputs
$(a,0)$ and then apply $\mathcal S_\rho$. For $\rho\ne0$ this gives by Eq.~\eqref{equation:simple-0-insertions}
\[
 \mathcal S_\rho[\partial_a^2\mathcal F_0^L]
   =(\partial_a^2F_0^L)(\mathbf w_\rho)
   =\log w_\rho^{(N+1,k_{N+1})}.
\]
Thus
Eq.~\eqref{equation:cal-first-correction-extraction} becomes
\[
 \mathcal F_1^o
  =\frac12\lim_{\rho\to0}
           \log\frac{w_\rho^{(N+1,k_{N+1})}}\rho
  =\frac12\log(\partial_su).
\]
Note that
\[
\left.
w_\rho^{(N+1,k_{N+1})}
\right|_{\boldsymbol\tau_+=0}
=\rho,
\]
and the ratio has constant term one
in $\boldsymbol\tau_+$. Its coefficients extend to
$\rho=0$ by Step 2. Its formal logarithm therefore has the
stated coefficientwise limit. On the small phase space $u=s$. Hence $\mathcal F_1^o$ has zero small phase space restriction. This proves Part~(ii).
\end{proof}

\subsection{Genus-one open TRR}
\label{subsection:cal-trr1-subsection}
With the $\F_0^o$  derivatives
from Part~(i), the relation to be proved reads
\begin{equation}\label{equation:cal-open-trr1}
 \partial_{\tau_{d+1}^\alpha}\mathcal F_1^o
 =\sum_{\beta\in I^K}\Omega^{\beta,0}_{\alpha,d}(v)
                           \partial_{t_0^\beta}\mathcal F_1^o
    +\Phi_{\alpha,d}(v,u)\partial_s\mathcal F_1^o
    +\frac12\partial_s[\Phi_{\alpha,d}(v,u)]
\end{equation}
for all $\alpha\in I^K\cup\{s\}$ and $d\ge0$.
For $\alpha=s$, the coefficients
$\Omega^{\beta,0}_{s,d}$ in the sum vanish.

\begin{proof}[Proof of Proposition~\ref{proposition:cal-open-coefficients}(iii)]
For $\alpha\in I^K\cup\{s\}$ and $d\ge0$, differentiation of
Eq.~\eqref{equation:cal-hodograph-old}--\eqref{equation:cal-hodograph-open} gives:
\begin{equation}\label{equation:cal-position-principal-flow}
 \partial_{\tau_{d+1}^\alpha}u
  =\sum_{\beta\in I^K}\Omega^{\beta,0}_{\alpha,d}(v)
                                      \partial_{t_0^\beta}u
       +\Phi_{\alpha,d}(v,u)\partial_s u.
\end{equation}

The equations on $v^\mu$, $\mu\in I^K$, contain none
of the variables $s_d$, including $s=s_0$. Their unique formal
solution therefore satisfies $\partial_sv^\mu=0$ for every
$\mu\in I^K$. In particular
\begin{equation}
 \partial_s[\Omega^{\beta,0}_{\alpha,d}(v)]=0.
\end{equation}
Differentiating Eq.~\eqref{equation:cal-position-principal-flow} with respect to $s$
gives
\[
 \partial_{\tau_{d+1}^\alpha}\partial_s u
  =\sum_{\beta\in I^K}\Omega^{\beta,0}_{\alpha,d}(v)\partial_{t_0^\beta}\partial_s u
     +(\partial_s\Phi_{\alpha,d}(v,u))\partial_s u+\Phi_{\alpha,d}(v,u)\partial_s^2u.
\]

Note that $\partial_s u$ has constant term one in its series expansion. This allows us to divide the last identity by $2\partial_s u$.
Eq.~\eqref{equation:cal-open-trr1} follows now by Part (ii) of Proposition~\ref{proposition:cal-open-coefficients} and the explicit form of $\F_1^o$ particularly.
This proves Part~(iii) of Proposition~\ref{proposition:cal-open-coefficients}.
\end{proof}

In Proposition~\ref{proposition:cal-open-coefficients}, Part~(i) identifies $\F_0^o$ with the descendant potential of
the induced Hurwitz--Frobenius calibration. Parts~(ii) and (iii) identify
$\F_1^o$ and its recursion. We have now finished the proof of
Theorem~\ref{theorem:cal-disk}.

\section{Higher genus potentials}
\label{section:bridge-section}
This section proves Theorem~\ref{theorem:ext-finitejet} and supplies the input
for Theorem~\ref{theorem:ext-existence} that we prove in Section~\ref{subsection:ext-existence-proof}.
Both theorems use higher genera descendant potentials of the Hurwitz--Frobenius manifolds. In order to work with them we apply topological recursion\footnote{that should not be confused with the \textit{topological recursion relations} in genus zero or one} of \cite{EO2007} and lots of machinery developed by \cite{DOSS2014,DNOPS2019, ABDKSKP2026, GJZ2025} and earlier papers. The higher genera descendant potentials are actually introduced via the Givental--Teleman reconstruction procedure, but we compute them using the modern tools of $x-y$ swap and degenerate topological recursion.

\subsection{Topological recursion for the Hurwitz--Frobenius manifold}
\label{subsection:bridge-data}

Take $Q=L$ and the neighbourhood $\mathcal U^L \subset \H_{0;L}$ fixed in
Section~\ref{subsection:cal-ma-functions}. At $b\in\mathcal U^L$, write
$\lambda_b^L(z)=\lambda^L(z;b)$ and put $n_L=|I^L|$.
Let $c_i=c_i(b)$, $1\le i\le n_L$, be the critical points of $\lambda_b^L$.
Write $u_i=\lambda_b^L(c_i)$ and $\Delta_i=(\p_z^2\lambda_b^L)(c_i)$.
On $\mathcal U^L$ the $u_i$ are pairwise distinct and each $\Delta_i\ne0$.
Choose the square roots $\sqrt{\Delta_i}$ on this neighbourhood. For
$1\le i,j\le n_L$ and $\alpha\in I^L$, put
\begin{equation}
 \pi_i\coloneqq\partial_{u_i},
 \qquad
 e_i\coloneqq\sqrt{\Delta_i}\,\pi_i,
 \qquad
 \Psi^i{}_{\alpha}\coloneqq\eta^L(e_i,\partial_\alpha).
\end{equation}
We also have $\eta^L(\pi_i,\pi_j)=\delta_{ij}\Delta_i^{-1}$ and $\eta^L(e_i,e_j)=\delta_{ij}$.
Use the spectral curve $\Sigma$, the meromorphic functions
$x_{\rm TR},y_{\rm TR}$ on it and the bidifferential $B$ given by
\begin{equation}
 \Sigma :=\mathbb P^1, \qquad x_{\rm TR} := \lamL(z), \qquad y_{\rm TR} := z,
 \qquad B(z_1,z_2) :=\frac{\dd z_1\,\dd z_2}{(z_1-z_2)^2}.
\end{equation}
For each fixed $b\in\mathcal U^L$, topological recursion produces a
\emph{symmetric meromorphic multidifferential} $\omega_{g,n}$ on
$\Sigma^n$. It is a one-form in each of the $n$ marked variables.
In local coordinates
\begin{equation}\label{equation:bridge-multidifferential}
 \omega_{g,n}(z_1,\ldots,z_n;b)
 =f_{g,n}(z_1,\ldots,z_n;b)\,
                  \dd z_1\cdots\dd z_n.
\end{equation}
The differentials in this product belong to different factors of
$\Sigma^n$ and the product is a tensor product.

Set $\omega_{0,1} := -z\,\dd\lamL$ and
$\omega_{0,2} := B$. For the inverse local coordinate $p_i(w)$ with $p_i(0)=c_i$,
$\p_wp_i(0)=1/\sqrt{\Delta_i}$ and
$\lamL(p_i(w))=u_i+w^2/2$, the recursion kernel is
\begin{equation}
 K_i^{\rm rec}(p_0,w)=
 -\frac{\displaystyle\int_{p_i(-w)}^{p_i(w)}B(p_0,q)}
 {2\bigl(p_i(w)-p_i(-w)\bigr)w\,\dd w},
\end{equation}
and topological recursion reads (cf. \cite{EO2007})
\begin{align}
 \omega_{g,n+1}(p_0,\mathbf p)
 =\sum_{i=1}^{n_L}\res_{w=0}K_i^{\rm rec}(p_0,w)
 \Big[&\omega_{g-1,n+2}(p_i(w),p_i(-w),\mathbf p)\notag\\*
 &+\sum_{\substack{g_1+g_2=g\\I\sqcup J=\{1,\ldots,n\}}}'
 \omega_{g_1,|I|+1}(p_i(w),p_I)
 \omega_{g_2,|J|+1}(p_i(-w),p_J)\Big].
\end{align}
This recursion applies for $2g-2+(n+1)>0$. Here $\mathbf p=(p_1,\ldots,p_n)$ and $p_I=(p_j)_{j\in I}$.
The prime omits factors $\omega_{0,1}$ and negative-genus terms.

\subsection{Closed descendants via topological recursion}
\label{subsection:cal-log-currents}

Fix $b\in\mathcal U^L$, put $q_{N+1}=s$, and let
\[
 D_b := [\infty]+\sum_{i=1}^{N+1}[q_i]+\sum_{i=1}^{n_L}[c_i],
 \qquad
 \Omega^1_{\mathbb P^1}(*D_b)
   := \bigcup_{m\ge0}\Omega^1_{\mathbb P^1}(mD_b).
\]
A global section of $\Omega^1_{\mathbb P^1}(*D_b)$ is a meromorphic one-form on $\mathbb P^1$ with poles
of arbitrary finite order at the points of $D_b$ and holomorphic elsewhere.

In particular, $\omega_{g,n}\in
H^0(\mathbb P^1,\Omega^1_{\mathbb P^1}(*D_b))^{\otimes n}$ for
$(g,n)$ with $g\ge0$, $n\ge1$ and $2g-2+n>0$. Write $\lambda=\lambda^L(z;b)$. For $\alpha\in I^L$ and
$d \ge 0$ define the linear map
$\mathfrak p_{\alpha,d}\colon
 H^0(\mathbb P^1,\Omega^1_{\mathbb P^1}(*D_b)) \rightarrow \CC$.
It is obtained from the residue and integral expression for
$h^L_{\alpha,d-1}$ in Section~\ref{subsection:cal-ma-functions} by replacing
$\dd z$ with the input one-form $\omega$ under every residue
and integral. Explicitly,
\[
 \mathfrak p_{(0,j),d}(\omega)
 \coloneqq-\frac{k_0^{j/k_0}\Gamma(j/k_0)}
          {k_0\Gamma(d+1+j/k_0)}
   \res_{z=\infty}\lambda^{d+j/k_0}\,\omega ,
 \qquad 1\le j<k_0 .
\]
At each finite pole $q_i$, $1\le i\le N+1$, put
\[
 \begin{aligned}
 \mathfrak p_{(i,0),d}(\omega)
   &\coloneqq\res_{z=q_i}\frac{\lambda^{d+1}}{(d+1)!}\,\omega ,\\
 \mathfrak p_{(i,j),d}(\omega)
   &\coloneqq\frac{\Gamma((j-1)/k_i)}
           {k_i\Gamma(d+1+(j-1)/k_i)}
       \res_{z=q_i}\lambda^{d+(j-1)/k_i}\,\omega ,
       \qquad 2\le j\le k_i .
 \end{aligned}
\]
For the indices $(i,1)$, $1\le i\le N+1$, let $\ell_i(z)$ and
$\mathfrak h_d$ be as in
Section~\ref{subsection:cal-ma-functions}. Set
\[
 \begin{aligned}
 \mathfrak p_{(i,1),d}(\omega)
 \coloneqq&-\res_{z=\infty}\frac{\lambda^d}{d!}
        \left(\frac{\log\lambda-\mathfrak h_d}{k_0}-\ell_i(z)\right)\omega
\\
    &+\res_{z=q_i}\frac{\lambda^d}{d!}
        \left(\frac{\log\lambda-\mathfrak h_d}{k_i}+\ell_i(z)\right)\omega
 -\frac{1}{2\pi\mathrm i}\oint_{\gamma_{0i}}
              \frac{\lambda^d}{d!}\,\ell_i(z)\,\omega .
 \end{aligned}
\]
The path $\gamma_{0i}=\partial U_{0i}$ is fixed in Section~\ref{section:cal-section}.
For $1\le i\le N+1$ extend the definition for index $(i,0)$ to degree $-1$ by
\[
 \mathfrak p_{(i,0),-1}(\omega) \coloneqq \res_{z=q_i}\omega .
\]
In particular, $\mathfrak p_{\alpha,d}(\dd z)=h^L_{\alpha,d-1}(b)$ for
$\alpha\in I^L$, $d\ge0$, and $\mathfrak p_{(i,0),-1}(\dd z)=0$.
With the constants $b^L_{i\alpha}$ of Eq.~\eqref{equation:cal-chosen-calibration}
(zero unless $\alpha=(j,1)$ for some $1\le j\le N+1$), define the maps
\[
 P_{\alpha,d},\mathcal I_{\alpha,d}\colon
 H^0(\mathbb P^1,\Omega^1_{\mathbb P^1}(*D_b))\to\mathbb C,
 \qquad \alpha\in I^L,\quad d\ge0 .
\]
Their formulae are
\begin{equation}\label{equation:cal-state-functionals}
 \begin{aligned}
 P_{\alpha,d}
   & \coloneqq \mathfrak p_{\alpha,d}+\sum_{i=1}^{N+1}
       b^L_{i\alpha}\mathfrak p_{(i,0),d-1},\\
 \mathcal I_{\alpha,d}
   & \coloneqq P_{\alpha,d}-b^L_{N+1,\alpha}\mathfrak p_{(N+1,0),d-1}.
 \end{aligned}
\end{equation}
Then $P_{\alpha,d}(\dd z)=H^L_{\alpha,d-1}(b)$, and for the index
$s=(N+1,0)$ we have
\begin{equation}
 P_{s,d}=\mathfrak p_{(N+1,0),d}.
\end{equation}

Let $f$ be a rational function with poles only among the $c_i$.
For every $1\le j\le N+1$,
\begin{equation}\label{equation:cal-log-primitive}
 P_{(j,1),0}(\dd f)=f(q_j)-f(\infty).
\end{equation}
The correction terms vanish since
$\mathfrak p_{(i,0),-1}(\dd f)=0$ for $1\le i\le N+1$.
Integrate the degree-zero formula for $\mathfrak p_{(j,1),0}(\dd f)$
by parts. The terms containing $\dd\ell_j$ cancel by
\[
 \frac1{2\pi\mathrm i}\oint_{\gamma_{0j}}f\,\dd\ell_j
 =\res_{z=\infty}f\,\dd\ell_j+\res_{z=q_j}f\,\dd\ell_j .
\]
The logarithmic derivatives give
\[
 \frac1{k_0}\res_{z=\infty}f\,\frac{\dd\lambda}{\lambda}
 -\frac1{k_j}\res_{z=q_j}f\,\frac{\dd\lambda}{\lambda}
 =-f(\infty)+f(q_j).
\]
In particular, $P_{a,0}(\dd f)=f(s)-f(\infty)$.

Now let $(t,s)$ be a point of the pole-removal locus $a=\mathbf t_\perp=0$, with meromorphic
function $\lambda^K(z;t)$. The derivative calculation in
Section~\ref{subsection:cal-open-row} gives
\begin{equation}
 \Phi_{\alpha,d}(t,s)=
 \left.\mathcal I_{\alpha,d}\left(\frac{\dd z}{z-s}\right)
                  \right|_{a=\mathbf t_\perp=0}
 +b^L_{N+1,\alpha}\frac{\lambda^K(s;t)^d}{d!},
 \quad \alpha\in I^K,\quad d\ge0.
\end{equation}
The restriction is applied to the multipliers of $\mathcal I_{\alpha,d}$
before taking the residues and the integral. The fixed contours for the
indices $(i,1)$, $1\le i\le N$, avoid $s$.

For $1\le j\le n$, let $P_{\alpha,d}^{(j)}$ act on the $j$-th factor of
$H^0(\mathbb P^1,\Omega^1_{\mathbb P^1}(*D_b))^{\otimes n}$, with values
in $H^0(\mathbb P^1,\Omega^1_{\mathbb P^1}(*D_b))^{\otimes(n-1)}$
(the zeroth tensor power is $\mathbb C$). In the coordinate representation of
Eq.~\eqref{equation:bridge-multidifferential} we have
\begin{equation}
 P_{\alpha,d}^{(j)}\omega_{g,n}
 =P_{\alpha,d}\!\left(f_{g,n}\,\dd z_j\right)
                      \prod_{\substack{1\le\ell\le n\\\ell\ne j}}\dd z_\ell .
\end{equation}
In particular,
\begin{equation}
 \left(\bigotimes_{j=1}^nP_{\alpha_j,d_j}\right)\omega_{g,n}
 =P_{\alpha_1,d_1}^{(1)}\cdots P_{\alpha_n,d_n}^{(n)}\omega_{g,n}
 \in\mathbb C .
\end{equation}
The order of application in distinct variables is not important.

The following theorem establishes the bridge between topological recursion and descendant potentials of the previous sections.
\begin{theorem}
\label{theorem:bridge-main}
For $b\in\mathcal U^L$, $n\ge1$, $2g-2+n>0$,
$1\le j\le n$ and $\alpha_j\in I^K\cup\{s\}$ with $d_j \ge0$ or
$(\alpha_j,d_j)=(a,0)$ we have
\begin{equation}\label{equation:bridge-descendants}
 \left.
 \frac{\partial^n\mathcal F_g^L}
 {\partial t_{d_1}^{\alpha_1}\cdots\partial t_{d_n}^{\alpha_n}}
 \right|_{t_0=b,\,t_{d>0}=0}
 =\left(\bigotimes_{j=1}^nP_{\alpha_j,d_j}\right)
       \omega_{g,n}[\lamL,z].
\end{equation}
\end{theorem}

Computing the higher genera potentials we rely on Givental's reconstruction. This was identified with the topological recursion in \cite{DOSS2014} and later adapted to Hurwitz--Frobenius manifolds in \cite{DNOPS2018,DNOPS2019}. Nevertheless loc.cit. only allow us to obtain ancestor potentials and not descendant potentials. We use the result of \cite{GJZ2025} to obtain the descendant potentials. In the language of Givental's action this would correspond to an additional application of the S--action and in the language of topological recursion this requires a change of the differential forms.

To prove the theorem prepare first some notation and lemma.
For $1\le i\le n_L$ and $k\ge0$, define the one-forms
\begin{equation}\label{equation:cal-canonical-forms}
 W_0^i=\dd\Xi_i,\qquad
 \Xi_i(z)=-\frac1{\sqrt{\Delta_i}(z-c_i)},\qquad
 W_{k+1}^i=-\dd\left(\frac{W_k^i}{\dd\lamL}\right).
\end{equation}
In the notation of \cite[Eq.~(36)]{DNOPS2018}, these forms satisfy $W_k^i = (-1)^k V_k^i$,
with the normalized canonical vectors
$e_i=\sqrt{\Delta_i}\,\partial_{u_i}$, $1\le i\le n_L$.
Their values under $P_{\alpha,d}$ give the comparison with the
calibration defined in Section~\ref{subsection:cal-closed-normalization}.

The matrix series $Y$ of Eq.~\eqref{equation:bb-loop}, for the
profile $L$, defines $S_\ell(b)\in\operatorname{End}(T_b\H_{0;L})$ as follows
\begin{equation}\label{equation:bridge-s-series}
\begin{aligned}
 S^{(b)}(\zeta)&\coloneqq Y(b;\zeta^{-1})
           =\sum_{\ell\ge0}S_\ell(b)\zeta^{-\ell},
                    &S_0(b)&=\Id,\\
 (S_\ell(b))^\beta{}_{\alpha}
   &\coloneqq\Omega^{L;\beta,0}_{\alpha,\ell-1}(b)
    =\sum_{\gamma\in I^L}(\eta^L)^{\beta\gamma}
       \partial_\gamma H^L_{\alpha,\ell-1}(b),
                    &&\forall \ell\ge0, \ \alpha,\beta\in I^L.
\end{aligned}
\end{equation}

Let $e_i(f)=\sqrt{\Delta_i}\,\partial_{u_i}f$ denote the
directional derivative of a scalar function $f$ on $\mathcal U^L$.
The components of $S_\ell\partial_\alpha$ satisfy
\begin{equation}\label{equation:bridge-s-components}
 (\Psi S_\ell)^i{}_{\alpha}
 =\eta^L(e_i,S_\ell\partial_\alpha)
 =e_i(H^L_{\alpha,\ell-1}),
 \qquad \ell\ge0,\quad \alpha\in I^L,\quad 1\le i\le n_L.
\end{equation}
Also, $S_\ell\partial_\alpha$ is the
$\eta^L$-gradient of $H^L_{\alpha,\ell-1}$ by Eq.~\eqref{equation:bridge-s-series}.

\begin{lemma}
\label{lemma:bridge-calibrated-period}
Fix $b\in\mathcal U^L$. For $\alpha\in I^L$ and $k\ge0$ we have
\begin{equation}\label{equation:bridge-calibrated-period-formula}
 \sum_{d\ge0}\zeta^{-d}
      \sum_{i=1}^{n_L}P_{\alpha,d}(W_k^i)e_i
       =\zeta^{-k}S^{(b)}(\zeta)\partial_\alpha
       \quad\text{in }T_b\H_{0;L}[[\zeta^{-1}]].
\end{equation}
In particular,
\begin{equation}\label{equation:bridge-normal-primary}
 P_{a,0}(W_0^i)=e_i(s)=\Xi_i(s),\qquad
 P_{a,0}(W_k^i)=0\quad(k>0),\qquad 1\le i\le n_L.
\end{equation}
\end{lemma}

\begin{proof}
Fix $1\le i\le n_L$ and write $\lambda=\lambda^L(z;b)$.
Let $\dd$ stand for the differential in $z$ coordinate only.
Differentiating $u_j=\lambda(c_j)$ gives
$(\partial_{u_i}\lambda)(c_j)=\delta_{ij}$ for $1\le j\le n_L$.
The quotient $\partial_{u_i}\lambda/\partial_z\lambda$ is
regular at the prescribed poles. It's $O(z^{-1})$ at infinity
and has only a simple pole at $c_i$. Hence for all $1\le j\le N+1$ holds
\[
 \frac{\partial_{u_i}\lambda(z)}{\partial_z\lambda(z)}
     =\frac1{\Delta_i(z-c_i)},\qquad
 e_i(\lambda(z))=-\Xi_i(z)\partial_z\lambda(z),\qquad
 e_i(q_j)=\Xi_i(q_j).
\]
The middle identity is a product of meromorphic functions
of $z$, $e_i$ on its left is a directional derivative in
the parameter space.

For a scalar multiplier $J(\Lambda)$ and $p\in\{\infty,q_1,\ldots,q_{N+1}\}$,
the chain rule and integration by parts give
\[
 e_i\!\left(\res_{z=p}J(\lambda)\,\dd z\right)
   =-\res_{z=p}\Xi_i\,\dd(J(\lambda))
   =\res_{z=p}J(\lambda)\,\dd\Xi_i.
\]
The residues can be differentiated on fixed circles.
For $(j,1)$, $1\le j\le N+1$, use
\[
 e_i(\ell_j)+\Xi_i\,\partial_z\ell_j
       =\frac{\Xi_i(z)-\Xi_i(q_j)}{z-q_j}.
\]
The residue theorem on $U_{0j}$, applied after multiplication
by $\lambda^d/d!$, cancels the extra residues with the
boundary integral. Since $W_0^i=\dd\Xi_i$, adding the constant
calibration corrections yields
\[
 P_{\alpha,d}(W_0^i)=e_i(H^L_{\alpha,d-1}),
                    \qquad \forall\alpha\in I^L,\quad d\ge0.
\]
The orthonormality of $e_1,\ldots,e_{n_L}$ and
Eq.~\eqref{equation:bridge-s-components} therefore imply
\[
 \sum_{d\ge0}\zeta^{-d}
        \sum_{i=1}^{n_L}P_{\alpha,d}(W_0^i)e_i
   =\sum_{d\ge0}\zeta^{-d}S_d(b)\partial_\alpha
   =S^{(b)}(\zeta)\partial_\alpha.
\]
For $d\ge1$, integration by parts gives
\[
 \begin{aligned}
 & \partial_\Lambda
       \frac{\Lambda^{d+\nu}}{\Gamma(d+1+\nu)}
   =\frac{\Lambda^{d-1+\nu}}{\Gamma(d+\nu)},
                                      &&0<\nu\le1,
\\
 & \partial_\Lambda
       \left[\frac{\Lambda^d}{d!}
                    (\log\Lambda-\mathfrak h_d)\right]
   =\frac{\Lambda^{d-1}}{(d-1)!}
                    (\log\Lambda-\mathfrak h_{d-1}).
 \end{aligned}
\]
For $(j,1)$, apply the residue theorem on $U_{0j}$ to
\[
 \frac{\lambda^d}{d!}\frac{W_m^i}{\dd\lambda}\,\dd\ell_j.
\]
It cancels the terms containing $\dd\ell_j$, and hence
\[
 P_{\alpha,d}(W_{m+1}^i)=P_{\alpha,d-1}(W_m^i),
 \qquad \forall\alpha\in I^L,\quad d\ge1,\quad m\ge0.
\]
Eq.~\eqref{equation:cal-canonical-forms} then gives
$W_m^i=O(1)\,\dd z$ at each finite prescribed pole and
$W_m^i=O(z^{-2})\,\dd z$ at infinity.
Thus $W_m^i/\dd\lambda$ vanishes at all these poles.
At degree zero, the fractional multipliers therefore
give zero residues, the indices $(j,0)$ give residues of an
exact differential, and Eq.~\eqref{equation:cal-log-primitive} gives
\[
 P_{(j,1),0}(W_{m+1}^i)
   =-\left.\frac{W_m^i}{\dd\lambda}\right|_{q_j}
     +\left.\frac{W_m^i}{\dd\lambda}\right|_{\infty}=0,
                     \qquad 1\le j\le N+1.
\]
Consequently
\[
 \sum_{d\ge0}\zeta^{-d}P_{\alpha,d}(W_{m+1}^i)
   =\zeta^{-1}\sum_{d\ge0}\zeta^{-d}P_{\alpha,d}(W_m^i).
\]
Iterating this formal-series identity proves
Eq.~\eqref{equation:bridge-calibrated-period-formula}.
Its constant coefficient and $e_i(s)=\Xi_i(s)$ give
Eq.~\eqref{equation:bridge-normal-primary}.
\end{proof}

\begin{proof}[Proof of Theorem~\ref{theorem:bridge-main}]
Fix $b\in\mathcal U^L$, $g\ge0$, $n\ge1$ with $2g-2+n>0$, and
$(\alpha_j,d_j)$ in the statement for $1\le j\le n$.

For $v_j\in T_b\H_{0;L}$ and $k_j\ge0$, $1\le j\le n$, write
$\langle\prod_{j=1}^n\bar\tau_{k_j}(v_j)\rangle^{\rm anc}_{g,b}$
for the ancestor correlators.
Writing $b=(b^\alpha)_{\alpha\in I^L}$ use the change of variables
\[
 \bar t_k^\beta
   =\sum_{\alpha\in I^L}\sum_{d\ge k}
      (S_{d-k}(b))^\beta{}_{\alpha}
          (t_d^\alpha-\delta_{d,0}b^\alpha),
 \qquad \beta\in I^L,\quad k\ge0.
\]
At $t_0=b$, $t_{d>0}=0$, every $\bar t_k^\beta$ vanishes.
Holding $b$ fixed gives
\begin{equation}
 \frac{\partial\bar t_k^\beta}{\partial t_d^\alpha}
 =\begin{cases}
   (S_{d-k}(b))^\beta{}_{\alpha},&0\le k\le d,\\
   0,&k>d.
  \end{cases}
\end{equation}
By Eq.~(19) of \cite{GJZ2025} we have
\begin{equation}\label{equation:bridge-finite-s-insertions}
 \left.\partial_{t_{d_1}^{\alpha_1}}\cdots
       \partial_{t_{d_n}^{\alpha_n}}\mathcal F_g^L
                         \right|_{t_0=b,\,t_{d>0}=0}
 =\sum_{\substack{0\le k_j\le d_j\\1\le j\le n}}
  \left\langle\prod_{j=1}^n
   \bar\tau_{k_j}\bigl(S_{d_j-k_j}(b)\partial_{\alpha_j}\bigr)
                  \right\rangle^{\rm anc}_{g,b}.
\end{equation}

In order to use the results of \cite{GJZ2025} we need to compare the topological recursion conventions of \cite{GJZ2025} and \cite{DNOPS2018}. We have
\[
 x_{\rm GJZ}=x_{\rm DNOPS}=\lambda_b^L,\qquad
 y_{\rm GJZ}=y_{\rm DNOPS}=-z,\qquad
 B_{\rm GJZ}=B_{\rm DNOPS}=B.
\]
Both sources use $\omega_{0,1}=y\,\dd x$. Their kernels and initial multidifferentials agree as well. Both \cite{GJZ2025} and \cite{DNOPS2018} use Givental's matrix for the higher genera reconstruction. This is an easy computation to see that the two coincide.

Next we should check the special properties on the Hurwitz--Frobenius side, required in \cite{DNOPS2018} and \cite{GJZ2025}.
The primary differential required for the Hurwitz--Frobenius manifold applications is
admissible in the sense of
\cite{DNOPS2018}:
\begin{equation}
 -k_0^{1/k_0}\res_{z_2=\infty}
       (\lambda_b^L(z_2))^{1/k_0}B(z,z_2)=\dd z.
\end{equation}
In the Airy coordinate $w$, $\dd y_{\rm GJZ}/\dd w=-1/\sqrt{\Delta_i}$
at $c_i$. Thus \cite[Remark~2.5 and Eqs.~(25), (33)]{GJZ2025} gives
\[
 \bar e_i=-e_i,\qquad
 \dd\xi_0^{\bar i}=-W_0^i,\qquad
 \dd\zeta_k^{\bar i}=-W_k^i,
 \qquad 1\le i\le n_L,\quad k\ge0.
\]

The vacuum in \cite[Proposition~2.6]{GJZ2025} is also the flat unit.
Indeed, for $m\ge0$, Eq.~\eqref{equation:cal-canonical-forms} and the residue theorem give
\[
 \sum_{j=1}^{n_L}\res_{z=c_j}z\,W_m^i
  =\begin{cases}1/\sqrt{\Delta_i},&m=0,\\0,&m\ge1,\end{cases}
 \qquad 1\le i\le n_L.
\]
Substitution of $y_{\rm GJZ}=-z$, $\bar e_i=-e_i$ and
$\dd\zeta_m^{\bar i}=-W_m^i$ in that proposition gives
$\mathbf v(\zeta)=\sum_{i=1}^{n_L}\pi_i=\mathbf1$.
Thus the CohFT assigned to this spectral curve by \cite{GJZ2025} has the potentials as in Section~\ref{section:general-potentials}.

Its ancestor expansion \cite[Eq.~(31)]{GJZ2025} consequently reads
\begin{equation}
 \omega_{g,n}(z_1,\ldots,z_n)
  =\sum_{\substack{1\le i_1,\ldots,i_n\le n_L\\k_1,\ldots,k_n\ge0}}
    \left\langle\prod_{j=1}^n\bar\tau_{k_j}(e_{i_j})
                       \right\rangle^{\rm anc}_{g,b}
                     \prod_{j=1}^nW_{k_j}^{i_j}(z_j).
\end{equation}
Each insertion contributes one minus sign from $\bar e_i$ and one
from $\dd\zeta_k^{\bar i}$. The sum is finite because
$\sum_{j=1}^nk_j\le3g-3+n$ for a nonzero ancestor integral.
For formal variables $\zeta_1,\ldots,\zeta_n$,
Lemma~\ref{lemma:bridge-calibrated-period} and multilinearity give
\[
 \begin{aligned}
 \left(\bigotimes_{j=1}^nP_{\alpha_j,d_j}\right)\omega_{g,n}
  ={}&[\zeta_1^{-d_1}\cdots\zeta_n^{-d_n}]\,
       \sum_{k_1,\ldots,k_n\ge0}
       \left\langle\prod_{j=1}^n
         \bar\tau_{k_j}\!\left(
           \zeta_j^{-k_j}S^{(b)}(\zeta_j)\partial_{\alpha_j}
                         \right)\right\rangle^{\rm anc}_{g,b}.
 \end{aligned}
\]
For a fixed $d_j$, coefficient extraction selects
$S_{d_j-k_j}\partial_{\alpha_j}$ with $0\le k_j\le d_j$.
Thus this coefficient is exactly the right-hand side of
Eq.~\eqref{equation:bridge-finite-s-insertions}, proving the theorem.
\end{proof}

\subsection{Regularity of stable closed descendants}\label{subsection:ext-regularity-proof}
\begin{figure}[!tbp]
\centering
\begin{tikzpicture}[
 x=1.12cm,y=1.12cm,font=\footnotesize,
 band/.style={draw=Teal!22,line width=10pt,line cap=round,line join=round},
 fixedcurve/.style={draw=Teal,line width=.75pt},
 joining/.style={draw=violet!80!black,dashed,line width=.85pt},
 leader/.style={draw=black!55,line width=.45pt},
]
\def\largeR{2.08}
\def\smallR{.66}
\def\centerX{-.67}
\def\centerY{-.21}
\def\upperAngle{32}
\def\lowerAngle{8}
\foreach \bank/\ang in {hi/\upperAngle,lo/\lowerAngle}{
 \pgfmathsetmacro{\projection}{\centerX*cos(\ang)+\centerY*sin(\ang)}
 \pgfmathsetmacro{\distance}{-(\projection)+
   sqrt((\projection)^2+(\largeR)^2-(\centerX)^2-(\centerY)^2)}
 \pgfmathsetmacro{\outerX}{\centerX+\distance*cos(\ang)}
 \pgfmathsetmacro{\outerY}{\centerY+\distance*sin(\ang)}
 \pgfmathsetmacro{\outerAngle}{atan2(\outerY,\outerX)}
 \expandafter\xdef\csname contourangle\bank\endcsname{\outerAngle}
}
\coordinate (qstar) at (\centerX,\centerY);
\coordinate (ilo) at ($(qstar)+(\lowerAngle:\smallR)$);
\coordinate (ihi) at ($(qstar)+(\upperAngle:\smallR)$);
\coordinate (olo) at (\contouranglelo:\largeR);
\coordinate (ohi) at (\contouranglehi:\largeR);
\pgfmathsetmacro{\upperArc}{\contouranglehi-360}
\pgfmathsetmacro{\lowerArc}{\lowerAngle+360}
\draw[band] (0,0) circle[radius=\largeR];
\draw[band] (qstar) circle[radius=\smallR];
\draw[band] (ilo)--(olo) (ihi)--(ohi);
\foreach \point in {(-1.40,.65),(-.67,-.21),(-1.25,-1.10),
                     (0,1.00),(1.25,-1.25),(.40,1.25),
                     (.10,-1.30),(1.45,-.65)}{
 \fill[black!12] \point circle[radius=.16];
}
\draw[fixedcurve] (0,0) circle[radius=\largeR];
\draw[fixedcurve] (qstar) circle[radius=\smallR];
\draw[joining] (olo)
 arc[start angle=\contouranglelo,end angle=\upperArc,radius=\largeR]
 -- (ihi)
 arc[start angle=\upperAngle,end angle=\lowerArc,radius=\smallR]
 -- cycle;
\draw[fixedcurve,-{Stealth[length=2mm]}]
 (112:\largeR) arc[start angle=112,end angle=82,radius=\largeR];
\draw[fixedcurve,-{Stealth[length=2mm]}]
 ($(qstar)+(230:\smallR)$)
 arc[start angle=230,end angle=290,radius=\smallR];
\foreach \point in {(-1.25,-1.10),(0,1.00),(1.25,-1.25)}{
 \draw[fill=white,line width=.65pt] \point circle[radius=.045];
}
\foreach \px/\py in {.40/1.25,.10/-1.30,1.45/-.65}{
 \draw[line width=.7pt]
   ({\px-.05},{\py-.05})--({\px+.05},{\py+.05})
   ({\px-.05},{\py+.05})--({\px+.05},{\py-.05});
}
\draw[orange!80!black,dashed,line width=.8pt]
 (-1.40,.65) circle[radius=.25];
\node[text=orange!80!black,fill=white,inner sep=1pt] (slabel)
 at (-1.06,1.02) {$\gamma_s$};
\draw[leader] (slabel.south west)--(-1.25,.85);
\fill (-1.40,.65) circle[radius=1.1pt];
\node[above left,inner sep=2pt] at (-1.40,.65) {$s$};
\draw[black!55,line width=.5pt]
 ($(qstar)+(-.035,0)$)--($(qstar)+(.035,0)$)
 ($(qstar)+(0,-.035)$)--($(qstar)+(0,.035)$);
\node[below left,inner sep=2pt] at (qstar) {$q_i^*$};
\fill (-.55,-.12) circle[radius=1.1pt];
\node[above right,inner sep=2pt] at (-.55,-.12) {$q_i$};
\node[text=Teal,fill=white,inner sep=1pt] at (-1.63,1.57) {$\gamma_0$};
\node[text=Teal,fill=white,inner sep=1pt] at (-.76,-1.07) {$\gamma_i$};
\node[text=violet!80!black,fill=white,inner sep=1pt] (joinlabel)
 at (1.35,.32) {$\gamma_{0i}$};
\draw[leader] (joinlabel.south)--(1.17,.06);
\node[text=Teal,inner sep=1pt] (Alabel) at (1.65,2.04) {$A$};
\draw[leader] (Alabel.west)--(1.12,1.76);
\node[inner sep=1pt] at (-2.28,2.12) {$\infty$};
\node[font=\small] at (0,2.52) {$z$-plane};
\draw[band] (2.85,1.66)--(3.45,1.66);
\node[anchor=west,align=left,text width=3.8cm] at (3.65,1.66)
 {shaded bands: the open set $A$};
\fill[black!12] (3.15,.84) circle[radius=.16];
\node[anchor=west,align=left,text width=3.8cm] at (3.65,.84)
 {disks containing the excluded points as $(t,s)$ varies};
\draw[fill=white,line width=.65pt] (3.15,-.04) circle[radius=.045];
\node[anchor=west] at (3.65,-.04) {zero of $\lambda^K$};
\draw[line width=.7pt] (3.10,-.88)--(3.20,-.78)
                              (3.10,-.78)--(3.20,-.88);
\node[anchor=west] at (3.65,-.83) {zero of $\partial_z\lambda^K$};
\node[anchor=west,align=left,text width=4.2cm] at (2.85,-1.65)
 {The curves and $A$ are fixed; the excluded points stay outside $\overline A$.};
\end{tikzpicture}
\caption{A fixed contour neighbourhood $A$.
The shaded bands surround the curves
$\gamma_0,\gamma_i,\gamma_{0i}$ of Eq.~\eqref{equation:cal-log-contours}.
After shrinking $V$, the grey disks contain $s$, the finite
poles, and the zeros of $\lambda^K$ and $\partial_z\lambda^K$,
and remain disjoint from $\overline A$.
The orange circle is $\gamma_s=\partial D_s$. The grey disk
about $s$ represents $U_s$, which contains the critical points
approaching $s$ when $(a,\mathbf t_\perp)$ is small.}
\label{figure:period-neighbourhood}
\end{figure}
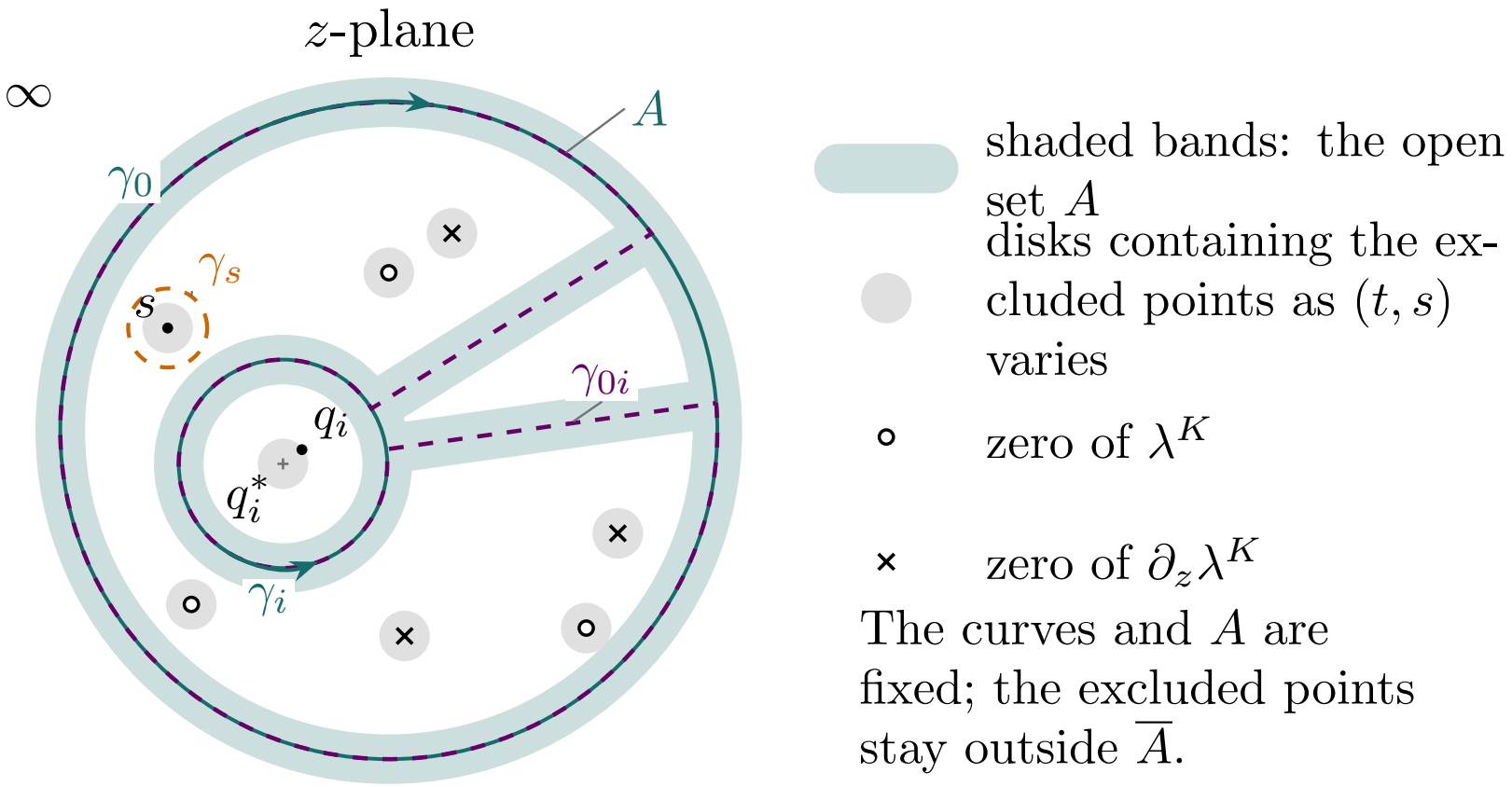

Fix an arbitrary $(t_*,s_*)\in\H_{0;K}^{\mathrm{ext}}$ and its small neighbourhood
$V\subset\H_{0;K}^{\mathrm{ext}}$.
Use the calibration and logarithm branches prescribed above. The
parameters $(t,s)$ vary in $V$, and $(a,\mathbf t_\perp)$ vary
independently near zero.
We have
\[
 \lambda^L(z)=\lambda^K(z;t)
       +\sum_{\ell=1}^{k_{N+1}}\frac{v_{N+1,\ell}}{(z-s)^\ell}.
\]
Choose the contours of Section~\ref{subsection:cal-ma-functions} and keep them fixed on $V$. Put
\[
 \mathcal C=\{\gamma_0\}\cup
       \{\gamma_i,\gamma_{0i}:1\le i\le N\}.
\]
At $(t_*,s_*)$, the compact curves in $\mathcal C$ avoid $s_*$,
the poles, and the zeros of $\lambda^K$ and
$\partial_z\lambda^K$.
Choose $\eta>0$ sufficiently small and set
\[
 A:=\left\{z\in\mathbb C:
       \operatorname{dist}\!\left(z,\mathcal C\right)
                         <\eta\right\}.
\]
After shrinking $V$, the closure of $A$ is compact and remains
disjoint from $s$, $q_i$ ($1\le i\le N$), and the zeros of
$\lambda^K(z;t)$ and $\partial_z\lambda^K(z;t)$ for every
$(t,s)\in V$. Figure~\ref{figure:period-neighbourhood} depicts this
choice.
Choose fixed disks $U_s,D_s$ centered at $s_*$ such that
\[
 \overline{U_s}\subset D_s,\qquad
 \overline D_s\cap\overline A=\varnothing,\qquad
 \gamma_s:=\partial D_s
\]
with counterclockwise orientation. Shrink $V$ so that $s\in U_s$
and $\lambda^K(z;t)$ is holomorphic with nonvanishing derivative
on $\overline D_s$ for every $(t,s)\in V$.

For sufficiently small $\delta>0$, put
$\mathcal V=V\times\{\|(a,\mathbf t_\perp)\|<\delta\}$.
By compactness of $\overline A$, we can shrink $V$ and $\delta$
so that $\lambda^L(z)$ and $\partial_z\lambda^L(z)$ are nonzero
for all $(t,s,a,\mathbf t_\perp)\in\mathcal V$ and $z\in\overline A$.
For $\alpha\in I^K$ and $d\ge0$,
Eq.~\eqref{equation:cal-state-functionals} gives
\[
 \mathcal I_{\alpha,d}
   =\mathfrak p_{\alpha,d}
       +\sum_{i=1}^N b^K_{i\alpha}\mathfrak p_{(i,0),d-1}.
\]
After shrinking $\delta$, the following series converge normally near each corresponding integration
contour, locally uniformly in $b \in \mathcal V$ and uniformly for $b$ in compact subsets, with the prescribed
branches.
\begin{equation}\label{equation:ext-contour-multipliers}
 \begin{aligned}
 & (\lambda^L)^\nu
  =(\lambda^K)^\nu\sum_{h\ge0}\binom{\nu}{h}
           \left(\frac{\lambda^L-\lambda^K}{\lambda^K}\right)^h,
\\
 & \log\lambda^L-\log\lambda^K
  =\sum_{h\ge1}\frac{(-1)^{h-1}}h
           \left(\frac{\lambda^L-\lambda^K}{\lambda^K}\right)^h.
 \end{aligned}
\end{equation}

Indeed, after shrinking $V$ and $\delta$, we have
\[
 \sup_{\substack{b=(t,s,a,\mathbf t_\perp)\in\mathcal V\\
                  z\in\overline A}}
 \left|\frac{\lambda^L(z;b)-\lambda^K(z;t)}
                  {\lambda^K(z;t)}\right|<\frac12.
\]
For $1\le i\le N$, the same choice gives
$|(q_i-q_i(t_*))/(z-q_i(t_*))|<1/2$ near
$\gamma_0\cup\gamma_i\cup\gamma_{0i}$. On each prescribed branch,
\[
 \ell_i(z;b)=\ell_i(z;t_*)-
       \sum_{h\ge1}\frac1h
          \left(\frac{q_i-q_i(t_*)}{z-q_i(t_*)}\right)^h,
 \qquad \ell_i(z;t_*)=\log(z-q_i(t_*)).
\]
Let $f\in\mathcal O(\mathcal V\times A)$ and write
$\omega_b=f(b,z)\,\dd z$. The fixed-contour expressions for the
functionals with indices in $I^K$ are
\[
\begin{aligned}
 \mathfrak p_{(0,j),d}(\omega_b)
 &=-\frac{k_0^{j/k_0}\Gamma(j/k_0)}
              {2\pi\mathrm i\,k_0\Gamma(d+1+j/k_0)}
       \oint_{\gamma_0}(\lambda^L)^{d+j/k_0}f(b,z)\,\dd z,
                      &&1\le j<k_0,\quad d\ge0,\\
 \mathfrak p_{(i,0),d}(\omega_b)
 &=\frac1{2\pi\mathrm i}\oint_{\gamma_i}
       \frac{(\lambda^L)^{d+1}}{(d+1)!}f(b,z)\,\dd z,
                      &&1\le i\le N,\quad d\ge-1,\\
 \mathfrak p_{(i,j),d}(\omega_b)
 &=\frac{\Gamma((j-1)/k_i)}
              {2\pi\mathrm i\,k_i\Gamma(d+1+(j-1)/k_i)}
       \oint_{\gamma_i}(\lambda^L)^{d+(j-1)/k_i}f(b,z)\,\dd z,
                      &&\substack{1\le i\le N,\ 2\le j\le k_i,\\d\ge0}.
\end{aligned}
\]
For $1\le i\le N$ and $d\ge0$, the logarithmic expression is
\[
\begin{aligned}
 \mathfrak p_{(i,1),d}(\omega_b)
 ={}&-\frac1{2\pi\mathrm i}\oint_{\gamma_0}
       \frac{(\lambda^L)^d}{d!}
       \left(\frac{\log\lambda^L-\mathfrak h_d}{k_0}
                        -\ell_i(z;b)\right)f(b,z)\,\dd z\\
 &+\frac1{2\pi\mathrm i}\oint_{\gamma_i}
       \frac{(\lambda^L)^d}{d!}
       \left(\frac{\log\lambda^L-\mathfrak h_d}{k_i}
                        +\ell_i(z;b)\right)f(b,z)\,\dd z\\
 &-\frac1{2\pi\mathrm i}\oint_{\gamma_{0i}}
                  \frac{(\lambda^L)^d}{d!}\ell_i(z;b)f(b,z)\,\dd z.
\end{aligned}
\]
These are contour expressions on $A$; they equal the residue
expressions whenever the input one-form is meromorphic in the
corresponding pole neighbourhoods with no other poles there.
The logarithms in the first two integrals occur only in the
single-valued combinations fixed above. For every multiplier
$J(b,z)$ displayed here, every corresponding curve
$\gamma\in\mathcal C$, and every parameter multi-index
$\mathbf m\in\mathbb Z_{\ge0}^{n_L}$, differentiation on the fixed
curve gives
\[
 \partial_b^{\mathbf m}
    \left(\frac1{2\pi\mathrm i}\oint_\gamma
                          J(b,z)f(b,z)\,\dd z\right)
 =\frac1{2\pi\mathrm i}\oint_\gamma
              \partial_b^{\mathbf m}\bigl(J(b,z)f(b,z)\bigr)\,\dd z.
\]
Consequently, for $\alpha\in I^K$ and $d\ge0$,
\[
 b\longmapsto\mathcal I_{\alpha,d}(\omega_b)
 =\mathfrak p_{\alpha,d}(\omega_b)
     +\sum_{i=1}^N b^K_{i\alpha}
                         \mathfrak p_{(i,0),d-1}(\omega_b)
 \quad\text{belongs to }\mathcal O(\mathcal V).
\]

\begin{proof}[Proof of Theorem~\ref{theorem:ext-finitejet}]
Fix $g\ge0$, $n\ge1$ with $2g-2+n>0$, and
$\alpha_i\in I^K\cup\{s\}$, $d_i\ge0$ for $1\le i\le n$.
Distinguish the parameters $(t,s,a,\mathbf t_\perp)\in\mathcal V$, this is only
$(a,\mathbf t_\perp)$ that is set to zero at pole removal.
We first prove the continuation of the derivatives at
$\boldsymbol\tau_+=0$, with $(t,s)$ free,
and of its stated derivatives. By
Theorem~\ref{theorem:bridge-main} and Eq.~\eqref{equation:cal-state-functionals},
the derivative under
consideration is a finite linear combination, with constant coefficients, of the expressions
\begin{equation}\label{equation:ext-mixed-period}
 \left(\bigotimes_{i=r+1}^n\mathcal I_{\alpha_i,d_i}\right)\beta,
 \qquad
 \beta:=
 \left(\bigotimes_{i=1}^r\mathfrak p_{(N+1,0),\nu_i}\right)
       \omega_{g,n},
 \qquad 0\le r\le n.
\end{equation}

\emph{Step 1.} We first prove the following lemma.
\begin{lemma}
\begin{equation}\label{equation:ext-family-holomorphy}
 \omega_{g,n}\in
 \mathcal O\!\left(\mathcal V\times
                   (\mathbb C\setminus\overline U)^n\right)
                      \dd z_1\cdots\dd z_n,
 \qquad
 \left.\omega_{g,n}\right|_{a=\mathbf t_\perp=0}
                    =\omega_{g,n}[\lambda^K,z].
\end{equation}
The asserted holomorphicity includes coincident marked variables.
\end{lemma}
\begin{proof}
Let $c_\ell^K(t_*)$, $1\le\ell\le n_K$, be the critical
points of $\lambda^K(z;t_*)$. For $1\le\ell\le n_K$, choose a
fixed disk $U_\ell$ centered at $c_\ell^K(t_*)$, with pairwise
disjoint closures avoiding $\overline A$, $\overline D_s$ and
the poles of $\lambda^K(z;t_*)$, and put
\[
 U:=U_s\sqcup\bigcup_{\ell=1}^{n_K}U_\ell.
\]
These fixed disks and contours are drawn in
Figure~\ref{figure:analytic-family}.
After shrinking $V$ and $\delta$,
all zeros of $\partial_z\lambda^L$ lie in $U$, while
$d\lambda^L$ and $dz$ are holomorphic and nonvanishing on
$\partial U\cup\gamma_s$. Indeed, in $U_s$,
\[
 (z-s)^{k_{N+1}+1}\partial_z\lambda^L(z)
  =(z-s)^{k_{N+1}+1}\partial_z\lambda^K(z;t)
    -\sum_{\ell=1}^{k_{N+1}}
           \ell v_{N+1,\ell}(z-s)^{k_{N+1}-\ell}.
\]
If $t_{N+1,k_{N+1}}\ne0$, Rouch\'e's theorem on
$\partial U_s$ places the $k_{N+1}+1$ critical points
approaching $s$ in $U_s$, counted with multiplicity.
For $1\le\ell\le n_K$, Rouch\'e's theorem on
$\partial U_\ell$ places exactly one critical point of
$\lambda^L$ in $U_\ell$.

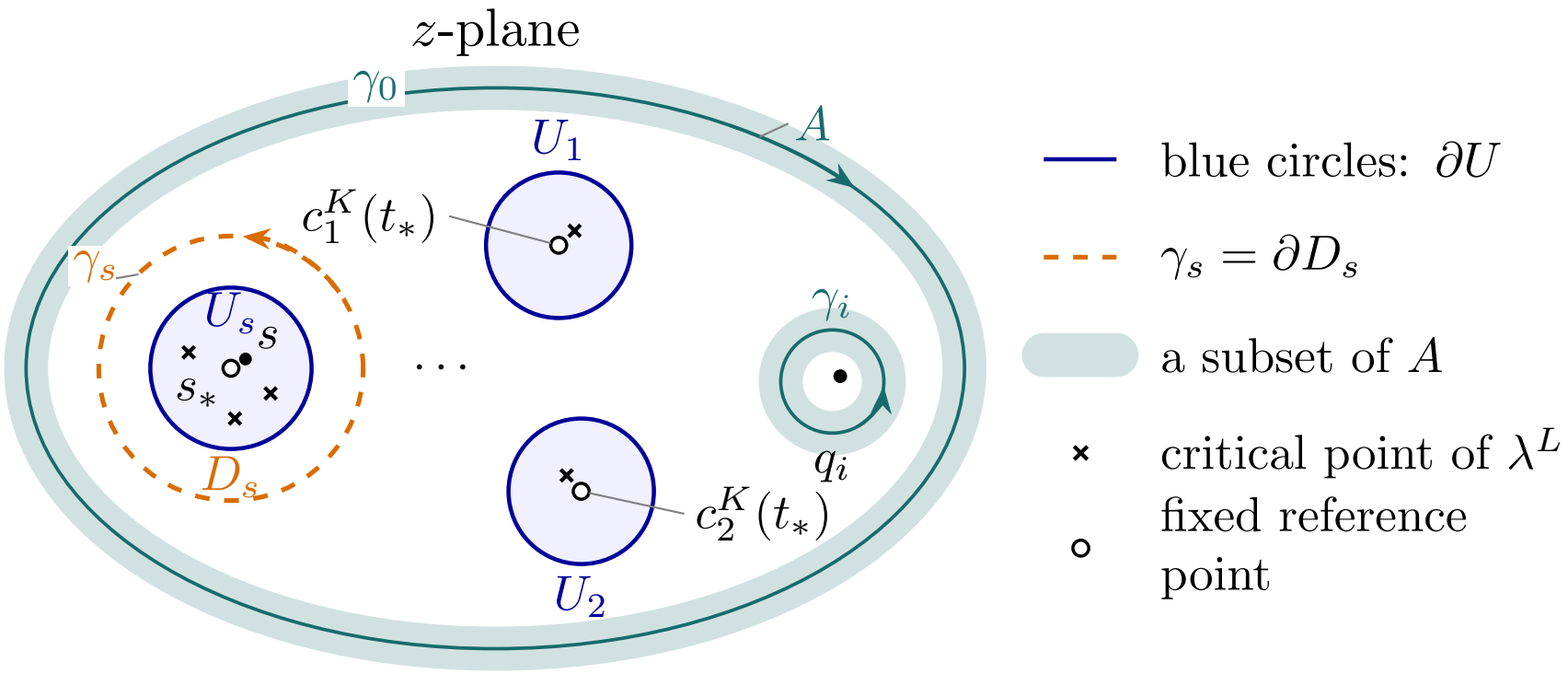
\begin{figure}[!tbp]
\centering
\begin{tikzpicture}[
 x=.95cm,y=.95cm,font=\footnotesize,
 band/.style={draw=Teal!20,line width=9pt,line cap=round},
 period/.style={draw=Teal,line width=.7pt},
 family/.style={draw=blue!60!black,line width=.85pt,fill=blue!6},
 residuecurve/.style={draw=orange!85!black,dashed,line width=.95pt},
 leader/.style={draw=black!50,line width=.4pt},
]
\draw[band] (3.55,0) ellipse[x radius=3.55,y radius=2.12];
\draw[period] (3.55,0) ellipse[x radius=3.55,y radius=2.12];
\draw[period,-{Stealth[length=2mm]}]
 (5.325,1.836) arc[start angle=60,end angle=40,x radius=3.55,y radius=2.12];
\node[text=Teal,fill=white,inner sep=1pt] at (2.65,2.13) {$\gamma_0$};
\node[text=Teal,inner sep=1pt] (anote) at (5.95,1.85) {$A$};
\draw[leader] (anote.west)--(5.55,1.75);
\draw[band] (6.10,-.10) circle[radius=.39];
\draw[period] (6.10,-.10) circle[radius=.39];
\draw[period,-{Stealth[length=2mm]}]
 (6.295,-.438) arc[start angle=300,end angle=355,radius=.39];
\fill (6.16,-.06) circle[radius=1.4pt];
\node[below,inner sep=3pt] at (6.10,-.51) {$q_i$};
\node[text=Teal,above,inner sep=1pt] at (6.10,.32) {$\gamma_i$};
\draw[family] (1.55,0) circle[radius=.61];
\draw[residuecurve] (1.55,0) circle[radius=1.00];
\draw[residuecurve,-{Stealth[length=2mm]}]
 (2.369,.574) arc[start angle=35,end angle=85,radius=1.00];
\node[text=blue!60!black,inner sep=1pt] at (1.55,.42) {$U_s$};
\node[text=orange!85!black,inner sep=1pt] at (1.55,-.82) {$D_s$};
\node[text=orange!85!black,fill=white,inner sep=1pt] at (.53,.77) {$\gamma_s$};
\draw[leader] (.68,.68)--(.85,.71);
\draw[fill=white,line width=.65pt] (1.55,0) circle[radius=.06];
\node[below left,inner sep=2pt] at (1.55,0) {$s_*$};
\fill (1.66,.07) circle[radius=1.3pt];
\node[above right,inner sep=2pt] at (1.66,.07) {$s$};
\foreach \px/\py in {1.23/.12,1.58/-.38,1.85/-.19}{
 \draw[line width=.8pt]
  ({\px-.045},{\py-.045})--({\px+.045},{\py+.045})
  ({\px-.045},{\py+.045})--({\px+.045},{\py-.045});
}
\draw[family] (4.03,.93) circle[radius=.55];
\draw[family] (4.20,-.93) circle[radius=.55];
\node[text=blue!60!black,above,inner sep=2pt] at (4.03,1.49) {$U_1$};
\node[text=blue!60!black,below,inner sep=2pt] at (4.20,-1.49) {$U_2$};
\draw[fill=white,line width=.65pt] (4.03,.93) circle[radius=.06];
\draw[fill=white,line width=.65pt] (4.20,-.93) circle[radius=.06];
\foreach \px/\py in {4.15/1.04,4.09/-.81}{
 \draw[line width=.8pt]
  ({\px-.045},{\py-.045})--({\px+.045},{\py+.045})
  ({\px-.045},{\py+.045})--({\px+.045},{\py-.045});
}
\node[anchor=east,inner sep=2pt] (c1note) at (3.20,1.15) {$c_1^K(t_*)$};
\draw[leader] (c1note.east)--(3.97,.946);
\node[anchor=west,inner sep=2pt] (c2note) at (4.98,-1.10) {$c_2^K(t_*)$};
\draw[leader] (4.26,-.943)--(c2note.west);
\node at (3.14,0) {$\cdots$};
\node[font=\small] at (3.55,2.54) {$z$-plane};
% Legend.
\draw[blue!60!black,line width=.85pt] (7.70,1.58)--(8.25,1.58);
\node[anchor=west,align=left,text width=3.1cm] at (8.43,1.58)
 {blue circles: $\partial U$};
\draw[residuecurve] (7.70,.84)--(8.25,.84);
\node[anchor=west] at (8.43,.84) {$\gamma_s=\partial D_s$};
\draw[band] (7.70,.10)--(8.25,.10);
\node[anchor=west,align=left,text width=3.1cm] at (8.43,.10)
 {a subset of $A$};
\draw[line width=.8pt] (7.93,-.69)--(8.03,-.59)
                            (7.93,-.59)--(8.03,-.69);
\node[anchor=west,align=left,text width=3.1cm] at (8.43,-.64)
 {critical point of $\lambda^L$};
\draw[fill=white,line width=.65pt] (7.98,-1.36) circle[radius=.06];
\node[anchor=west,align=left,text width=3.1cm] at (8.43,-1.36)
 {fixed reference point};
\end{tikzpicture}
\caption[Fixed disks and contours for the analytic family]{Fixed disks and contours for the analytic family.
The shaded disks form $U=U_s\sqcup\bigcup_{\ell=1}^{n_K}U_\ell$.
Two disks $U_\ell$ and one finite pole of $K$ are shown schematically.
The critical points of $\lambda^L$ remain inside $U$.
On the full profile, $k_{N+1}+1$ of them lie in $U_s$.
The fixed circle $\gamma_s=\partial D_s$ encloses $U_s$ and
lies outside $\overline U$. Only $\gamma_0,\gamma_i$ are drawn
from $\mathcal C$; the displayed bands are part of $A$.
All integration curves are disjoint from $\overline U$.}
\label{figure:analytic-family}
\end{figure}

We apply generalized topological recursion of
\cite[Definitions~2.2, 2.3 and~2.8]{ABDKSFamilies2025} with
\[
 \Sigma=\mathbb P^1,\qquad dx=d\lambda^L,\qquad dy=dz,\qquad
 B(z_1,z_2)=\frac{\dd z_1\dd z_2}{(z_1-z_2)^2},
\]
and choose all zeros of $d\lambda^L$ as key points.
These are all its special points in the sense of
\cite[Definition~2.1]{ABDKSFamilies2025}: the two integers
in that definition are $(-h,1)$ at a finite pole of order
$h\ge1$, and $(-k_0,-1)$ at infinity, with nonpositive sums.
There are no special points outside $U$.
At $a=\mathbf t_\perp=0$, the point $s$ is non-special because
$\partial_z\lambda^K(s;t)\ne0$.
Thus the same fixed $U$ satisfies the hypotheses of
\cite[Theorem~5.3]{ABDKSFamilies2025} throughout $\mathcal V$.
By \cite[Theorem~2.15]{ABDKSFamilies2025}, the resulting
differentials agree with our $\omega_{g,n}$ when the critical
points are simple. By
\cite[Theorem~5.3 and Eq.~(40) in its proof]{ABDKSFamilies2025},
we obtain Eq.~\eqref{equation:ext-family-holomorphy}.
\end{proof}

\emph{Step 2.} Next consider the successive application of $\mathfrak p_{(N+1,0),\nu_i}$ to $\omega_{g,n}$.

First assume $t_{N+1,k_{N+1}}\ne0$ and all critical
points to be simple. For $1\le j\le n_L$, let $\sigma_j$ be the local
involution $p_j(w)\mapsto p_j(-w)$ at $c_j$.
Write $z=z_1$ and hold $(t,s,a,\mathbf t_\perp)$ and
$z_2,\ldots,z_n\in A$ fixed (there are no other variables if
$n=1$).
The linear loop equation
\cite[Eq.~(5.1)]{ABDKSSwap2024} says that
$\omega_{g,n}(z,\ldots)+\sigma_j^*\omega_{g,n}(z,\ldots)$
is holomorphic at $z=c_j$, where the pullback acts only in $z$.
For any $J\in\mathbb C[X]$, the identity
$\lambda^L\circ\sigma_j=\lambda^L$ and invariance of residues
under this change of coordinate give
\[
 \begin{aligned}
 \res_{z=c_j}J(\lambda^L(z))\,\sigma_j^*\omega_{g,n}(z,\ldots)
 &=\res_{z=c_j}\sigma_j^*
       \bigl(J(\lambda^L(z))\,\omega_{g,n}(z,\ldots)\bigr)\\
 &=\res_{z=c_j}J(\lambda^L(z))\,\omega_{g,n}(z,\ldots).
 \end{aligned}
\]
Averaging and using the linear loop
equation yields for all $1\le j\le n_L$
\begin{equation}
 \begin{aligned}
 \res_{z=c_j}J(\lambda^L(z))\,\omega_{g,n}(z,\ldots)
  &=\frac12\res_{z=c_j}J(\lambda^L(z))
       \bigl(\omega_{g,n}(z,\ldots)
                     +\sigma_j^*\omega_{g,n}(z,\ldots)\bigr)=0.
 \end{aligned}
\end{equation}
Inside $D_s$, the poles of
$J(\lambda^L(z))\omega_{g,n}(z,\ldots)$ are therefore $s$
and critical points with zero residue.
Taking $J(X)=X^{\nu_i+1}/(\nu_i+1)!$ in each of the first
$r$ variables gives
\begin{equation}\label{equation:ext-mixed-fixed-contour}
 \beta=
 \frac1{(2\pi\mathrm i)^r}
 \int_{z_r\in\gamma_s}\cdots\int_{z_1\in\gamma_s}
   \left(\prod_{i=1}^r
          \frac{\lambda^L(z_i)^{\nu_i+1}}{(\nu_i+1)!}\right)
                         \omega_{g,n}.
\end{equation}
For $r=0$ the integral is the identity. For $1\le i\le r$,
the variable $z_i$ is integrated counterclockwise on the
fixed circle $\gamma_s$. There are no
diagonal poles of the stable differential, so these circles
may coincide.
By Eq.~\eqref{equation:ext-family-holomorphy}, the integrand is
holomorphic in the parameters and in
$z_{r+1},\ldots,z_n\in A$ near this product of circles.
Consequently Eq.~\eqref{equation:ext-mixed-fixed-contour} continues
$\beta$ with
\[
 \beta\in\mathcal O(\mathcal V\times A^{n-r})\,
                              \dd z_{r+1}\cdots\dd z_n.
\]
For $r\ge1$, its value at $a=\mathbf t_\perp=0$ is zero:
$\lambda^K$ and $\omega_{g,n}[\lambda^K,z]$ are holomorphic
in each integrated variable on $D_s$.

Thus Eq.~\eqref{equation:ext-mixed-fixed-contour} removes the assumptions
$t_{N+1,k_{N+1}}\ne0$ and simplicity of the critical points:
it defines $\beta$ on all of $\mathcal V$.

\emph{Step 3.}
Finally consider the successive application of $\mathcal I_{\alpha_i,d_i}$ to $\beta$.

For $r<i\le n$, the maps $\mathcal I_{\alpha_i,d_i}$ are the
finite sums of residues and contour integrals in
Section~\ref{subsection:cal-log-currents}.
Their multipliers, including those for $(j,1)$, are holomorphic
near $\gamma_0,\gamma_j,\gamma_{0j}$ by
Eq.~\eqref{equation:ext-contour-multipliers} and the branches fixed in
Section~\ref{subsection:cal-ma-functions}.
Since $\beta$ is jointly holomorphic on the entire product
$A^{n-r}$, successive integrations give
\[
 \left(\bigotimes_{i=r+1}^n\mathcal I_{\alpha_i,d_i}\right)\beta
       \in\mathcal O(\mathcal V).
\]
Every parameter derivative acts on all factors of these
fixed-contour integrands, with the marked variables fixed.
For $\mathbf m\in\mathbb Z_{\ge0}^{k_{N+1}}$ and
$\mathbf r\in\mathbb Z_{\ge0}^{|I^K|+1}$, it follows that
\[
 \begin{aligned}
 &\lim_{(a,\mathbf t_\perp)\to0}
   \partial_{(a,\mathbf t_\perp)}^{\mathbf m}\partial_{(t,s)}^{\mathbf r}
      \left[\left(\bigotimes_{i=r+1}^n
                   \mathcal I_{\alpha_i,d_i}\right)\beta\right]
%                   \\
% &\qquad
 =
   \left.\partial_{(a,\mathbf t_\perp)}^{\mathbf m}\partial_{(t,s)}^{\mathbf r}
      \left[\left(\bigotimes_{i=r+1}^n
                   \mathcal I_{\alpha_i,d_i}\right)\beta\right]
                                           \right|_{a=\mathbf t_\perp=0}.
 \end{aligned}
\]
This proves the continuation and the stated flat-coordinate
derivative identities at $\boldsymbol\tau_+=0$.

Series expansion and Theorem~\ref{theorem:bridge-main} give the full
formal series
\begin{equation}\label{equation:ext-full-descendant-periods}
 \begin{aligned}
 &\partial_{\tau_{d_1}^{\alpha_1}}\cdots
       \partial_{\tau_{d_n}^{\alpha_n}}\mathcal F_g^L
%       \\
%&\quad
=\sum_{m\ge0}\frac1{m!}
   \sum_{\substack{\beta_1,\ldots,\beta_m\in I^K\cup\{s\}\\
                   k_1,\ldots,k_m\ge1}}
     \left(\prod_{j=1}^m\tau_{k_j}^{\beta_j}\right)
     \left(
       \bigotimes_{i=1}^nP_{\alpha_i,d_i}
        \otimes\bigotimes_{j=1}^mP_{\beta_j,k_j}
     \right)\omega_{g,n+m}.
 \end{aligned}
\end{equation}
Note that the periods on the right hand side
depend on the free primary variables \((t,s,a,\mathbf t_\perp)\) only. The term $m=0$ has no additional insertions.
For each monomial in $\boldsymbol\tau_+$, only its total
degree $m$ and finitely many ordered lists
$(\beta_j,k_j)_{j=1}^m$ contribute.
Since $2g-2+n+m>0$, the preceding argument applies to every
such period. It therefore gives the coefficientwise
continuation of Eq.~\eqref{equation:ext-full-descendant-periods} and all
its stated primary derivatives.
For each monomial in $\boldsymbol\tau_+$, the fixed-contour
formulae give a holomorphic extension of its coefficient to
$\mathcal V$. If two choices of $V$ overlap and use compatible
calibration branches, their extensions agree with the original
descendant coefficient on the dense subset where
$t_{N+1,k_{N+1}}\ne0$ and the critical points and values are
distinct. Two holomorphic
extensions are equal on the overlap. Since $(t_*,s_*)$ was
arbitrary, this proves the stated local continuation at every
point of $\H_{0;K}^{\mathrm{ext}}$.

This completes the proof of Theorem~\ref{theorem:ext-finitejet}.
\end{proof}

\section{Higher genus open descendant potentials}\label{section:open-higher-genera}
We use in this section the results on the higher genera potentials of $\H_{0;K}$ in order to prove Theorem~\ref{theorem:ext-existence} and Theorem~\ref{theorem:ext-stringdilaton}.

\subsection{Higher genus open descendants: existence}
\label{subsection:ext-existence-proof}

Recall $\mathcal S_\rho$ from Eq.~\eqref{equation:cal-rho-substitution},
with $\rho$ independent of $\epsilon$. The shift in $a$ acts
before the restriction $a=0$ in $\mathcal S_\rho$.

Series expansion gives
\begin{equation}\label{equation:ext-grading}
 \begin{aligned}
 &[\epsilon^{p-1}]\,
       \mathcal S_\rho[(e^{\epsilon\partial_a}-1)\log Z_L^c]
       =\sum_{g=0}^{\lfloor p/2\rfloor}
       \frac{\mathcal S_\rho[
           \partial_a^{p+1-2g}\mathcal F_g^L]}{(p+1-2g)!}.
 \end{aligned}
\end{equation}
Thus $\F^o_p$ receives contributions from only
finitely many closed genera.
We have
\begin{align*}
 \mathcal F_0^o
  &=\lim_{\rho\to0}\mathcal S_\rho[\partial_a\mathcal F_0^L],
  \quad
 \mathcal F_1^o
  =\frac12\lim_{\rho\to0}\bigl(
       \mathcal S_\rho[\partial_a^2\mathcal F_0^L]-\log\rho\bigr),
    \\
 \mathcal F_2^o
  &=\lim_{\rho\to0}\mathcal S_\rho\left[
      \frac16\partial_a^3\mathcal F_0^L+\partial_a\mathcal F_1^L\right].
\end{align*}
For a fixed $p$ and monomial $M$ in $\boldsymbol\tau_+$, its coefficient of $\F_p^o$ is
\[
 [M]\mathcal F_p^o=\lim_{\rho\to0}\left[
  \sum_{g=0}^{\lfloor p/2\rfloor}
   \frac{[M]\mathcal S_\rho[\partial_a^{p+1-2g}\mathcal F_g^L]}
        {(p+1-2g)!}
   -\frac{\delta_{p,1}\delta_{M,1}}2\log\rho\right].
\]

For a nonconstant monomial in $\boldsymbol\tau_+$ the limit exists by
Theorem~\ref{theorem:ext-finitejet} and the genus-zero implicit solution.
In what follows we need the following technical proposition.

\begin{proposition}
\label{proposition:ext-regulator-primary}
Suppose $\knew\ge2$, $t_{N+1,k_{N+1}}\ne0$, and the critical
points of $\lamL$ are simple. Then the closed
primary potential in the chosen calibration satisfies
\[
 \partial_a F_g^{K\cup\{\knew\}}=0,\qquad g\ge1.
\]
  For the auxiliary closed profile
  $K\cup\{1\}$ there are constants $c_g$ depending only on $g$ such that
  \[
   \partial_a F_g^{K\cup\{1\}}=c_g a^{1-2g},
   \qquad
   \partial_s F_g^{K\cup\{1\}}=0,\qquad g\ge1.
  \]

\end{proposition}
The proof of this proposition is involved and we give it in Section~\ref{subsection:deferred-proof} below, after proving the theorem.

\begin{proof}[Proof of Theorem~\ref{theorem:ext-existence}]
Fix $p\ge0$ and a monomial $M$ in $\boldsymbol\tau_+$.

\emph{Step 1: Non-primary monomials.}
Suppose $M = \prod (\tau_d^\beta)^{m_{\beta,d}}\ne1$.
Choose $\beta\in I^K\cup\{s\}$ and $d\ge1$ with
$m_{\beta,d}\ge1$.

For $g\ge0$ and $\ell\ge1$,
\begin{equation}\label{equation:ext-descendant-coefficient}
 [M]\partial_a^\ell\mathcal F_g^L
   =\frac1{m_{\beta,d}}
       [M /\tau_d^\beta] \,
          \partial_a^\ell\partial_{\tau_d^\beta}\mathcal F_g^L.
\end{equation}
For $g\ge1$ it gives the coefficientwise holomorphic continuation of
$[M]\partial_a^\ell\mathcal F_g^L$ to $a=\mathbf t_\perp=0$ by
Theorem~\ref{theorem:ext-finitejet}.

For $g=0$
Eq.~\eqref{equation:gen-closed-primary-twopoint} gives
\[
 \left.\partial_a\partial_{\tau_d^\beta}\mathcal F_0^L
 \right|_{t_m^{(N+1,j)}=0\ (m\ge1,\ 1\le j\le k_{N+1})}
   =(\partial_aH^L_{\beta,d})(\mathbf w)
\]
for the specialized solution of
Eq.~\eqref{equation:cal-restricted-topological-solution} $(w^\delta)_{\delta\in I^L}$.
Lemma~\ref{lemma:cal-regular} and the implicit equations give coefficients
holomorphic in $(t,s,a,\mathbf t_\perp)$ near
$a=\mathbf t_\perp=0$.
Applying $\partial_a^{\ell-1}$ and
Eq.~\eqref{equation:ext-descendant-coefficient} gives a holomorphic
continuation of $[M]\partial_a^\ell\mathcal F_0^L$ to
$a=\mathbf t_\perp=0$, for every
$\ell\ge1$.
This proves the required limits for $M\ne1$.

\emph{Step 2: Primary monomials.}
Put $F_{g,\rho}^L=\left.\mathcal F_{g,\rho}^L\right|_{\mathrm{prim}}$.
For fixed $(t,s)$, \cite[Lemma~2.5]{BasalaevWhitham2025}
makes $\left.\partial_\rho\partial_aF_{0,\rho}^L\right|_{a=0}$
meromorphic at $\rho=0$. The finite primary restriction of
\cite[Theorems~1.1(ii) and~1.4]{BR2026} therefore gives a holomorphic
extension of $\left.\partial_aF_{0,\rho}^L\right|_{a=0}$ with value
$F^o(t,s)$ at $\rho=0$.
Eq.~\eqref{equation:simple-0-insertions} and
Proposition~\ref{proposition:ext-regulator-primary} give
\[
 \partial_a^2F_{0,\rho}^L=\log\rho,\qquad
 \partial_a^\ell F_{0,\rho}^L=0\quad(\ell\ge3),\qquad
 \partial_aF_{g,\rho}^L=0\quad(g\ge1).
\]
Hence by Eq.~\eqref{equation:intro-extraction} we have
\[
 \left.\mathcal F_0^o\right|_{\mathrm{prim}}=F^o,\qquad
 \left.\mathcal F_p^o\right|_{\mathrm{prim}}=0\quad(p\ge1).
\]

Together with Step 1 above, this proves
\[
 \mathcal F^o_p \in \mathcal O_{\H_{0;K}^{\mathrm{ext}},(t,s)}
                              [[\boldsymbol\tau_+]],
\]
where the coefficient ring consists of holomorphic germs at
the chosen point $(t,s)\in\H_{0;K}^{\mathrm{ext}}$.

\emph{Step 3: Added pole order.}
In the computations below, set $\mathbf t_\perp=0$ and keep
$a$ free. Eq.~\eqref{equation:cal-qformula} gives
\[
 v_{N+1,1}=a,\qquad v_{N+1,j}=0\ (2\le j\le k_{N+1}),\qquad
 \lambda^L=\lambda^K+\frac a{z-s}.
\]
The generalized topological recursion used in the proof of
Theorem~\ref{theorem:ext-finitejet} chooses all zeros of $d\lambda^L$
as its key points, in the sense of
\cite[Definition~2.3]{ABDKSFamilies2025}. Its continued differentials and Eq.~\eqref{equation:ext-mixed-fixed-contour} depend only
on this meromorphic function and $B$.
The functionals $\mathcal I_{\alpha,d}$, $\alpha\in I^K$, $d\ge0$,
use only the profile-$K$ branches and $b^K_{i\alpha}$,
$1\le i\le N$. The maps $\mathfrak p_{(N+1,0),d}$ use only
powers of $\lambda^L$.
The constants $b^L_{N+1,\alpha}$ for $\alpha\in I^K$ are
independent of $k_{N+1}$ by
Eq.~\eqref{equation:cal-open-b-formula}.
Thus the right-hand side of
Eq.~\eqref{equation:ext-full-descendant-periods} and its $a$ derivatives on the locus
$\mathbf t_\perp=0$ are independent of
$k_{N+1}$. Eq.~\eqref{equation:ext-descendant-coefficient} gives
the same independence for every positive-genus coefficient
with $M\ne1$.

For genus zero, the restricted functions
$H^L_{\alpha,d}$, $\alpha\in I^K\cup\{s\}$, $d\ge-1$,
are likewise independent of $k_{N+1}$ by their residue and
integral formulae. Eq.~\eqref{equation:cal-qformula} also gives
\[
 \left.\partial_{t_{N+1,j}}H^L_{\alpha,d}
       \right|_{\mathbf t_\perp=0}=0,
 \qquad
 2\le j\le k_{N+1},\quad
 \alpha\in I^K\cup\{s\},\quad d\ge-1,
\]
with $a$ free. Hence $w^{(N+1,j)}=0$, $2\le j\le k_{N+1}$,
solves these components of
Eq.~\eqref{equation:cal-specialized-implicit-system}.
Uniqueness of the formal solution gives these values.
The remaining equations use the restricted calibration functions
and the metric
$\eta^K\oplus\bigl(\begin{smallmatrix}0&1\\1&0\end{smallmatrix}\bigr)$.
They are therefore independent of $k_{N+1}$.
The identity above proves this independence
for every genus-zero coefficient with a positive descendant variable and
every $a$ derivative. The primary limit is $\Fopr$ for every
$k_{N+1}$. The finite sum in Eq.~\eqref{equation:ext-grading} proves
independence of $k_{N+1}$ for all $[M]\mathcal F_p^o$.

\end{proof}
\subsection{String and dilaton equations}
\label{subsection:ext-string-dilaton-proof}
This section is computational. We prove here Theorem~\ref{theorem:ext-stringdilaton}. This appears to be a simple computation after everything is settled in the right way.

\begin{proof}[Proof of Theorem~\ref{theorem:ext-stringdilaton}]
Put $\mathcal G_L=\log Z_L^c$ and define
\[
 \mathscr L_L\coloneqq\partial_{t_0^{(0,1)}}
     -\sum_{\gamma\in I^L}\sum_{d\ge0}
                       t_{d+1}^\gamma\partial_{t_d^\gamma},
 \qquad
 N_L\coloneqq\sum_{\gamma\in I^L}\sum_{d\ge0}
                       t_d^\gamma\partial_{t_d^\gamma}.
\]
The unit-preserving closed reconstruction satisfies the string
and dilaton equations \cite{GiventalQuant2001}:
\begin{align}\label{equation:ext-closed-string-and-dilaton}
 & \mathscr L_L\mathcal G_L
   =\frac1{2\epsilon^2}
                 \sum_{\gamma,\delta\in I^L}
                     \eta^L_{\gamma\delta}t_0^\gamma t_0^\delta,
\qquad
 (\partial_{t_1^{(0,1)}}-N_L-\epsilon\partial_\epsilon)\mathcal G_L
   =\frac{n_L}{24}.
\end{align}
Define the expression before taking the limit in
Eq.~\eqref{equation:intro-extraction} by
\[
 \mathcal F_\rho^o\coloneqq
 \mathcal S_\rho[(e^{\epsilon\partial_a}-1)\mathcal G_L]
                                  -\frac12\log\rho,
 \qquad \mathcal F^o=\lim_{\rho\to0}\mathcal F_\rho^o.
\]

For the string equation,
$[\mathscr L_L,\epsilon\partial_a]=0$. Since
$\eta^L_{as}=1$ and $\eta^L_{a\gamma}=0$ for $\gamma\ne s$,
\[
 (e^{\epsilon\partial_a}-1)
 \left(\frac1{2\epsilon^2}
       \sum_{\gamma,\delta\in I^L}
                \eta^L_{\gamma\delta}t_0^\gamma t_0^\delta\right)
 =\frac{s}{\epsilon}.
\]
Under $\mathcal S_\rho$, every coefficient $t_{d+1}^\gamma$
with $\gamma\in I^L\setminus(I^K\cup\{s\})$ vanishes.

We have
$\mathscr L_L(\log t_0^{(N+1,k_{N+1})}) = -t_1^{(N+1,k_{N+1})}/t_0^{(N+1,k_{N+1})}$ on the full
phase space. Its restriction vanishes since
$\mathcal S_\rho[t_1^{(N+1,k_{N+1})}]=0$ and $\mathcal S_\rho[t_0^{(N+1,k_{N+1})}]=\rho\ne0$.
Therefore
\[
 \left(\partial_{t_0^{(0,1)}}
   -\sum_{\alpha\in I^K}\sum_{d\ge0}
                         t_{d+1}^\alpha\partial_{t_d^\alpha}
   -\sum_{d\ge0}s_{d+1}\partial_{s_d}\right)\mathcal F_\rho^o
 =\frac{s}{\epsilon}.
\]
The coefficientwise limit from Theorem~\ref{theorem:ext-existence}
commutes with these derivatives and gives Eq.~\eqref{equation:ext-string}.

For the dilaton equation,
\[
 [N_L,\epsilon\partial_a]=-\epsilon\partial_a,\qquad
 [\epsilon\partial_\epsilon,\epsilon\partial_a]=\epsilon\partial_a,
 \qquad
 [\partial_{t_1^{(0,1)}}-N_L-\epsilon\partial_\epsilon,
                                  \epsilon\partial_a]=0.
\]
Apply $e^{\epsilon\partial_a}-1$ to
\eqref{equation:ext-closed-string-and-dilaton}. Its constant right-hand side vanishes.
Set
\[
 N^o\coloneqq \sum_{\alpha\in I^K}\sum_{d\ge0}t_d^\alpha\partial_{t_d^\alpha}
                   +\sum_{d\ge0}s_d\partial_{s_d}.
\]
For $A$ the chain rule gives
\[
 \mathcal S_\rho[N_L A]=(N^o+\rho\partial_\rho)\mathcal S_\rho[A].
\]
Indeed, among the primary coordinates affected by $\mathcal S_\rho$ only
$t_0^{(N+1,k_{N+1})}=\rho$ has a nonzero coefficient in $N_L$.
Thus the restricted operator is
$\partial_{t_1^{(0,1)}}-N^o-\epsilon\partial_\epsilon-\rho\partial_\rho$.
Its value on $\tfrac12\log\rho$ is $-1/2$. Hence
\[
 (\partial_{t_1^{(0,1)}}-N^o-\epsilon\partial_\epsilon
                       -\rho\partial_\rho)\mathcal F_\rho^o=\frac12.
\]
Section~\ref{subsection:ext-existence-proof} proves that every coefficient
of $\mathcal F_\rho^o$ is holomorphic at $\rho=0$. Consequently
\[
 \lim_{\rho\to0}\rho\partial_\rho\mathcal F_\rho^o=0,
\]
coefficientwise in $\epsilon$ and $\boldsymbol\tau_+$.
Taking the limit finishes the proof of open dilaton equation and the theorem.
\end{proof}

\subsection{Proof of Proposition~\ref{proposition:ext-regulator-primary}}
\label{subsection:deferred-proof}

For a meromorphic one-form $\omega$, set
$\mathsf D\omega\coloneqq\mathrm d(\omega/\mathrm d\lambda^L)$.

\begin{lemma}\label{lemma:ext-ibp}
For $J\in\CC[x]$ and $k\ge0$,
\[
 \res_{z=s}J(\lambda^L)\mathsf D^k\omega
   =(-1)^k\res_{z=s}J^{(k)}(\lambda^L)\omega.
\]
In particular, the result vanishes if $k>\deg J$.
\end{lemma}
\begin{proof}
The residue of an exact differential is zero, hence
\[
 \res_{z=s}J(\lambda^L)\mathrm d(\omega/\mathrm d\lambda^L)
  =-\res_{z=s}J'(\lambda^L)\mathrm d\lambda^L\,
                                      \omega/\mathrm d\lambda^L
  =-\res_{z=s}J'(\lambda^L)\omega.
\]
Iterate this identity $k$ times. For
$J(x)=x^{d+1}/(d+1)!$, $d\ge-1$, it gives
\[
 \mathfrak p_{(N+1,0),d}(\mathsf D^k\omega)=
 \begin{cases}
 (-1)^k\mathfrak p_{(N+1,0),d-k}(\omega),&0\le k\le d+1,\\
 0,&k>d+1.
 \end{cases}\qedhere
\]
\end{proof}

Fix $g\ge0$, $n\ge1$ and $m=2g-2+n>0$. Let $\mathsf D_i$ act
in $z_i$. For formal variables
$\xi_1,\ldots,\xi_n$ and $\eps$, set
\[
 \begin{aligned}
 & \mathscr S(v) =\frac{e^{v/2}-e^{-v/2}}v,
 \\
 & \mathscr E_i =\exp\!\left(
  -\xi_i[\mathscr S(\xi_i\eps\partial_{z_i})\lambda^L(z_i)
                                      -\lambda^L(z_i)]\right),
                      \qquad 1\le i\le n,
\\
 & \mathscr C_1 = \frac{\dd z_1}{\xi_1\eps},
 \quad
 \mathscr C_n=(-1)^{n-1}\sum_{\sigma}
       \prod_{i=1}^n
       \frac{\dd z_i}
       {z_i-z_{\sigma(i)}+(\xi_i+\xi_{\sigma(i)})\eps/2},
                      \qquad n\ge2,
 \end{aligned}
\]
where $\sigma$ ranges over the $n$-cycles of $\{1,\ldots,n\}$.
For $\mathbf k=(k_1,\ldots,k_n)\in\mathbb Z_{\ge0}^n$, define
\begin{equation}\label{equation:ext-xyexplicit}
 \alpha_{\mathbf k}
   =(-1)^n[\eps^m\xi_1^{k_1}\cdots\xi_n^{k_n}]
                       (\mathscr E_1\cdots\mathscr E_n)\mathscr C_n.
\end{equation}

According to \cite[Proposition~3.1, Eq.~(17)]{ABDKSLog2024},
we have
\begin{equation}\label{equation:ext-finitejetform}
 \omega_{g,n}
   =\sum_{\mathbf k\ge0}
        \mathsf D_1^{k_1}\cdots\mathsf D_n^{k_n}\alpha_{\mathbf k}.
\end{equation}
Note that diagonal denominators $z_i-z_j$ can occur in
$\alpha_{\mathbf k}$ and their derivatives through  $\mathscr C_n$. However $\omega_{g,n}$ is known to be regular along these diagonals.
The cancellation of the corresponding denominators in Eq.~\eqref{equation:ext-finitejetform} is the
algebraic regularity statement
\cite[Proposition~4.6]{ABDKSSwap2024} (see also
\cite[Remark~2.6]{ABDKSSwapKP2025}).
To check input condition (2.15) of \cite{ABDKSSwap2024}, use the functions
$(x,y)=(z,\lambda^L)$ before the x-y swap, with
\[
 \omega^{\mathrm{input}}_{0,1}=-\lambda^L\,\dd z,\qquad
 \omega^{\mathrm{input}}_{0,2}=B,\qquad
 \omega^{\mathrm{input}}_{g,n}=0
                   \quad \text{for} \quad 2g-2+n>0.
\]
The regularized input bidifferential is exactly
$B-\dd z_1\dd z_2/(z_1-z_2)^2=0$, and all stable input
differentials are zero. After swapping, the functions are
$(\lambda^L,z)$.
Thus Proposition 4.6 applies to all diagonals of the stable differentials \(\omega_{g,n}\) obtained after swapping, including specializations of the rational function \(\lambda^L\).

\begin{lemma}\label{lemma:ext-finite-expansion}
Only finitely many $\alpha_{\mathbf k}$ in
Eq.~\eqref{equation:ext-xyexplicit} are nonzero.
Their coefficients are polynomial in $(a,\mathbf t_\perp)$,
holomorphic in $(t,s)\in V$, and rational in the marked
variables $z_1,\ldots,z_n$. Their finite poles occur only at $z_i=s$,
$z_i=q_\ell$ ($1\le i\le n$, $1\le\ell\le N$), and $z_i=z_h$
($1\le i<h\le n$).
For $n=1$, the nonzero coefficients satisfy
\[
 2g\le k_1\le3g-1,\qquad
               \deg_{(a,\mathbf t_\perp)}\alpha_{k_1}\le k_{N+1}g.
\]
Degree is the ordinary total degree in $(a,\mathbf t_\perp)$
of the coefficient of $\dd z_1$.
\end{lemma}

\begin{proof}
Expand the exponential and the cycle factors as
\[
 \begin{aligned}
 -\xi_i[\mathscr S(\xi_i\eps\partial_{z_i})-1]\lambda^L(z_i)
  &=-\sum_{j\ge1}
      \frac{\eps^{2j}\xi_i^{2j+1}\partial_{z_i}^{2j}\lambda^L(z_i)}
           {2^{2j}(2j+1)!},\\
 \frac1{z_i-z_{\sigma(i)}+(\xi_i+\xi_{\sigma(i)})\eps/2}
  &=\sum_{q\ge0}
       \frac{(-\eps/2)^q(\xi_i+\xi_{\sigma(i)})^q}
            {(z_i-z_{\sigma(i)})^{q+1}}.
 \end{aligned}
\]
For fixed $\eps$-degree, there are finitely many choices of
exponential factors and denominator terms, each polynomial
in the $\xi_i$. This proves finiteness. By Eq.~\eqref{equation:cal-qformula}, every derivative of $\lambda^L$
is polynomial in $(a,\mathbf t_\perp)$, of degree at most
$k_{N+1}$. The same expansions give the stated pole support.
For $n=1$, the factors $\mathscr C_1=\dd z_1/(\xi_1\eps)$
and the exponential show that a term contributing to
$\alpha_{k_1}$ contains $M$ derivatives of $\lambda^L$,
of total differentiation order $2g$, with
\[
 1\le M\le g,\qquad k_1=2g+M-1.
\]
The total degree is at most $k_{N+1}M\le k_{N+1}g$.
This proves the remaining assertions.
\end{proof}

\begin{corollary}\label{corollary:bridge-boundary}
For $t_{N+1,k_{N+1}} \neq 0$ the identification of Eq.~
\eqref{equation:bridge-descendants} extends to coincident critical
values when the critical points of $\lamL$ remain simple.
\end{corollary}

\begin{proof}
Apply \cite[Theorem~5.3]{ABDKSFamilies2025} with fixed disks
about the simple critical points and the period curves outside
these disks, as in the proof of Theorem~\ref{theorem:ext-finitejet}.
The differentials $\omega_{g,n}$ and their calibrated periods are holomorphic in
the parameters, including where critical values coincide.
Eq.~\eqref{equation:bridge-descendants}, valid on the dense locus
of distinct critical values, therefore extends by holomorphicity.
\end{proof}

\begin{remark}\label{remark:ext-boundary-interpretation}
For any $\alpha_j\in I^K\cup\{s\}$ holds
\[
 \left.
 \frac{\partial^n\mathcal F_g^L}
 {\partial t_{d_1}^{\alpha_1}\cdots\partial t_{d_n}^{\alpha_n}}
 \right|_{\mathrm{prim},\,a=\mathbf t_\perp=0}
 =\lim_{(a,\mathbf t_\perp)\to0}
 \left(\bigotimes_{j=1}^nP_{\alpha_j,d_j}\right)\omega_{g,n}.
\]
The limit exists by Theorem~\ref{theorem:ext-finitejet}.
\end{remark}

\begin{proof}[ Proof of Proposition~\ref{proposition:ext-regulator-primary}]
Fix $g\ge1$ and a meromorphic function on the stated locus.
By Eq.~\eqref{equation:ext-xyexplicit}--\eqref{equation:ext-finitejetform} we have
\[
  \omega_{g,1}=\dd \varphi_g^{\mathrm{prim}}
  \quad \text{with} \quad
 \varphi_g^{\mathrm{prim}}
    :=\sum_{k=2g}^{3g-1}
           \frac{\mathsf D^{k-1}\alpha_k}{\dd\lambda^L},
\]
where we applied Lemma~\ref{lemma:ext-finite-expansion} to make the sum finite.
For each contributing $k$, put $M := k-2g+1$.
The coefficient $\alpha_k/\dd z$ is a linear combination
of products of $M$ derivatives of $\lambda^L$, whose total
differentiation order is $2g$.

At a finite pole $q_i$ of order $k_i$, $1\le i\le N+1$,
write $\operatorname{ord}_{q_i}f$ for the vanishing order of
a meromorphic function $f$ in $z-q_i$, negative for a pole,
and set $\operatorname{ord}_{q_i}(f\,\dd z)
=\operatorname{ord}_{q_i}f$. Then
\[
 \operatorname{ord}_{q_i}\alpha_k\ge-k_iM-2g,\qquad
 \operatorname{ord}_{q_i}(\mathsf D\omega)
                 \ge\operatorname{ord}_{q_i}\omega+k_i.
\]
Division by $\dd\lambda^L$ raises the order by $k_i+1$.
Every summand in $\varphi_g^{\mathrm{prim}}$ therefore has order
at least
\[
 -k_iM-2g+k_i(k-1)+k_i+1=(k_i-1)(2g-1).
\]
At infinity,
$\lambda^L=z^{k_0}/k_0+O(z^{k_0-2})$ gives
$\alpha_k/\dd z=O(z^{k_0M-2g})$.
Each $\mathsf D$ lowers this degree by at least $k_0$,
and division by $\dd\lambda^L$ lowers it by $k_0-1$. Hence
\[
 \begin{aligned}
 \operatorname{ord}_{q_i}\varphi_g^{\mathrm{prim}}
     &\ge(k_i-1)(2g-1),\qquad 1\le i\le N+1,\\
 \varphi_g^{\mathrm{prim}}(z)
     &=O\!\left(z^{\,k_0M-2g-k_0(k-1)-k_0+1}\right)
       =O\!\left(z^{-(k_0+1)(2g-1)}\right).
 \end{aligned}
\]
The exponent is independent of the contributing $k$.
Thus $\varphi_g^{\mathrm{prim}}$ has poles only at critical points,
$\varphi_g^{\mathrm{prim}}(\infty)=0$, and
$\varphi_g^{\mathrm{prim}}(s)=0$ because $k_{N+1}\ge2$.
Eq.~\eqref{equation:cal-log-primitive},
Theorem~\ref{theorem:bridge-main} and Corollary~\ref{corollary:bridge-boundary}
now give
\[
 \partial_aF_g^L=P_{a,0}(\omega_{g,1})
      =\varphi_g^{\mathrm{prim}}(s)-\varphi_g^{\mathrm{prim}}(\infty)=0.
\]
These estimates hold for every $a$ on the stated locus.

  For the auxiliary profile $K\cup\{1\}$, put $u=z-s$ and hold
  $(t,s,a)$ fixed. A term with $M$ factors in the finite expansion
  has the form
  \[
   C a^M u^{-2g-M}(1+O(u^2))\,\dd u,
  \]
  where $C$ depends only on the derivative orders. For $h\le-3$,
  \[
   \mathsf D\bigl(Cu^h(1+O(u^2))\,\dd u\bigr)
    =-C(h+2)a^{-1}u^{h+1}(1+O(u^2))\,\dd u.
  \]
  There are $2g+M-2$ applications of $\mathsf D$ before division
  by $\dd\lambda$. Hence
  \[
   \varphi_g^{\mathrm{prim}}(z)
       =c_g a^{1-2g}+O(u^2).
  \]
  The estimates at the other prescribed poles and infinity
  are unchanged. Eq.~\eqref{equation:cal-log-primitive} and
Theorem~\ref{theorem:bridge-main} give
  \[
   \partial_a F_g^{K\cup\{1\}}
      =\varphi_g^{\mathrm{prim}}(s)
        -\varphi_g^{\mathrm{prim}}(\infty)=c_g a^{1-2g},
   \qquad
   \partial_s F_g^{K\cup\{1\}}
      =\res_{z=s}\lambda\,\dd\varphi_g^{\mathrm{prim}}=0.
  \]
\end{proof}

For the application of Proposition~\ref{proposition:ext-regulator-primary} in
the proof of Theorem~\ref{theorem:ext-existence}, fix
$(t,s)\in\H_{0;K}^{\mathrm{ext}}$ and consider the family in
Eq.~\eqref{equation:cal-rho-covering}. The critical points in
$U_s$ solve
\[
 (z-s)^{k_{N+1}+1}\partial_z\lambda^K(z)
                  =k_{N+1}(\rho/k_{N+1})^{k_{N+1}}.
\]
Since $\partial_z\lambda^K(s)\ne0$,
$(z-s)(\partial_z\lambda^K(z))^{1/(k_{N+1}+1)}$ is a local
coordinate. Thus these $k_{N+1}+1$ critical points are simple
for small $\rho\ne0$. The critical points away from $s$ remain
simple as well. For each such $\rho$, simplicity persists for
$a$ near zero. Since $t_{N+1,k_{N+1}}=\rho\ne0$, the proposition
therefore applies to $F_{g,\rho}^L(a)$, $g\ge1$, before setting $a=0$.

\subsection{Examples}\label{subsection:ext-computed-open}

\begin{example}\label{example:ext-example-one}
For $(g,n)=(1,1)$, we have
\[
 \alpha_2=\frac1{24}\partial_z^2\lambda^L\,\dd z,\qquad
 \alpha_{k_1}=0\quad(k_1\ne2).
\]
Indeed,
$\mathscr E_1 = 1 -\frac{1}{24}\eps^2\xi_1^3\partial_z^2\lambda^L+O(\eps^4)$,
and $\mathscr C_1=\dd z/(\xi_1\eps)$. Thus
\begin{equation}
 \begin{aligned}
 \omega_{1,1}
   &=\frac1{24}\mathsf D^2(\partial_z^2\lambda^L\,\dd z)
     =\dd \varphi_1^{\mathrm{prim}},
     \quad
 \varphi_1^{\mathrm{prim}}
   =\frac{\partial_z^3\lambda^L\,\partial_z\lambda^L
                    -(\partial_z^2\lambda^L)^2}
           {24(\partial_z\lambda^L)^3}.
 \end{aligned}
\end{equation}
For $K=\{2\}$ and
$\lambda^L=z^2/2+\sum_{\ell=1}^{k_{N+1}}
                 v_{N+1,\ell}(z-s)^{-\ell}$, with $s\ne0$,
\[
 \alpha_2=\frac1{24}\left(1+
       \sum_{\ell=1}^{k_{N+1}}
       \frac{\ell(\ell+1)v_{N+1,\ell}}{(z-s)^{\ell+2}}\right)\dd z.
\]
This coefficient has total degree $k_{N+1}$ in
$(a,\mathbf t_\perp)$ and $k_1=2=3g-1$.
At $a=\mathbf t_\perp=0$ the formulae reduce to
$\varphi_1^{\mathrm{prim}}=-1/(24z^3)$ and
$\omega_{1,1}=\dd z/(8z^4)$.
\end{example}

\begin{example}\label{example:ext-example-two}
For $(g,n)=(2,1)$, expand
\[
 \mathscr E_1
   =1-\frac{\eps^2\xi_1^3}{24}\partial_z^2\lambda^L
     +\eps^4\left(
        \frac{\xi_1^6}{1152}(\partial_z^2\lambda^L)^2
        -\frac{\xi_1^5}{1920}\partial_z^4\lambda^L\right)
     +O(\eps^6).
\]
The only nonzero coefficients in Eq.~\eqref{equation:ext-xyexplicit} are
\[
 \alpha_4=\frac{\partial_z^4\lambda^L}{1920}\,\dd z,\qquad
 \alpha_5=-\frac{(\partial_z^2\lambda^L)^2}{1152}\,\dd z.
\]
Their total degrees in $(a,\mathbf t_\perp)$ are at most
$k_{N+1}$ and $2k_{N+1}$, respectively, and $k_1\le5=3g-1$. Eq.~\eqref{equation:ext-finitejetform}
therefore becomes
\[
 \omega_{2,1}
   =\frac1{1920}\mathsf D^4(\partial_z^4\lambda^L\,\dd z)
      -\frac1{1152}\mathsf D^5((\partial_z^2\lambda^L)^2\,\dd z).
\]
For $\lambda^L=z^2/2$, it gives
$\omega_{2,1}=105\,\dd z/(128z^{10})$.
\end{example}

\begin{example}\label{example:ext-example-three}
For $(g,n)=(0,3)$, we have $m=1$ and
$\mathscr E_i=1+O(\eps^2)$, $1\le i\le3$.
Let $\delta_{ij}$ be the Kronecker delta for $1\le i,j\le3$.
Expanding $\mathscr C_3$ gives
\[
 \alpha_{(\delta_{i1},\delta_{i2},\delta_{i3})}
   =-\frac{\dd z_1\dd z_2\dd z_3}
                {\prod_{j\ne i}(z_i-z_j)^2},
                 \qquad 1\le i\le3.
\]
In these products, $1\le j\le3$. All other
$\alpha_{\mathbf k}$ vanish. These coefficients are
independent of $(a,\mathbf t_\perp)$, and $|\mathbf k|=1$.
Applying $\mathsf D_i$ yields
\[
 \omega_{0,3}
   =-\sum_{i=1}^3\partial_{z_i}
       \left(\frac1{\partial_z\lambda^L(z_i)
                         \prod_{j\ne i}(z_i-z_j)^2}\right)
                       \dd z_1\dd z_2\dd z_3.
\]
Applying the residue theorem in $z$ to
$\dd z/(\partial_z\lambda^L(z)\prod_{j=1}^3(z-z_j)^2)$ gives
the equivalent expression
\[
 \omega_{0,3}
   =\sum_{\ell=1}^{n_L}
       \frac{\dd z_1\dd z_2\dd z_3}
            {\Delta_\ell\prod_{j=1}^3(c_\ell-z_j)^2}.
 \]
Here $c_\ell$ is a critical point of $\lambda^L$ and
$\Delta_\ell=(\partial_z^2\lambda^L)(c_\ell)\ne0$ for
$1\le\ell\le n_L$, as in Section~\ref{subsection:bridge-data}.
Thus the diagonal poles of the individual summands cancel.
For $\lambda^L=z^2/2$, this reduces to
\[
 \omega_{0,3}=\frac{\dd z_1\dd z_2\dd z_3}{z_1^2z_2^2z_3^2}.
\]
\end{example}

For stable $(g,n)$, $0\le r\le n$ and integers $\nu_i\ge-1$,
$1\le i\le r$, the mixed period $\beta$ in
Eq.~\eqref{equation:ext-mixed-period} can also be computed from the
finite expansion. Define
\begin{equation}
 \beta_{\mathbf k}
   :=(-1)^{k_1+\cdots+k_r}
       \res_{z_r=s}\cdots\res_{z_1=s}
       \left(\prod_{i=1}^r
       \frac{\lambda^L(z_i)^{\nu_i+1-k_i}}{(\nu_i+1-k_i)!}\right)
                                                  \alpha_{\mathbf k},
 \qquad 0\le k_i\le\nu_i+1\quad(1\le i\le r).
\end{equation}
Take these residues successively in $z_1,\ldots,z_r$, with
the other marked variables fixed.
On the full-profile locus, Lemma~\ref{lemma:ext-ibp} and
Eq.~\eqref{equation:ext-finitejetform} give
\begin{equation}
 \beta=
 \sum_{\substack{\mathbf k\ge0\\
                  k_i\le\nu_i+1\ (1\le i\le r)}}
       \mathsf D_{r+1}^{k_{r+1}}\cdots\mathsf D_n^{k_n}
                                                   \beta_{\mathbf k}.
\end{equation}
The sum is finite by Lemma~\ref{lemma:ext-finite-expansion};
its continuation is Eq.~\eqref{equation:ext-mixed-fixed-contour}.

\begin{example}\label{example:ext-example-two-genus-one}
Take $K=\{2\}$, $\lambda^K=z^2/2+t_{0,1}$, $s\ne0$, and
use the continuation on $\mathbf t_\perp=0$, with $a$ free.
For $(g,n)=(1,2)$, Eq.~\eqref{equation:ext-xyexplicit} has five
nonzero terms:
\[
 \begin{aligned}
 \alpha_{(2,0)}=\alpha_{(0,2)}
   &=\frac{\dd z_1\dd z_2}{4(z_1-z_2)^4},&
 \alpha_{(1,1)}&=\frac{\dd z_1\dd z_2}{2(z_1-z_2)^4},\\
 \alpha_{(3,0)}
   &=-\frac{\partial_{z_1}^2\lambda^L(z_1)}{24(z_1-z_2)^2}
                          \dd z_1\dd z_2,&
 \alpha_{(0,3)}
   &=-\frac{\partial_{z_2}^2\lambda^L(z_2)}{24(z_1-z_2)^2}
                          \dd z_1\dd z_2.
 \end{aligned}
\]
Apply Lemma~\ref{lemma:ext-ibp} with the multiplier
$\lambda^L(z_i)^3/6$ in each variable $z_i$, $i=1,2$.
The five resulting contributions to
$\left.(P_{s,2}\otimes P_{s,2})\omega_{1,2}\right|_{\mathbf t_\perp=0}$,
defined by the holomorphic continuation of
Eq.~\eqref{equation:ext-mixed-fixed-contour} with $r=2$ and $\nu_1=\nu_2=2$,
in the order $(2,0),(1,1),(0,2),(3,0),(0,3)$, are
\[
 \frac{a s(5s^2+6t_{0,1})}{48}+\frac{a^2}{32},\qquad
 \frac{a s(s^2+2t_{0,1})}{8}+\frac{a^2}{8},\qquad
 0,\qquad
 \frac{a s(5s^2+6t_{0,1})}{48}+\frac{a^2}{32},\qquad 0.
\]
Here the residues are taken in $z_1$ and then $z_2$.
Their sum is
\begin{equation}
 (P_{s,2}\otimes P_{s,2})\omega_{1,2}
       =\frac{a(9a+16s^3+24s t_{0,1})}{48}.
\end{equation}
In particular, the period is a polynomial although its five
representatives before integration contain diagonal poles.
It vanishes at $a=0$, while its first two derivatives there are
$(2s^3+3s t_{0,1})/6$ and $3/8$, respectively.
\end{example}

Fix $(t,s)\in\H_{0;K}^{\mathrm{ext}}$ and $d\ge1$.
To compute the coefficient of the single positive variable $s_d$,
use the continued expressions on $\mathbf t_\perp=0$. All other positive variables
are zero, and $[a^\ell]$ extracts the series coefficient before setting
$a=0$. Denote
\[
 [s_d]\mathcal F_p^o
 :=\left.\partial_{s_d}\mathcal F_p^o\right|_{
      t_m^\alpha=0,\ s_m=0\ (\alpha\in I^K,\ m\ge1)},
 \qquad p\ge0,\quad d\ge1.
\]
Thus all $t_m^\alpha$, $\alpha\in I^K$, $m\ge1$, and all $s_m$,
$m\ge1$, are set to zero after differentiation; $(t,s)$ remain free.

\begin{proposition}
\label{proposition:one-open-descendant}
Fix $(t,s)\in\H_{0;K}^{\mathrm{ext}}$. For $d\ge1$ and $p\ge0$ we have
\begin{equation}\label{equation:one-open-descendant}
 [s_d]\mathcal F_p^o
 = [\epsilon^p\xi^{d+1}]
 \exp\left(  \sum_{j\ge0}\frac{(\partial_z^j\lambda^K)(s;t)}{(j+1)!}
                                      \xi^{j+1}\epsilon^j\right)
 = [\epsilon^p\xi^{d+1}]
 \exp\left(\frac{F^o(t,s+\epsilon\xi)-F^o(t,s)}\epsilon\right),
\end{equation}
where $\xi$ is a formal variable. In particular,
\[
 [s_d]\mathcal F_p^o=0\quad(p>d),\qquad
 [s_d]\mathcal F_d^o
       =\frac{(\partial_z^d\lambda^K)(s;t)}{(d+1)!}.
\]
For $0\le p\le d$, the coefficient is a universal polynomial
with rational coefficients in
$(\partial_z^j\lambda^K)(s;t)$, $0\le j\le p$.
\end{proposition}

\begin{proof}
Let $\lambda(z) := \lambda^K(z;t)+a/(z-s)$.
For $g\ge1$, integration by parts in
Eq.~\eqref{equation:ext-finitejetform} and the $n=1$ case of
Eq.~\eqref{equation:ext-xyexplicit} give
\[
 \sum_{d\ge0}\xi^{d+1}P_{s,d}(\omega_{g,1})
 = [\eps^{2g}]\frac1\xi\res_{z=s}
        \exp\bigl(\xi\mathscr S(\xi\eps\partial_z)\lambda(z)\bigr)\,\dd z.
\]
Indeed, $\mathsf D^k$ differentiates the multiplier
$e^{\xi\lambda}$ to $(-\xi)^ke^{\xi\lambda}$ under the residue.
Substitution of $\xi_1=-\xi$ in the defining exponential for
$\alpha_k$ gives the displayed identity.
Only $2g\le d+1$ can contribute to $P_{s,d}(\omega_{g,1})$,
by Lemma~\ref{lemma:ext-finite-expansion} and integration by parts.
Before extracting $[\eps^{2g}]$, the coefficient of $\eps^0\xi^{d+1}$ is
$H^L_{s,d}=\res_{z=s}\lambda^{d+2}\dd z/(d+2)!$.
For genus zero, Eq.~\eqref{equation:gen-closed-primary-twopoint}
gives $\partial_a\partial_{s_d}\mathcal F_0^L|_{\mathrm{prim}}
=\partial_aH^L_{s,d}$. Thus the $a$-independent integration
term is annihilated by $e^{\epsilon\partial_a}-1$.
The extraction formula~\eqref{equation:ext-grading} therefore gives
\[
 \sum_{p\ge0}\epsilon^{p-1}[s_d]\mathcal F_p^o
 =\frac1{\epsilon^2}[\xi^{d+2}]\res_{z=s}
 \left.(e^{\epsilon\partial_a}-1)
       e^{\xi\mathscr S(\xi\epsilon\partial_z)\lambda(z)}
                                                   \right|_{a=0}\dd z.
\]
The translation acts before $a=0$. All residues in this calculation
are taken coefficientwise in $\epsilon$, with $z$ fixed in the
series expansions. We have
\[
 \exp\left(\xi\mathscr S(\xi\epsilon\partial_z)
                                      \frac{\epsilon}{z-s}\right)
 =\frac{z-s+\xi\epsilon/2}{z-s-\xi\epsilon/2}.
\]
The term without the translation is holomorphic at $s$.
Expanding the quotient in $\epsilon$ and taking the residue gives
\[
 \begin{aligned}
 &\res_{z=s}
 e^{\xi\mathscr S(\xi\epsilon\partial_z)\lambda^K(z;t)}
       \frac{z-s+\xi\epsilon/2}{z-s-\xi\epsilon/2}\,\dd z
       =\xi\epsilon
   \left.e^{\xi\mathscr S(\xi\epsilon\partial_z)\lambda^K(z;t)}
                                      \right|_{z=s+\xi\epsilon/2}.
 \end{aligned}
\]
Finally $\partial_sF^o(t,s)=\lambda^K(s;t)$ completes the proof of Eq.~\eqref{equation:one-open-descendant}.
A product of $r\ge1$ summands contributing to
$\epsilon^p\xi^{d+1}$ has $r=d+1-p$ and total differentiation
order $p$. Hence $p\le d$, and for $p=d$ there is exactly one
factor. The remaining assertions follow.
\end{proof}

\begin{proposition}
\label{proposition:open-locality}
Fix $n\ge3$, $d_i\ge1$ for $1\le i\le n$, and $p\ge0$.
With $(t,s)$ free, the derivative
\begin{equation}\label{equation:open-locality}
 \left.\partial_{s_{d_1}}\cdots\partial_{s_{d_n}}\mathcal F_p^o
                  \right|_{\boldsymbol\tau_+=0}
\end{equation}
is a universal polynomial with rational coefficients in
$(\partial_z^j\lambda^K)(s;t)$, $0\le j\le p+n-1$.
It vanishes for $p>\sum_{i=1}^nd_i$.
Every nonzero monomial in this polynomial has
$\sum_{i=1}^nd_i+1-p$ factors and total differentiation order
$p+n-1$.
These coefficients extend across $\partial_z\lambda^K(s;t)=0$
and the critical-point discriminant wherever $\lambda^K$ remains
holomorphic at $s$ and its prescribed poles remain distinct
with nonzero leading coefficients.
\end{proposition}

\begin{proof}
Keep $t$ and $s$ fixed. Theorem~\ref{theorem:bridge-main},
Eq.~\eqref{equation:ext-grading} and the coefficientwise continuation
give
\[
 \left.\partial_{s_{d_1}}\cdots\partial_{s_{d_n}}\mathcal F_p^o
                  \right|_{\boldsymbol\tau_+=0}
 =\sum_{g=0}^{\lfloor p/2\rfloor}
 [a^{p+1-2g}]
 \left.\left(\bigotimes_{i=1}^nP_{s,d_i}\right)\omega_{g,n}
                                             \right|_{\mathbf t_\perp=0}.
\]
All pairs $(g,n)$ here are stable. Substitute
$\lambda(z)=\lambda^K(z;t)+a/(z-s)$ in the finite expansion and
apply Lemma~\ref{lemma:ext-ibp} in each variable.
Only $0\le k_i\le d_i+1$, $1\le i\le n$, contribute, and the
multiplier of $\alpha_{\mathbf k}$ becomes
\[
 (-1)^{\sum_i k_i}\prod_{i=1}^n
        \frac{\lambda(z_i)^{d_i+1-k_i}}{(d_i+1-k_i)!}.
\]
Put $m=2g-2+n$. In a term of $\mathscr E_1\cdots\mathscr E_n
\mathscr C_n$ contributing to $\eps^m$, let $M\ge0$ be the number
of factors that are derivatives of $\lambda$ from the
exponentials. If their total differentiation order is $2J$, $J\ge0$,
the cycle denominators contribute $\eps^{m-2J}$, and
\[
 \sum_{i=1}^nk_i=m+M.
\]
After multiplication by the displayed powers of $\lambda$, the
number of factors of $\lambda$ or its derivatives is therefore
$\sum_i d_i+2-2g$.
Taking $[a^{p+1-2g}]$ leaves exactly
$\sum_i d_i+1-p$ factors from $\lambda^K$.

Write $z_i=s+x_i$, $1\le i\le n$, and expand
$\lambda^K(s+x_i;t)=\sum_{j\ge0}(\partial_z^j\lambda^K)(s;t)x_i^j/j!$.
Before including these series coefficients, the differentiation
and cycle denominators together have total degree $-n-m$ in
$(x_1,\ldots,x_n)$; the chosen powers of $a$ have additional
degree $-(p+1-2g)$.
The iterated residue requires total degree $-n$. Hence the
chosen series terms have total degree
\[
 (p+1-2g)+m=p+n-1.
\]
There are only finitely many such terms, and their coefficients
are rational. This proves polynomiality and the two degree
statements. If $p=\sum_i d_i+1$, no factor from $\lambda^K$
remains, whereas $p+n-1>0$, so that residue is zero. For larger
$p$ the required number of factors is negative.
The resulting polynomials have no denominators involving
critical points or $\partial_z\lambda^K(s;t)$, proving the
extension assertion.
\end{proof}

\begin{corollary}\
\label{corollary:polynomial-profile-vanishing}
For $K=\{k_0\}$ and the indices of
Proposition~\ref{proposition:open-locality},
\[
 \left.\partial_{s_{d_1}}\cdots\partial_{s_{d_n}}\mathcal F_p^o
                  \right|_{\boldsymbol\tau_+=0}=0
 \quad\text{if}\quad
 (k_0+1)p>k_0\left(\sum_{i=1}^nd_i+1\right)-n+1.
\]
For $k_0=2$ and $d_i=1$, $1\le i\le n$, this gives vanishing
whenever $3p>n+3$.
At the meromorphic function $\lambda^K(z)=z^{k_0}/k_0$, every
nonzero derivative in Eq.~\eqref{equation:open-locality} has the form
\[
 C\,s^{\,k_0(\sum_i d_i+1)-(k_0+1)p-n+1},\qquad C\in\mathbb Q,
\]
with a nonnegative exponent.
\end{corollary}

\begin{proof}
For $K=\{k_0\}$, the function $\lambda^K$ is a polynomial of
degree $k_0$. Thus the total differentiation order in
Proposition~\ref{proposition:open-locality} is at most
$k_0(\sum_i d_i+1-p)$ for any nonzero monomial.
This gives the inequality. At $\lambda^K(z)=z^{k_0}/k_0$,
each of its series coefficients is a rational multiple of
$s^{k_0-j}$ for $0\le j\le k_0$. The two degree statements in
that proposition give the displayed power of $s$.
\end{proof}

\end{document}